\documentclass[11pt,a4paper]{article}

\usepackage[margin=2.8cm]{geometry}
\usepackage[english]{babel}
\usepackage{amsmath,amssymb,amsthm}
\usepackage{microtype}
\usepackage[numbers,sort&compress]{natbib}
\usepackage[hidelinks]{hyperref}

\usepackage[ruled,vlined,linesnumbered]{algorithm2e}
\DontPrintSemicolon            % \; passe à la ligne sans afficher de « ; »
\SetAlgoNlRelativeSize{-1}     % numéros de ligne légèrement plus petits
\SetKwInOut{Input}{Input}      % bloc Input avec retrait aligné
\RequirePackage{bbm}                                % ajout Abel
\RequirePackage{graphicx}
\usepackage{xcolor}

\usepackage{pgfplots}
\usepackage{tikz}   % ajout Abel
\usetikzlibrary{decorations.pathmorphing, calc, shapes.geometric, positioning, arrows.meta, shapes, quotes}
\usetikzlibrary{backgrounds}
\pgfplotsset{compat=1.18}

\theoremstyle{plain}

\newtheorem{theorem}{Theorem}
\newtheorem{lemma}{Lemma}
\newtheorem{proposition}{Proposition}
\newtheorem{corollary}{Corollary}
\theoremstyle{definition}
\newtheorem{assumption}{Assumption}

\newtheorem*{remark}{Remark}
\renewcommand{\leq}{\leqslant}
\renewcommand{\geq}{\geqslant}
\newcommand{\C}{\mathcal{C}}            % classe C
\renewcommand{\S}{\mathbb{S}}           % sphère
\newcommand{\Z}{\mathcal{Z}}            % cylindre
\newcommand{\Ra}{\mathcal{R}}           % Radon normalement mathscr [à voir]
\renewcommand{\d}{\textnormal{d}}       % différentiel
\renewcommand{\Pr}{\mathbb{P}}          % proba
\newcommand{\R}{\mathbb{R}}             % Réels
\newcommand{\N}{\mathbb{N}}             % naturels
\newcommand{\E}{\mathbb{E}}             % espérance
\renewcommand{\H}{\mathcal{H}}          % les Hilberts
\newcommand{\scal}[2]{\left\langle #1 , #2 \right\rangle}  %version erwan  %prod scalaire
\newcommand{\indep}{\perp\!\!\!\perp}                           % indépendance proba
\newcommand{\abs}[1]{\left|#1\right|}                           % valeur absolue
\newcommand{\norm}[1]{\left\|#1\right\|}                        % norme
\newcommand{\tnorm}[1]{{\left\vert\kern-0.4ex\left\vert\kern-0.4ex\left\vert #1
    \right\vert\kern-0.4ex\right\vert\kern-0.4ex\right\vert}}   %norme opérateur
\newcommand{\SW}{\operatorname{SW}}     % sliced wasserstein
\newcommand{\W}{\operatorname{W}}       % wasserstein
\newcommand{\SWQ}{\operatorname{SWQ}}   % algo swq
\newcommand{\SHCV}{\operatorname{SHCV}} % algo shcv
\newcommand{\hL}{\mathbf{h}_L}                   % control variates vector size L
\newcommand{\h}{\mathbf{h}}                   % control variates vector
\newcommand{\whL}{\overline{\mathbf{h}}_L}     % control variates vector orthonormalized
\newcommand{\supp}[1]{\operatorname{supp}\left(#1\right)}   %
\newcommand{\argmin}[1]{\underset{#1}{\arg\min} \;}   %
\newcommand{\kl}[2]{\operatorname{KL}\left(#1 \middle\| #2\right)} %divergence kullback liebler

\newcommand{\unif}{P}       % mesure uniforme sphère

\usepackage{soul}
\sethlcolor{yellow}

\title{\textbf{Computationally Efficient Minimax Estimation\\
of Sliced Wasserstein Distances}}

\author{
    Abel Douzal$^{1,2}$
    \qquad Aymeric Dieuleveut$^{1}$
    \qquad Erwan Scornet$^{2}$
    \\[0.6em]
    \small $^{1}$CMAP, École polytechnique
    \qquad
    \small $^{2}$LPSM, Sorbonne Université
}

\date{}

\begin{document}
\maketitle

\begin{abstract}
    Wasserstein distance can be used to measure the dissimilarity between probability measures, a prevalent question in machine learning problems. Due to its computational complexity, alternatives based on Sliced Wasserstein (SW) distance, estimated via projecting the two measures onto several directions, have been proposed. Recent works estimate SW distances via solving a linear regression problem with additional control variate functions.
    Following such approaches, we propose in this work a variant of the algorithm introduced in \cite{leluc2024sliced}.
    We first establish the minimax rate of convergence over the class of Sobolev probability distributions for estimating the Sliced Wasserstein distance. Our result is based on a new regularity transfer by Radon transform and the local inverse theorem for Sobolev functions.
    We prove  theoretically that our proposed estimator reaches the minimax rate of convergence over the class of Sobolev probability distributions.  Our analysis makes explicit an asymptotically sufficient scaling of the numbers of projections, control variates and resampling attempts, which have to grow with the sample size to yield the minimax rate. In particular, this result highlights that  default settings, where these hyperparameters were fixed independently of the sample size, do not guarantee convergence towards the true target value.
    We also analyze the time complexity of this algorithm and show that it is the fastest among the standard Sliced Wasserstein estimators reaching minimax rate of convergence. When the distributions are Sobolev $H^s$, our asymptotic time complexity in the number of samples is arbitrary close to a linear behavior, for  $s$ large enough. This proves that our procedure is not only  statistically optimal but also  computationally significantly better than any standard estimator of the literature.
\end{abstract}

\section{Introduction}
Dissimilarities or distances between probability distributions are widely used in machine learning or in data science, as many applications rely on them, \textit{e.g.}, generative modelling \citep{arjovsky2017wasserstein,deshpande2018generative,liutkus2019sliced}, differential privacy \citep{rakotomamonjy2021differentially} or conformal prediction \cite{xu2025wasserstein} \citep[see also the references in][]{kolouri2019generalized, petrovic2025repulsive}.

\subsection{Wasserstein distance}
A particular class of such metrics is Optimal-Transport distances with Wasserstein distances being the main example. Their main advantage compared to other dissimilarities (e.g., Total Variation distance, Kullback-Leibler divergence and its variants like Jensen-Shannon distance) is their good geometric properties: if their masses differ only locally, their distance remains small.

The $p$-Wasserstein distance $\operatorname{W}_p$ in dimension $d$ between two probability measures $\mu,\nu$ on $\R^d$ with finite $p$th moment is defined by
\begin{equation}
    \W_p(\mu, \nu)
    = \left(\inf_{\pi \in \Pi(\mu,\nu)}
        \int_{\R^d\times\R^d} \|x - y\|_2^p \,\d\pi(x,y)
      \right)^{\!\frac{1}{p}},
\end{equation}
where $\Pi(\mu,\nu)$ is the set of probability measures on $\R^d\times\R^d$ having marginals $\mu$ and $\nu$.
The interested reader can refer to \cite{villani2009optimal} and \cite{peyre2019computational} for a comprehensive synthesis of Optimal-transport theory and the main properties and algorithms used to estimate Wasserstein distances.

The computational cost is the main drawback of the Wasserstein distance. When computing (or approximating) the distance between two empirical probability measures composed of $m$ samples, the standard method has a time complexity scaling in $O(m^3\log(m))$ when the dimension is strictly greater than 1, making it practically intractable for even moderate sample sizes. The only case where the cost is computationally cheap is the one-dimensional setting, where the $p$-Wasserstein distance reformulates in terms of quantile functions $q_{\mu}$ and $q_{\nu}$ of the measures $\mu,\nu$ on $\R$ as
\begin{equation}
    \W_p^p(\mu,\nu)
    = \int_0^1 \left|q_\mu(s) - q_\nu(s)\right|^p \,\d s.
\end{equation}
In this one-dimensional scenario, the computational cost reduces to that of two sorting procedures, leading to a time complexity of  $O(m\log m)$. This motivates the introduction of other Optimal-Transport distances, significantly cheaper to compute, with good theoretical properties. One such variant is the Sinkhorn distance, an entropic-regularized Wasserstein distance introduced by  \cite{cuturi2013sinkhorn}, with time complexity $\widetilde{O}(m^2)$\footnote{A function $f(n)$ is said to be $f(n) = \tilde{O}(g(n))$, if it is dominated by $g(n)$ up to a polylogarithmic factor. }, which may still be prohibitive in large-sample settings. In this paper, we focus on another variant, the Sliced Wasserstein distance, which we will prove to be faster to compute than  the Sinkhorn distance.

\subsection{Sliced Wasserstein distance} The \textit{Sliced Wasserstein} ($\SW$) distance of even order $p\geq2$ between two probability measures $\mu,\nu$ on $\R^d$ was introduced by \cite{rabin2011wasserstein}. In its essence, it amounts to computing the mean of  unidimensional Wasserstein distances of probability measures $\mu$ and $\nu$ projected on random directions. More formally,  \cite{bonneel2015sliced} introduced  the following reformulation
\begin{align}
    \SW_p^p(\mu,\nu) = {\int_{\S^{d-1}} \W_p^p\left(\Ra_\theta\mu,\Ra_\theta\nu\right)\,\d\unif(\theta)},
    \label{eq_def_SW}
\end{align}
where $\unif$ is the uniform probability measure over $\S^{d-1}$ and $\Ra$ is the Radon transform as defined by \cite{helgason1999radon,wang2002note} or in Chapter 4 in \cite{rubin2015introduction}.
By a sligth abuse of terminology, following \cite{leluc2024sliced}, we will call $\SW_p^p$ a distance, even if it does not satisfy the triangle inequality.
For a function $f \in L^1(\R^d)$ with bounded support, its Radon transform $\Ra f$ at $(r, \theta)\in \Z =  \R \times \S^{d-1}$ is given by
\begin{equation}
    (\Ra f)(r, \theta) = (\Ra_\theta f)(r) \;=\; \int_{\theta^\perp} f(r\theta + u)\,\d u.
\end{equation}
This integral is taken over the affine hyperplane of $\R^d$ parameterized by the normal vector $\theta\in\S^{d-1}$ and the signed distance $r\in\R$ from the origin.

Due to its univariate projections, the Sliced Wasserstein distance has better computational properties than Wasserstein distance, while preserving some of its good theoretical properties \citep{bayraktar2021strong,nadjahi2020statistical}. Notably, for $p\geq1$, $\SW_p$ metrizes the weak convergence, together with convergence of the $p$-th moment, on the space of probability distributions with finite $p$-th moment \citep{nadjahi2021sliced}. Moreover on compact domains (\textit{e.g.} $\overline{B(0,R)}$), the topology induced by the Sliced Wasserstein and the Wasserstein distance are equivalent, since
\begin{equation*}
    \SW_p(\mu, \nu) \leq \W_p(\mu,\nu) \quad \text{and} \quad \W_p^p(\mu,\nu) \leq_{d,p,R} \SW_p(\mu,\nu)^{1/(d+1)},
\end{equation*}
see \cite{petrovic2025repulsive,park2025geometry}. Quite notably, this topology is different from those induced by Jensen-Shannon distances or the total variation norm.

The Sliced Wasserstein distance also enjoys additional theoretical properties that are not shared by the Wasserstein distance. In particular, Sliced Wasserstein kernels can be constructed for $p=1$ and  $p=2$ in any dimension, by exploiting the Hilbertian nature of $\sqrt{\SW_1}$ or of $\SW_2$, \citep{peyre2019computational,meunier2022distribution}. This contrasts with the Wasserstein distance $\W_2$, which is not Hilbertian as soon as $d \geq 2$. For instance, one may use the exponential kernel with parameter $\sigma>0$, defined for $p=1,2$ as
\begin{equation*}
    k(\mu,\nu) = \exp\left(-\frac{\SW_p^p(\mu,\nu)}{2\sigma^p}\right),
\end{equation*}
which makes it possible to apply standard kernelized methods on the space of probability measures \citep{kolouri2016sliced,peyre2019computational}. Quite notably, the Sliced Wasserstein distance with $p=2$ is of particular importance as it can be used for various tasks of arbitrary dimensionality such as regression, classification through kernel SVMs, dimensionality reduction through kernel PCA, and kernel mean embeddings, just to name a few \citep[see][for a survey and perspective]{muandet2017kernel}.

Sliced Wasserstein distance requires computing an integral in \eqref{eq_def_SW}, which generally has no closed form. To estimate Sliced Wasserstein distance in practice, we assume access to $m$ data samples for each distribution $\mu$ and $\nu$. For each distribution, the $m$ samples are assumed to be drawn \textit{i.i.d.} from the corresponding target distribution. Denoting by $\mu_m$ and $\nu_m$ the empirical measures, our goal is to estimate the SW distance between $\mu$ and $\nu$ based on $\mu_m$ and $\nu_m$. An estimate can be proposed via a Monte-Carlo approach for estimating the spherical integral in \eqref{eq_def_SW}, via sampling $\theta_1, \hdots, \theta_n$ uniformly on $\S^{d-1}$.
Few works have studied the convergence of existing estimators toward the true quantity of interest $\SW_p^p(\mu, \nu)$, but rather focused on studying convergence toward the quantity based on the empirical measures $\SW_p^p(\mu_m, \nu_m)$. The only work that we could find establishing such results is \cite{nadjahi2020statistical}, which provides in Corollary S4, a bound for the standard Monte-Carlo estimator of the distance Sliced Wasserstein, depending on the number of sampled directions and number of data points.

\paragraph*{Related work}
Several methods exist to estimate
the Sliced Wasserstein distance, for instance the naive Monte-Carlo procedures (SW-MC) that estimate the integral in \eqref{eq_def_SW} via Monte-Carlo. Other approaches mix Monte-Carlo and control variate methods. They consist in regressing the function to be integrated against some control variates (functions on the sphere $\S^{d-1}$), with either a single \citep[][]{nguyen2024sliced}, or more control variates \citep{leluc2024sliced}. All previous approaches can be refined using Quasi Monte-Carlo estimates \citep{nguyen2024quasi}. Finally, Gaussian approximations \citep{nadjahi2021fast} constitute a slightly different procedure: for $\SW_2^2$, they approximate the one-dimensional projections of the centered probability measures by Gaussians parameterized by their second moment (their means being zero after centering). These works also propose  time complexity analyses, which depend on the hyperparameter choices.

\subsection{Contributions and Outline}

In this paper, we propose a variant of the algorithm developed by \cite{leluc2024sliced} to compute the Sliced Wasserstein distance, based on control variate methods. We introduce a stabilization step, parameterized by an  hyperparameter $k$, which consists in drawing at most $k$ successive Monte-Carlo samples on the sphere until the corresponding empirical Gram matrix is well conditioned.

We establish the minimax rate of convergence for estimating $\SW_p^p(\mu, \nu)$ when $\mu$ and $\nu$ belong to a specific class of Sobolev measures. Unlike most existing works, we establish upper bounds on the rate of consistency for our proposed algorithm toward the true quantity of interest $\SW_p^p(\mu, \nu)$.  On a specific class of Sobolev measures, for a proper hyperparameter choice, we prove that our algorithm reaches the minimax rate of consistency, and we establish its corresponding time complexity.

We extend the existing analysis of other standard algorithms used to estimate $\SW_p^p(\mu, \nu)$ and prove that they reach minimax rates of consistency. We also establish their corresponding time complexity.
Our aim is then to compare the time complexities of the different algorithm for hyperparameters choices that lead to minimax rate of convergence. To the best of our knowledge, this approach of combining statistical and time complexity analyses is new in the field. We then establish that our proposed method has the best time complexity among all standard algorithms, with a complexity that is almost linear in the number of samples $m$ when the regularity $s$ of the measures $\mu, \nu$ belonging to the Sobolev space $H^s$ tends to infinity. We summarize our contributions as follows.
\begin{itemize}
    \item In Section~\ref{sec:framework}, we present Algorithm~\ref{algo_swq}, a new algorithm inspired from \cite{leluc2024sliced}, which estimates $\SW_p^p(\mu,\nu)$ based on $L$ control variates, with a newly introduced stabilization strategy.
    \item We provide in Theorem~\ref{theo:minimax-rates} the minimax rate for a specific Sobolev-type hypothesis class for estimation of $\SW_p^p(\mu,\nu)$.
    \item We state our main result in Theorem~\ref{theo:main} proving that our algorithm reaches minimax rate of convergence on a class of Sobolev probability measures when the number $L$ of control variates, the number $n$ of projections, and the number $k$ of resampling step grow to infinity with the sample size $m$. We also establish the time complexity of our minimax algorithm in $\widetilde{O}(m^{1+\delta(s,d)})$ where $\delta(s,d)$ can be arbitrary small for $s$ large enough, where $s$ is the index of the Sobolev class to which the probability measures $\mu$ and $\nu$ belong.
    \item
    In Section~\ref{sec:discussion}, we carry out an analysis of the time complexities of algorithms calculating main Optimal-Transport metrics, when their hyperparameters are tuned so that they reach  their minimax rate of consistency. Based on this analysis, and Theorem~\ref{theo:main}, we prove that our algorithm, introduced in Section~\ref{sec:framework}, has the best time complexity among all standard algorithms listed in Section~\ref{sec:discussion}.
    \item The proof of our  main result, Theorem~\ref{theo:main}, relies on a new analysis of a Monte-Carlo quadrature with growing number of control variates, which constitutes in itself an original contribution. More precisely, we prove in Theorem~\ref{theo:olsmc-noisy-general-bound} of  Section~\ref{chapter:noisy-olsmc-extension}, a nonasymptotic Monte-Carlo quadrature result in a noisy setting, for $L^1$ convergence with a heteroscedastic control of the noise.
\end{itemize}

Our analysis is based on multiple steps. A minimax lower bound is provided in Supplementary Material, Section~\ref{annexe:minimax-lower-bound}, relying on a Le Cam's two-point argument for a specific Sobolev-type hypothesis class. The minimax upper bound is derived as a consequence of the more general nonasymptotic Monte-Carlo quadrature result in noisy setting that we state and prove in Section~\ref{chapter:noisy-olsmc-extension}, which itself relies on a resampling procedure that allows to control the lower eigenvalue of the Gram matrix, with a control provided by a matrix-Chernoff bound from \cite{tropp2015introduction}. This result is interesting on its own since it can be applied in various settings. To show that the Sobolev control over probability densities is transferred to the spherical integrand, we establish a Sobolev-regularity transfer result in Supplementary Material, Section~\ref{sec:regularity-transfer}, necessitating a Sobolev version of the local inverse theorem from \cite{krantz2002implicit} and its extension to the parametric case, together with a regularity transfer theorem for Radon transform stated in \cite{natterer2001mathematics}. Most of the proofs are postponed to Supplementary Material.

\section{Framework and Algorithm} \label{sec:framework}

\subsection{General setting}
\label{annexe:notations}
Throughout the paper, we let $\mu, \nu \in \mathcal{P}(\R^d)$ be two probability measures on $\R^d$ having densities and finite order $p$ moments. By a slight abuse of notation, we also use $\mu$ and $\nu$ to denote their density. Throughout, we assume that $d\geq 2$, since the Wasserstein distance can be computed efficiently for $d=1$. We assume to be given a set of independent and identically distributed (\textit{i.i.d.}) random variables $x_1^\mu, \hdots, x_m^\mu$ with density $\mu$, and a set of \textit{i.i.d.} random variables $x_1^\nu, \hdots, x_m^\nu$, with density $\nu$. The corresponding discrete measures are defined as
\begin{align}
\mu_m = \frac{1}{m}\sum_{i=1}^m \delta_{x_i^\mu}, \quad \textrm{and} \quad  \quad \nu_m = \frac{1}{m}\sum_{i=1}^m \delta_{x_i^\nu}.
\label{eq_def_empirical_measures}
\end{align}
We are seeking an estimator of the quantity $\SW_p^p(\mu,\nu)$ for all even integer $p \geq 2$, based on the empirical distributions $\mu_m$ and $\nu_m$. Our approach is based on the following reformulation of the Sliced Wasserstein distance:
\begin{align}
    \SW_p^p(\mu,\nu)
    &= \int_{\S^{d-1}} \W_p^p(\Ra_\theta\mu, \Ra_\theta\nu) \d \unif(\theta) \nonumber \\
    &= \int_{\S^{d-1}} \int_{[0,1]} \left| q_{\Ra_\theta{\mu}}(r) - q_{\Ra_\theta{\nu}}(r) \right|^p \d r \d\unif(\theta) \label{eq_sw_quantile_expression}\\
    &= \norm{f^p}_{L^1\left(\S^{d-1}\right)},  \label{eq_monte-carlo_swp}
\end{align}
where $\unif$ is the uniform probability measure over $\S^{d-1}$ and
\begin{equation*}
    f^p: \theta\in \S^{d-1} \mapsto  \int_0^1 \abs{q_{\Ra_\theta \mu}(r) - q_{\Ra_\theta \nu}(r)}^p \d r = \W_p^p(\Ra_\theta\mu, \Ra_\theta\nu).
\end{equation*}
Letting
\begin{align*}
    f_m^p(\theta) &= \W_p^p(\Ra_\theta\mu_m, \Ra_\theta\nu_m),
\end{align*}
our goal is to use $f_m^p$ to estimate $\SW_p^p(\mu,\nu)$ by considering a quadrature problem of $f^{p}$, \textit{i.e.} the problem of determination of the integral of $f^p$. To this aim, we use the control variate method described below.

\subsection{Control variates}
The method we use for quadrature is the classical method called \textit{separation of the main part} or \textit{control variates}. This method reaches minimax rates for quadrature (in non-noisy setting) of functions in Sobolev classes [see Theorem 3 in \cite{novak2016some}, which references \cite{bakhvalov2015approximate}]. The control variate method is also used to reduce the variance of Monte-Carlo estimates by minimization of the OLSMC \citep[see, e.g., Section 3 in][]{leluc2024sliced} in the particular case of Sliced Wasserstein \citep[see][]{portier2019monte}.
Let $(\S^{d-1}, \mathcal{B}(\S^{d-1}), \unif)$ be the probability space where $\unif$ is the uniform probability measure over $\S^{d-1}$. Recall that our aim is to estimate $\SW^p_p(\mu, \nu)$. By \eqref{eq_monte-carlo_swp}, this amounts to estimate the integral of the function $g=f^p$ with respect to $\unif$, denoted by
\begin{equation*}
 P(g) = \int_{\S^{d-1}} g \; \d\unif.
\end{equation*}
According to the definition of $f$, we have $g \in L^2(\S^{d-1}, \unif)$, which ensures that $P(g)$ is finite.
Besides, due to the symmetry of Radon transform, we have
\begin{align}
g \in L^2_e(\S^{d-1}, \unif) = \{   u\in L^2(\S^{d-1}, \unif) \; : \; \forall \theta \in \S^{d-1},  u(\theta) = u(- \theta)\}.
\end{align}

Control variates are the first elements (excluding the constant which is the degree zero) $h_1, \hdots, h_L$ of a family such that $(1, h_1, h_2, \hdots)$ is a generating family of  the Hilbert space $L_e^2(\S^{d-1}, \unif)$, denoted by $(h_l)_{l \in \N^\star}$, such that for all $l \in \N^\star$, $P(h_l)=0$.

Throughout the paper, we take as control variates \textit{spherical harmonics} of even degree on $\S^{d-1}$. To define them, let us introduce, for all $d, \ell \in \N$, the dimension
\begin{equation*}
    N(d,\ell) = \binom{d+\ell-1}{\ell} - \binom{d+\ell-3}{\ell-2}
\end{equation*}
of the space spanned by spherical harmonics of degree $\ell$ on $\S^{d-1}$ (excluding the degree zero which is the intercept). Then the \textit{spherical harmonics} on $\S^{d-1}$, which form an eigenbasis of the Laplace Beltrami operator $-\Delta_{\S^{d-1}}$ \citep[see Theorem 1.5.1 in][for details]{dai2013approximation}, are denoted by
\begin{equation*}
    \{Y_{\ell,m}\}_{\ell\in \N,~ m\in \{1,\dots, N(d,\ell)\}}.
\end{equation*}

The resulting basis of $L_e^2\left(\S^{d-1}\right)$ is
\begin{equation*}
    \{Y_{2\ell,m}\}_{\ell \in \N,m \in \{1, \hdots, N(d, 2\ell)\}},
\end{equation*}
with $\lambda_{\ell} = (2\ell)(2\ell+d-2)$ the associated eigenvalue of $-\Delta_{\S^{d-1}}$.
Note that we have considered only spherical harmonics of even degree to match the symmetry condition imposed on $g$ (see details in Supplementary Material, Section~\ref{annexe:laplacian}). The set of indices $(\ell,m)$ where $\ell\in\N^\star$ and $m\in\{1,\dots, N(d,2\ell)\}$ is equipped with the inherited lexicographical order on $(\lambda_{\ell},m)$, which is a strict total order since $\lambda_{\ell} = (2\ell)(2\ell+d-2)$.
Therefore, we constitute an exhaustion of this Hilbert basis by truncation at the $L$-th element corresponding to the non-decreasing frequency truncation at $\Lambda(L)$. The associated set of indices $(\ell, m)$ is denoted $\mathcal{I}_L$. We use here the nonstandard convention of calling the eigenvalue, rather than its square root, the frequency.
Then the first $L$ control variates are given by
\begin{equation*}
    (h_l)_{1 \leq l \leq L} = (Y_{2\ell,m})_{ (\ell,m) \in \mathcal{I}_L},
\end{equation*}
where the functions $h_l$ are ordered via the lexicographic order on $(\lambda_{\ell},m)$.  To ease notations, we let $\hL = (h_1, \hdots, h_L)^\top$.

\subsection{Variance reduction}
The control variates method yields a variance reduction compared to standard Monte-Carlo estimators. To see this, recall that, taking $n$ \textit{i.i.d.}  points $x_1, \dots, x_n \sim \unif^{\otimes n}$ of $\S^{d-1},$ the standard Monte-Carlo estimate of $P(g)$ is
\begin{equation*}
    P_n(g) = n^{-1} \sum_{i=1}^n g(x_i),
\end{equation*}
with variance $\mathbb{V}[P_n(g)] = \mathbb{V}[g]/n$. On the other hand, the $L$ control variate method leads to the estimator
 \begin{align}
   P_n(g,\beta) = \frac{1}{n}\sum_{i=1}^n \left(g(x_i) - \beta^\top \h_L(x_i)\right),
     \end{align}
     where $\beta\in\R^L$.
As for the Monte-Carlo estimator, $P_n(g,\beta)$ is  an unbiased estimator of $P(g)$, since we assumed that all control variates $h_\ell$ satisfy  $P(h_{\ell})=0$. Moreover, this estimate has a variance
\begin{align}
    \frac{P\left((g - \beta^\top \h_L - P(g-\beta^\top \h_L))^2\right)}{n},
\end{align}
which is lower than that of the Monte-Carlo estimate for the optimal choice of $\beta^{\star}$ given by
\begin{align}
    \beta^\star \in \underset{\beta\in \R^L}{\arg\min } \; P\left((g - P(g) - \beta^\top\h_L)^2\right). \label{eq_control_variate_optim_problem}
\end{align}
An approximation of $\alpha^\star = P(g)$ and of $\beta^{\star}$ can be found by solving the non-noisy \textit{Ordinary Least Squares Monte-Carlo} (OLSMC) problem, defined as
\begin{equation*}
    (\alpha_{n,L},\beta_{n,L}) = \underset{\substack{\alpha \in \R \\ \beta \in \R^L }}{\arg\min} \; P_n\left((g - \alpha - \beta^\top \h_L )^2\right),
\end{equation*}
which corresponds to a \textit{least squares problem with random design}. The solution $\alpha_{n,L}$ is then an estimate of the quantity of interest $P(g)$.

In our setting, we do not have access to $g=f^p$ but rather to the estimate $f_m^p$ built on $m$ \textit{i.i.d.} samples. A naive Monte-Carlo approach would lead to a suboptimal variance, as described above. Thus, inspired by the control variate method, we are interested in solving the following problem
\begin{align}
    (\alpha_{m, n, L}, \beta_{m, n, L}) = \underset{\substack{\alpha \in \R \\ \beta \in \R^L }}{\arg\min} \left[ \sum_{j=1}^n \left[f_{m}^p(\theta_j) - \alpha - \beta^\top \h_L(\theta_j)\right]^2\right],
    \label{def_optim_pb_alpha}
    \tag{OLSMC}
\end{align}
where $(\theta_1, \cdots, \theta_j, \cdots, \theta_n) \sim \unif$ are $n\in \N$ \textit{i.i.d.} data-points on the sphere $\S^{d-1}$. Our proposed algorithm, detailed below, is designed to solve this optimization problem.

\subsection{Algorithm}
Our procedure to estimate $\SW_p^p(\mu,\nu)$ is described in Algorithm~\ref{algo_swq} below.
We consider the first $L$ control variates described in the previous section, where $L$ is a hyperparameter of the method, whose impact is analyzed in the next section.
We sample $n$ points uniformly at random on $\S^{d-1}$. We use these points to evaluate the control variates (yielding the matrix $H_{n,L}$ defined below) and the function of interest $f_m^p$ (yielding the vector $f_{m,n}^p$ defined below). We then solve the \eqref{def_optim_pb_alpha} optimization problem. Our algorithm, which depends on a number of resamples $k$, returns
\begin{equation*}
    \SWQ_p^p(\mu_m,\nu_m ;L,n,k) = \alpha_{m,n,L},
\end{equation*}
an estimate of $\SW_p^p(\mu,\nu)$.

\begin{algorithm}[htbp]
\caption{$\SWQ_p^p(\mu_m, \nu_m ;L,n,k)$}\label{algo_swq}
\Input{$m$ data points $\{x_i^\mu \}_{1\leq i \leq m}, \{x_i^\nu\}_{1\leq i \leq m} \in \R^d$\\ yielding the empirical measures $\mu_m, \nu_m$.\\ $L$ control variates $\h_L=(h_l)_{1\leq l \leq L} = (Y_{2\ell,m} )_{1\leq \ell \leq L \; , \; 1\leq m \leq N(d,2\ell)}$.\\ Number $n$ of sampling points.\\ Number $k$ of $n$-batch resampling attempts}
\BlankLine
\(i=0\)\;
\Repeat{\(i=k\)}{
  \textbf{Sample} \(\theta_1^i, \cdots, \theta_n^i \overset{iid}{\sim} \unif^{\otimes n}\)\;
  \textbf{Compute} \(\displaystyle \widehat{\Sigma}_n^i = \frac1n \sum_{j=1}^n (1,\hL(\theta_j^i))^\top(1,\hL(\theta_j^i)) \label{calcul-gram}\) \;
  \If{\(\lambda_{\text{min}}(\widehat{\Sigma}_n^i)\geq\frac12\) \label{conditionnement}}{
    \textbf{Compute} \(\displaystyle H_{n,L}=\left[{\h_L}\left(\theta_j^i\right)^\top\right]_{1\leq j \leq n}\)\;
    \textbf{Evaluate} via sorting\;
    \(\displaystyle f_{m,n}^p = \left[\frac{1}{m}\sum_{s=1}^m\left( q_{\Ra_{\theta_j^i}\mu_m}\left(\frac{s}{m}\right) - q_{\Ra_{\theta_j^i}\nu_m}\left(\frac{s}{m}\right) \right)^p\right]_{1\leq j \leq n}\) \label{evaluate-sort} \;
    \textbf{Solve} \(\displaystyle \left(\alpha_{m,n,L},\beta_{m,n,L}\right)\in \underset{\alpha,\beta}{\arg\min}\left\|f_{m,n}^p-\alpha\,\boldsymbol{1}_n-  H_{n,L}\beta \right\|_2^2\) \label{olsmc-solve}\;
    \textbf{Return} \(\alpha_{m,n,L}\)\;
    \textbf{Stop}\;
  }
  \(i \leftarrow i+1\)\;
}
\textbf{Sample} \(\theta_1^{k+1}, \cdots, \theta_n^{k+1} \overset{iid}{\sim} \unif^{\otimes n}\) \label{deb-fallback}\;
\textbf{Compute} via sorting\;
\(\displaystyle \hat\alpha_{m,n} = \frac{1}{n}\sum_{j=1}^n\frac{1}{m}\sum_{s=1}^m\left( q_{\Ra_{\theta_j^{k+1}}\mu_m}\left(\frac{s}{m}\right) - q_{\Ra_{\theta_j^{k+1}}\nu_m}\left(\frac{s}{m}\right) \right)^p\)\;
\textbf{Return} \(\displaystyle \alpha_{m,n,L} = \hat\alpha_{m,n}\) \label{fin-fallback}\;
\textbf{Stop}\;
\end{algorithm}

In a nutshell, Algorithm~\ref{algo_swq} resamples $n$ uniforms points on the sphere until their empirical Gram matrix is well-conditioned (which notably ensures that the covariates $\h_L(\theta_j)$ are linearly independent) and compute OLSMC estimator on those points. If no resampling satisfies this property after $k$ iterations, one resort to the default computation of $\SW_p^p$ via mean estimation $\hat{\alpha}_{m,n}$.

Algorithm~\ref{algo_swq} is composed of two parts. The first one is used only when the Gram matrix is well-conditioned; on such event, it is essentially the same as $\SHCV$, the one proposed by \cite{leluc2024sliced}. The second part is new: when none of the $k$ attempts yields a well-conditioned Gram matrix, we use a fallback estimator which is a simple Monte-Carlo mean estimator.

Evaluation of spherical harmonics of a given degree $\ell$ costs essentially $O(\ell)$, using Gegenbauer polynomials \citep[see][]{atkinson2012spherical,dutordoir2020sparse,leluc2024sliced}.
Thus the global time complexity of computing the Gram matrix (line \ref{calcul-gram}) is $O(nL^2)$. The time complexity of each sampling step is $O(dn)$, and computing the lower eigenvalue of the Gram matrix (line \ref{conditionnement}) takes $O(L^3)$. All these steps are repeated at most $k$ times giving a time complexity at most
\begin{equation*}
	O(dkn + knL^2 + kL^3).
\end{equation*}
On a good conditioning event, the time complexity of \textbf{Evaluate} (line \ref{evaluate-sort}) is $O(md + m \log(m))$, which directly results from the computational cost of computing projections in $d$-dimensional space and sorting the obtained lists. Since Algorithm~\ref{algo_swq} uses $n$ projection-sorting operations (one per $\theta_j$), the time complexity of the total step \textbf{Evaluate} in Algorithm~\ref{algo_swq} is $O(mn(d + \log(m)))$. Moreover, by standard pivot algorithm, the time complexity of the step \textbf{Solve} (line \ref{olsmc-solve}) in Algorithm~\ref{algo_swq} is $O(nL^2 + L^3)$.
The fallback part of Algorithm~\ref{algo_swq} (lines \ref{deb-fallback} to \ref{fin-fallback}) costs $O(mn(d + \log(m)))$, giving the total time complexity of Algorithm~\ref{algo_swq}:
\begin{equation}
    O\left( k(dn+nL^2+L^3) + mn(d + \log(m))\right).
    \tag{Com}
    \label{eq:complexity}
\end{equation}

Intuitively, large values of $L$ are computationally costly (overall time complexity being cubic with $L$) but yield more accurate estimation of $\SW_p^p(\mu,\nu)$. In Section~\ref{sec_theory}, we analyze the performances of Algorithm~\ref{algo_swq} as a function of $L$, $k$ and $n$.

\begin{remark}
    Note that more efficient (and more complex) algorithms exist to compute the lower eigenvalue at a given precision. However, since this term is not the critical one in our final bound, we do not explore this route further. % we keep it in $O(L^3)$.
\end{remark}
\begin{remark}
    In our algorithm, the first quantity of interest is $\alpha$. However, our algorithm computes $\beta$ at no extra cost when one of the first $k$ draws are used. This is of particular interest for gradient flow analyses \cite{leluc2024sliced}.
\end{remark}

\section{Theoretical analysis }
\label{sec_theory}
In this section, we analyze the risk of the estimator $\SWQ_p^p(\mu_m,$ $\nu_m ; L,n,k)$ produced by  Algorithm~\ref{algo_swq}, compared to the true quantity $\SW_p^p(\mu,\nu)$, as a function of its hyperparameters: the number $L$ of control variates, the number $n$ of projected directions and the number $k$ of resampling. To this aim, we impose that the two distributions $\mu$ and $\nu$ belong to a smooth class of functions. For this class of functions, we establish the minimax rate of convergence. We then prove that a proper choice for the hyperparameters $L,n,k$ yields an estimator $\SWQ_p^p(\mu_m, \nu_m ; L ,n,k)$ that reaches the minimax rate of consistency, and establish its time complexity, polynomial in $m$.

\subsection{Assumptions}
Recall that we assume that  probability measures have densities, and that we identify the measures and their densities. We first state an assumption on the support and on the probability measures.
\begin{assumption}\label{hyp:support}
    Let $\Omega = {B(0,R/2)}$. On $\R^d \setminus \Omega$, we have $\mu=\nu=0$. Besides, for all open set $U$ such that $\bar{U} \subset \Omega$,
    $$\operatorname*{ess\,inf}_{x\in U} \min\{\mu(x),\nu(x)\}>0.$$
\end{assumption}

Consequently $\supp{\mu} = \supp{\nu} = \overline{\Omega}$. Without assuming any sort of regularity for the two probability measures $\mu$ and $\nu$, there is no guarantee that the control variate methods has a lower variance than a standard Monte-Carlo procedure. A consequence of Assumption~\ref{hyp:support} is that $\mu, \nu$ have finite $p$-th moments, which is the standard assumption on unbounded probability measures for the $\W_p$ distances to be well-defined. In our work, we quantify the regularity of the probability densities by using the following definition of Sobolev space of order $s\geq 0$, as already introduced in \cite{natterer2001mathematics}:
\begin{align}
 H^s(\Omega) = \left\{ g\in L^2(\R^d) \;: \; \norm{\left(1-\Delta\right)^{s/2}g}_{L^2\left(\R^d\right)}<\infty \; \text{and} \; \operatorname{supp}(g) \subset \bar{\Omega}\right\},
\end{align}
with $\Delta$ being the Laplacian operator on $\R^d$.
\begin{assumption}\label{hyp:regularity}
    For some $s > 3/2$, we have $\mu, \nu \in H^s(\Omega)$. Besides, there exists a neighborhood $V$ of the boundary $\partial \Omega$ such that \(\mu|_V = \nu|_V\).
\end{assumption}

The first step of our analysis is to  prove a regularity transfer result for the Sliced Wasserstein integrand. To this aim, we draw inspiration from \cite{natterer2001mathematics}, which carries out a general analysis of the Sobolev regularity transfer by Radon transform. In his work,  \cite{natterer2001mathematics} imposes conditions on the boundedness of the support of distributions and a Sobolev regularity with a null condition on the boundary of the support. In our specific analysis of the Sliced Wasserstein integrand, we need an additional  control of the transfer of Sobolev regularity by inversion of the cumulative distribution functions (\textit{i.e.} quantile functions), as shown in \eqref{eq_sw_quantile_expression}.  This transfer of regularity by inversion is ensured by the local inversion theorem for Sobolev classes \citep[see][]{krantz2002implicit,inci2013regularity}. The transition from local to global Sobolev regularity necessitates an additional assumption on the behavior of the two densities near the boundary, implied by the second part of Assumption~\ref{hyp:regularity}. Besides, note that Assumption~\ref{hyp:support} can be relaxed by replacing the support assumption by a decay constraint  \citep[see][]{rubin2015introduction}. Under this relaxed hypothesis, the equality of densities on a boundary neighborhood can also be relaxed by a weighted Sobolev regularity constraint. Finally, under Assumption~\ref{hyp:support}, the second part of  Assumption~\ref{hyp:regularity} can be satisfied via reasonable  modification of the two probability measures by, for instance, extending them smoothly on a slightly larger support such that they equal on the boundary of this new support.

\subsection{Main results}
We now state a minimax rate theorem for $\SW_p^p$ in our setting.  For two probability measures $\mu, \nu$ on $\Omega$, we let $f_{\mu, \nu}^p : \theta \mapsto \W_p^p\left(\Ra_\theta\mu, \Ra_\theta\nu\right)$. We also write $a \asymp_{\gamma} b$ if there exists two constants $c_{\gamma}$ and $C_\gamma$ depending on $\gamma$ such that $b c_\gamma \leq a \leq b C_\gamma$.

\begin{theorem}[Minimax rate]\label{theo:minimax-rates}
    Let $s>\frac{3}{2}, p\in 2\N^\star, d\geq 2$ and $R, N >0$. Let $\mathcal{A}$ be the class of (possibly random) algorithms and let
\begin{equation*}
    \mathcal{P}_N^{s,d,p,R} = \left\{ (\mu, \nu) \textit{ verifying Assumptions~\ref{hyp:regularity}, \ref{hyp:support}} \textit{ s.t. } \norm{f_{\mu, \nu}^p}_{H^{s+\frac{d-1}{2}}(\S^{d-1})}\leq N\right\}
\end{equation*}
be the family of probability measures associated with the constants $s,d,p,R,N$.
Denote for $(\mu,\nu)\in \mathcal{P}_N^{s,d,p,R}$ the set $\mathcal{D}_m(\mu,\nu)$ of two independent \textit{i.i.d.} samples of size $m\in\N$ distributed as $\mu^{\otimes m}\otimes \nu^{\otimes m}$. Then,
    \begin{equation}
     \inf_{A\in \mathcal{A}} \sup_{ (\mu, \nu) \in \mathcal{P}_N^{s,d,p,R}} \E\left[ \abs{\SW_p^p(\mu,\nu) - A(\mathcal{D}_m(\mu, \nu))}\right] \asymp_{s,d,p,R,N} \frac{1}{\sqrt{m}}.
    \end{equation}
\end{theorem}

The proof is postponed to Section~\ref{sec:regularity-transfer} of the Supplementary Material. Our proof consists of a Le Cam's two-point argument
\citep[see Theorem 2.2 in][for more details]{tsybakov2009nonparametric}.
The work most closely related to ours is that of \cite{Manole2022} which establishes minimax rates of consistency for non-smooth probability measures. Instead, we state in Theorem~\ref{theo:minimax-rates} a minimax rate for the specific smooth class $\mathcal{P}_N^{s,d,p,R}$. Surprisingly, the two rates are the same, which shows that additional smoothness of the measures does not improve rates of convergence. Both proofs use a general Le Cam technique, but the construction of the two hypotheses differ. Indeed,  \cite{Manole2022} use non-smooth probability measures with unidimensional support, whereas our construction involves $\C^\infty_c$ radial measures.

We now state our main theorem, which establishes that the estimator produced by Algorithm~\ref{algo_swq} reaches minimax rates of consistency provided proper hyperparameter choices, while having a polynomial time complexity. To this aim, let us denote for $d\geq 2$,
\begin{equation*}
    \delta(s,d) = \left(\frac{s}{d-1} +\frac{3}{2}\right)^{-1}.
\end{equation*}
We write $a=\widetilde{O}(b)$ when there exists $\alpha\geq 0$ such that $a = O(b (\log(b))^{\alpha})$.
Both theorems are stated for $d\geq 2$, the case $d=1$ (degenerate case for spherical harmonics) being easily tackled by exact computation od a  standard discrete unidimensionnal Wasserstein distance of cost $O(m\log m)$.
\begin{theorem}[Minimax-rate optimality and time complexity]{}
\label{theo:main}
    Let $s>\frac{3}{2}, d,m\in\N^\star, d\geq 2, \;  p\in 2\N^\star$ and $R, N>0$.
    Let
    \begin{equation*}
        L^\star=  \lfloor Cm^{\delta(s,d)/2} \rfloor, \quad  n^\star = \lfloor m^{\delta(s,d)} \rfloor, \quad k^\star = \left\lfloor \max\left(\left(\frac{1 - \delta(s,d)}{2}\right) \log_2(m),1\right) \right\rfloor,
    \end{equation*}
    for some constant $C>0$ depending on $d$.
    Then the estimator $\SWQ_p^p(\mu_m, \nu_m; L^\star,n^\star,k^\star)$ defined in Algorithm~\ref{algo_swq} reaches the minimax rate of convergence over the class $\mathcal{P}_N^{s,d,p,R}$, that is,
    \begin{equation*}
        \sup_{ (\mu, \nu) \in \mathcal{P}_N^{s,d,p,R}} \E\left[\left|\SW_p^p(\mu, \nu) - \SWQ_p^p(\mu_m, \nu_m ;L^\star, n^{\star},k^\star) \right|\right] = O_{s,d,p,R,N} \left( \frac{1}{\sqrt{m}}\right),
    \end{equation*}
    with time complexity $ \widetilde{O}(m^{1+\delta(s,d)})$.
\end{theorem}

The proof is postponed to Section~\ref{sec:proof-main}. To the best of our knowledge, Theorem~\ref{theo:main} is the first to establish the minimax optimality of Algorithm~\ref{algo_swq} on the class $\mathcal{P}_N^{s,d,p,R}$ of probability measures, provided the number of control variates $L$, the number of projections $n$ and the number of resamples $k$ are adequately chosen, as a function of the number of samples $m$.
Our result highlights the importance of adaptive hyperparameter selection based on the regularity of the two measures $\mu$ and $\nu$. This contrasts with previous works, notably that of \cite{leluc2024sliced,nguyen2024sliced}, whose methods based on a fixed hyperparameter choice have sub-optimal convergence rates, as discussed in Section~\ref{sec:discussion}.

Our analysis also establishes the time complexity of Algorithm~\ref{algo_swq}, which behaves as $m^{1+\delta(s,d)}$. This complexity is almost linear when the two probability measures belong to  $H^s$ with $s$ large enough and with a uniformly bounded Sobolev norm. In this case, our proposed algorithm approaches the optimal time complexity of any algorithm having to read $m$ samples.

\section{Discussion}\label{sec:discussion}
We compare in this section the time complexity in the best theoretical statistical regime of several methods that can be used to estimate the Sliced Wassestein distance. More precisely, for each method, we find the hyperparameters that minimize the best existing upper bound of the risk of the given method and then compute the time complexity of the method for these hyperparameters.
Our aim is not to do a precise comparison of all methods since, depending on availability, we may use different types of upper bounds (typically $L_1$ or probability). Instead, we aim at understanding which algorithm has the overall best time complexity when hyperparameters are chosen to minimize its risk. We consider the common framework in which probability measures are assumed to have a bounded support and  a finite $p$th moment. We compare several algorithms for computing the Sliced Wasserstein distance, namely our SWQ method, the SHCV from \cite{leluc2024sliced} and the standard Monte-Carlo method.
All time complexities are gathered in Table~\ref{tab:methodes} and their associated exponents are plotted in Figure~\ref{fig:time-complexity-exponents} for easier visualization. Before presenting Table~\ref{tab:methodes}, we give a brief analysis of the assumptions and the nontrivial steps leading to it.

\subsection{Wasserstein distance}
Computing $\W_p^p$ based on $m$ data samples can be treated by solving a minimum-cost flow problem on a dense bipartite graph \citep[see, e.g.,][]{orlin1988faster}, which has a time complexity of  $O(m^3\log(m))$. This problem can also be solved in $O(m^3)$ time using the Jonker-Volgenant algorithm \cite{jonker1987shortest} which provides a particularly efficient implementation for dense graphs, based on shortest-augmenting-path variants of the Hungarian method \citep[see][]{kuhn1955hungarian,tomizawa1971some,edmonds1972theoretical}.

These two approaches compute exactly $\W_p^p(\mu_m,\nu_m)$ via an estimator reaching minimax rates, up to a poly-logarithmic term. Indeed, according to Theorem 3.11 and Theorem 3.8 in \cite{hundrieser2024empirical}, noting $\alpha_p = \min(p,2)$,
\begin{align*}
    \E\left[\abs{\W_p^p(\mu_m,\nu_m) - \W_p^p(\mu,\nu)}\right]
    \lesssim
    \begin{cases}
        m^{-1/2},           &d<2\alpha_p,\\
        m^{-1/2}\log m,     &d=2\alpha_p,\\
        m^{-\alpha_p/d},    &d>2\alpha_p,
    \end{cases}
\end{align*}
which reaches minimax rates up to poly-logarithmic factors when $d\leq 2 \alpha_p$ \citep[see Theorem 22 in][]{manole2024sharp}.

A more involved approach relies on the main result of \cite{10353212,brand2023deterministicalmostlineartimealgorithm} (Theorem 1.1) which provides a derandomized version of the algorithm of \cite{9996881} to compute minimum weight of bipartite perfect b-matching, which corresponds to the discrete Optimal-Transport problem. This de-randomized method gives the same time complexity upper bound terms, but with a non-random time complexity. As far as we know, neither the derandomized nor the randomized algorithm has been implemented, \textit{a fortiori} for estimating Wasserstein distance \citep[some elements of implementation are presented in][]{kavi2024partial}.

To the best of our knowledge, the following result that derives from this min-flow algorithm, and the associated time-precision tradeoff, is new.

\begin{proposition}[Quadratic Wasserstein]\label{prop:quadratic-wasserstein}
    For all $p,d\in\N^\star$, there exists an estimator with rate of consistency $m^{-1/2}$ of $\W_p^p$, on the class of pairs of probability measures $\mu, \nu$ having support in $B(0,R/2) \in\R^d $, computed by an algorithm having time complexity in $\widetilde{O}(m^2)$.
\end{proposition}
The proof of Proposition~\ref{prop:quadratic-wasserstein} is provided in Supplementary Material, in Section~\ref{sec-wasserstein}.

\subsection{Sliced Wasserstein vanilla (Monte-Carlo)}
The Sliced Wasserstein Monte-Carlo method is most commonly qualified of linear in literature, with a time complexity $O(Km)$, where $K$ is the number of directions sampled. However, this doesn't take into account the fact that $K$ must depend on $m$ to yield minimax rate of consistency. We propose here a choice of the hyperparameter and the subsequent time complexity bound.
According to Theorem 6 in \cite{nadjahi2020statistical}, the standard Sliced Wasserstein estimator $\widehat{\SW}_{p,n}^p$, based on $n$ directions of projection, satisfies
\begin{equation*}
    \E\left[\abs{\SW_p^p(\mu_m,\nu_m) - \widehat{\SW}_{p,n}^p(\mu_m,\nu_m)}\right] =O(n^{-1/2}).
\end{equation*}
From Lemma~\ref{bruit_residuel} in \cite{nadjahi2020statistical}, we have
\begin{equation*}
    \E\left[\abs{\SW_p^p(\mu,\nu) - \SW_p^p(\mu_m,\nu_m)}\right] =O(m^{-1/2}).
\end{equation*}
Thus, by setting $n = m$, the standard estimator $\widehat{\SW}_{p,n}^p(\mu_m,\nu_m)$ have precision rate $m^{-1/2}$ and asymptotic time complexity $\widetilde{O}\left(mn\right) = \widetilde{O}\left(m^2\right)$.

\subsection{Sliced Wasserstein with spherical harmonics as control variates}
According to Theorem 2 in \cite{leluc2024sliced}, the estimator $\SHCV$ proposed by \cite{leluc2024sliced}  for $n$ projection directions verifies
\begin{equation*}
    \abs{\SHCV_{p,n,L}^p(\mu_m, \nu_m) - \SW_p^p(\mu_m, \nu_m)} = O_\Pr(n^{-d/(2(d-1))}).
\end{equation*}
Truncating the spherical harmonics at degree $K \asymp n^{1/(2(d-1))+o(1)}$,  as \cite{leluc2024sliced} propose, yields an error bound in probability of $\widetilde{O}_\Pr(n^{\frac{-1}{2} - \frac{1}{2(d-1)}})$. Using again Lemma~\ref{bruit_residuel} in \cite{nadjahi2020statistical} and letting $n^{\frac{-1}{2} - \frac{1}{2(d-1)}} \asymp m^{-1/2}$, we obtain
\begin{equation*}
    \abs{\SHCV_{p,n,L}^p(\mu_m, \nu_m) - \SW_p^p(\mu, \nu)} = O_\Pr(m^{-1/2}),
\end{equation*}
along with a time complexity of $\widetilde{O}(mn) = \widetilde{O}(m^{2-\frac{1}{d}})$.

\begin{remark}
    By using Theorem~\ref{theo:olsmc-noisy-general-bound} and the analysis we provide in Section~\ref{sec:proof-main}, one can directly extend the guarantees provided in \cite{leluc2024sliced}, to a nonasymptotic $L^1$ error bound of same rate.
\end{remark}

\subsection{Dense Sinkhorn}
For a fixed regularization parameter $\lambda>0$ of the Sinkhorn distance $S_\lambda$ with cost $c(x,y)= \norm{x-y}_2^p$ for $p$ even, a bound of the nonasymptotic error in expectation is given by Theorem 3 in \cite{genevay2019sample}:
\begin{equation*}
    \E\left[\abs{S_\lambda(\mu_m, \nu_m) - S_\lambda(\mu,\nu)}\right] \lesssim m^{-1/2}.
\end{equation*}
Then, using the time complexity results given by  Proposition 5 of \cite{goldfeld2024limit},
we obtain a control on the algorithmic estimate $\widehat{S}_\lambda(\mu_m,\nu_m)$:
\begin{equation*}
    \abs{S_\lambda(\mu_m, \nu_m) - \widehat{S}_\lambda(\mu_m,\nu_m)} \lesssim (C+ \lambda \log(m))(e^{\epsilon_m}-1) + \lambda\epsilon_m,
\end{equation*}
where $C$ is a positive constant and $\epsilon_m$ a numerical-tolerance parameter, possibly depending on $m$. To ensure minimal time complexity, we need to choose the lowest number of Sinkhorn iterations, along with the minimax statistical error rate. This requires $\epsilon_m = (\sqrt{m}\log(m)\zeta_m)^{-1}$ with $\zeta_m = \log\log(m)$, which yields
\begin{equation*}
    \abs{S_\lambda(\mu_m, \nu_m) - \widehat{S}_\lambda(\mu_m,\nu_m)}=o(m^{-1/2}).
\end{equation*}
The number of iterations of the Sinkhorn algorithm is asymptotically $O(\log \left(1/\epsilon_m\right)) = O(\log(m))$. The complexity of a single Sinkhorn iteration is $O(m^2)$, which yields the global time complexity $O(m^2\log(m)) = \widetilde{O}(m^2)$.

\subsection{Comparison of time complexities}
\begin{figure}
  \centering
\begin{tikzpicture}
\begin{semilogxaxis}[
    width=11cm,
    height=6cm,
    xmin=1e0,
    xmax=1e4,
    ymin=0.9,
    ymax=2.1,
    log basis x={10},
    xlabel={Dimension $d$},
    xmajorgrids=true,
    xminorgrids=true,
    ymajorgrids=true,
    yminorgrids=false,
    ytick={1,3/2,5/3,2,3},
    yticklabels={$1$,$3/2$,$5/3$,$2$},
    minor grid style={draw=gray!20, line width=0.2pt},
    major grid style={draw=gray!45, line width=0.35pt},
    tick label style={font=\scriptsize},
    xtick style={draw=none},
    tick align=outside,
    tick style={black},
    axis line style={black},
    legend pos=north west,
    legend cell align=left,
    legend style={
        at={(0.5,-0.22)},
        anchor=north,
        draw=none,
        fill=none,
        font=\small,
        cells={anchor=west},
        /tikz/every even column/.append style={column sep=1.2em}
    },
    legend columns=2,
]

\addplot[
    thick,
    green!70!black,
    domain=1e0:1e4,
    samples=100,
]
{3/2 - (2*0+1)/(8*x+4*0-6)};
\addlegendentry{$\SWQ_p^p$ $\C^0$}

\addplot[
    thick,
    green!30!black,
    domain=1e0:1e4,
    samples=100,
]
{3/2 - (2*100+1)/(8*x+4*100-6)};
\addlegendentry{$\SWQ_p^p$ $\C^{100}$}

\addplot[
    thick,
    blue!70!black,
    domain=1e0:1e4,
    samples=100,
]
{5/3 - 1/((9/4) * (x-1)/(3/2) + (3/2))};
\addlegendentry{$\SWQ_p^p$ $H^{3/2 + \epsilon}$}

\addplot[
    thick,
    blue!50!black,
    domain=1e0:1e4,
    samples=100,
]
{5/3 - 1/((9/4) * (x-1)/(1000) + (3/2))};
\addlegendentry{$\SWQ_p^p$ $H^{1000}$}

\addplot[
    thick,
    red!70!black,
    domain=1e0:1e4,
    samples=100,
]
{2-1/x};
\addlegendentry{$\SHCV_p^p$ Lipschitz}

\addplot[
    thick,
    magenta!80!black,
    domain=1:2,
    samples=2,
]
{x};
\addplot[
    thick,
    magenta!80!black,
    domain=2:1e4,
    samples=100,
]
{2};
\addlegendentry{$\W_p^p$}

\addplot[
    normalsize,
    orange!50!black,
    domain=1e0:1e4,
    samples=100,
]
{2};
\addlegendentry{$\SW_p^p$-MC}

\addplot[
    thick,
    yellow!50!black,
    domain=1e0:1e4,
    samples=100,
]
{2};
\addlegendentry{Sinkhorn}

\end{semilogxaxis}
\end{tikzpicture}
\caption{Exponent $1+\delta(s,d)$ of time complexities in $\widetilde{O}(m^{1+\delta(s,d)})$ of algorithms
}
\label{fig:time-complexity-exponents}
\end{figure}
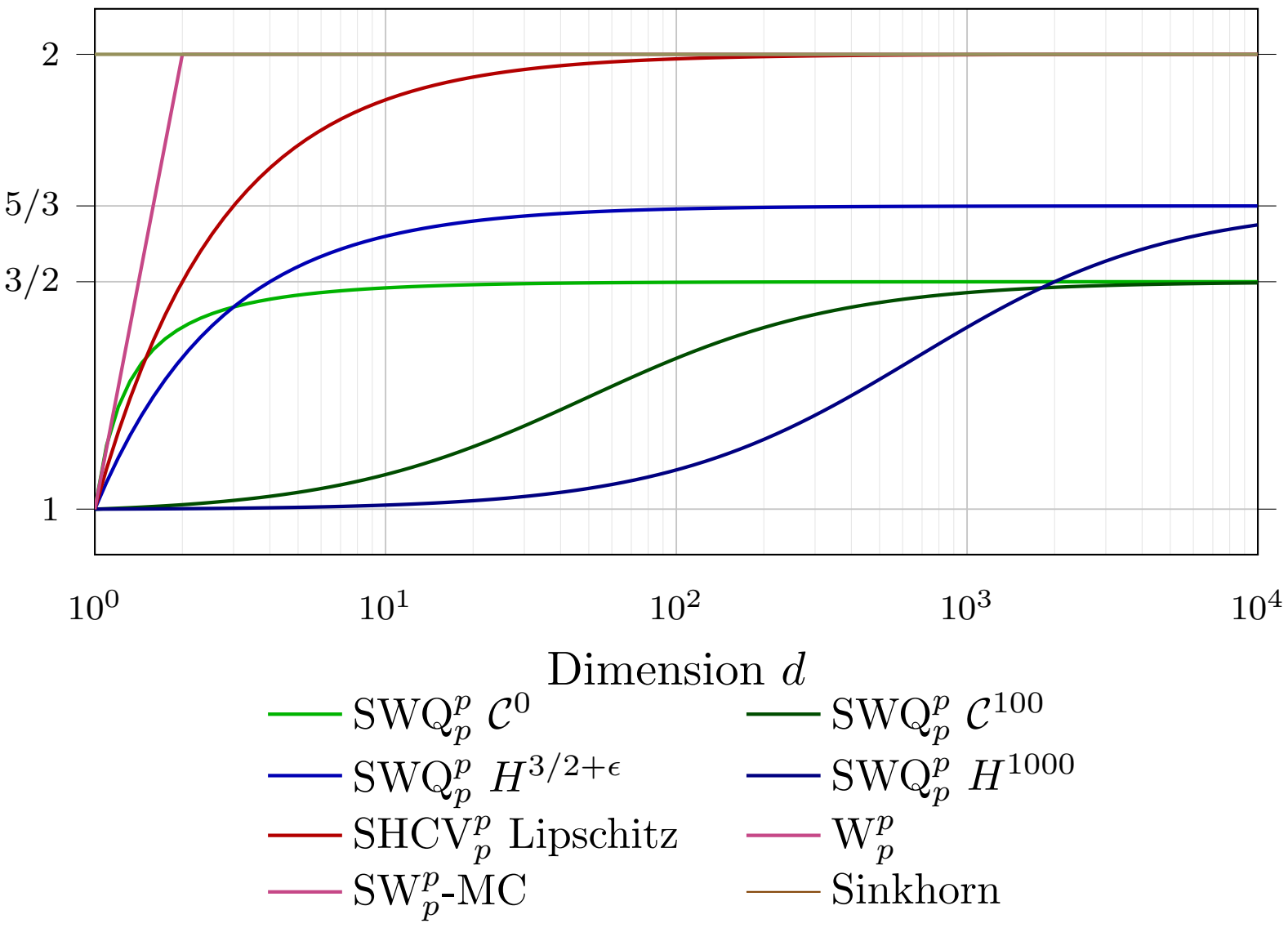

Table~\ref{tab:methodes} gathers previous results on time complexities for various standard estimators that reach minimax rate of convergence. We display the exponent of the time complexities as $1+\delta(s,d)$, up to multiplicative polylogarithmic factor. For better visualization, we also display in Figure~\ref{fig:time-complexity-exponents} how this exponent depends on the dimension $d$ for different prior information on the true probability measures.

In Figure~\ref{fig:time-complexity-exponents}, we observe that, for all estimators, the exponent of the time complexity $1+\delta(s,d)$ is an increasing function of dimension $d$. Thus, all estimators have better time complexities for low dimensions, which is intuitive.
We see that for a growing number $d$ of dimensions, all standard methods (Wasserstein, Sinkhorn, Sliced-Wasserstein Monte-Carlo, $\SHCV$) have a time complexity with an exponent tending to 2. Compared to Sliced-Wasserstein Monte-Carlo estimator, $\SHCV$ benefits from the Lipschitz property of the Sliced-Wasserstein spherical integrand to offer slightly better rate —at fixed dimension— than other standard methods.

For our method $\SWQ$, under Sobolev prior information, the limit exponent of time complexity is $5/3$, which is significantly better than that of standard methods.
Considering measures of higher regularity yields slower increasing curves, associated with faster time complexities.
Under finite strong-derivatives prior of class $\C^k$, and finite Sobolev norm, we observe an improved limit exponent of $3/2$ for our proposed method.
Moreover, our method leverages the Sobolev regularity of probability measures for any fixed dimension. Indeed, for any fixed dimension $d$, and probability measures in $H^s$, the time complexity exponent satisfies
\begin{equation*}
    \delta(s,d) \underset{s \to \infty}{\longrightarrow} 0.
\end{equation*}
All in all, from a computational perspective, $\SWQ$ is a superior approach over the aforementioned standard methods, especially when the dimension is small for highly regular probability measures, or for large dimensions.

\begin{table}
\centering
\caption{Exponent $1+\delta(s,d)$ of time complexities in $\widetilde{O}(m^{1+\delta(s,d)})$ at given statistical rate}
\label{tab:methodes}
\begin{tabular}{@{}lcccr@{}}
\hline
Method & Main assumption &
$1+\delta(s,d)$ & Stat. rate &
Reference  \\
\hline
{Wasserstein}      & -   & $2$  & $m^{-1/2}$ & \cite{10353212}   \\[6pt]
{Sinkhorn}      & -   & $2$  & $m^{-1/2}$ & \cite{goldfeld2024limit}  \\[6pt]
{SW-MC}         & -   & $2$  & $m^{-1/2}$ & \cite{nadjahi2020statistical}   \\[6pt]
{$\SHCV_p^p$}   & -   & $2-\frac{1}{d}$   & $m^{-1/2}$ & \cite{leluc2024sliced}    \\[6pt]
{$\SWQ_p^p$}    & $\C^k$, \; $p$ even   & $\frac{3}{2} - \frac{2k+1}{8d+4k-6}$  & $m^{-1/2}$ & -        \\[6pt]
                & $H^s$, \; $p$ even   & $\frac{5}{3} - \left(\frac{9}{4}\left(\frac{d-1}{s}\right)+\frac{3}{2}\right)^{-1}$      & $m^{-1/2}$ & -         \\
\hline
\end{tabular}
\end{table}

\section{Proof of Theorem~\ref{theo:main}}
\label{sec:proof-main}
Let us fix an even integer $p\geq 2$ along with a Sobolev regularity index $s>3/2$. In this section, we establish the asymptotic rate of convergence of $\SWQ_p^p(\mu_m, \nu_m ;L,n,k)$ toward $\SW_p^p(\mu, \nu)$, which depends on the number $m$ of data points, the number $L$ of control variates, the number $n$ of sampled points $(\theta_1, \cdots,\theta_n)\sim \unif$ on $\S^{d-1}$ and the maximal number $k$ of resampling.
For $(\theta, \omega) \in \S^{d-1}\times \tilde{\Omega}$, let $\eta_m(\theta, \omega)  = f_m^p(\theta, \omega) - f^p(\theta)$ be the noise function indexed by the number $m$ of data samples, associated with a probabilized space $(\tilde{\Omega}, \mathcal{T}, \mathbb{Q}_m)$.
The function $\eta_m$ is controlled by
\begin{equation*}
    \sigma_m = \sqrt{\E_{\mathbb{Q}_m}\left[P(\eta_m^2)\right]} \quad \text{and} \quad \gamma_m = \sqrt{\E_{\mathbb{Q}_m}\left[P(\eta_m)^2 \right]},
\end{equation*}
with the more general formulation for a stochastic field (with universe $\tilde{\Omega}$), $u\in \H = L^2(\tilde{\Omega}, \mathbb{Q}_m ; L^2(\S^{d-1},\unif)) $:
\begin{equation*}
    \tau_L^2(u) = \E_{\mathbb{Q}_m} \left[P((u- \operatorname{proj}_{\operatorname{span}(1, \hL)}(u))^2)\right].
\end{equation*}
Since we sample on the sphere independently from any other source, we assume that for all $n,m,k\in\N^\star, 1\leq j \leq n, \; \theta_j^k \indep \eta_m$.
By definition of the solutions $(\alpha^\star, \beta^\star)$ of the optimization problem \eqref{eq_control_variate_optim_problem}, we have
\begin{align*}
f^p &= \alpha^\star + (\beta^\star)^\top \h_{L} + \varepsilon^\star_{L},
\end{align*}
where $\varepsilon^\star_{L}$ satisfies $P(\varepsilon^\star_{L}) =0$.
We also let
\begin{equation*}
    \tau_{L}^2 = \tau_L^2(f^p) = P((\varepsilon^\star_{L})^2).
\end{equation*}
The leverage (similar to the one in \cite{portier2019monte}) is defined by:
\begin{equation}
    B_L = \unif\text{-}\operatorname*{ess\,sup}_{\theta\in \S^{d-1}} \hL(\theta)^\top G_L^{-1} \hL(\theta) = \unif\text{-}\operatorname*{ess\,sup}_{\theta\in \S^{d-1}} \norm{\hL(\theta)}_2^2 < \infty.
    \tag{Lev}
    \label{leverage}
\end{equation}
Since we have chosen an orthonormal basis of $L_e^2(\S^{d-1})$ we have $G_L = P(\h_L\h_L^\top)= I_{L}$. In Section~\ref{chapter:noisy-olsmc-extension}, we establish a generic theorem (Theorem~\ref{theo:olsmc-noisy-general-bound}), which can be applied to a variety of practical settings involving noisy Ordinary Least-squares Monte Carlo quadrature. We focus here on the specific Sliced Wasserstein setting, and present a specific version of Theorem~\ref{theo:olsmc-noisy-general-bound} adapted to this setting.

\begin{theorem}[Non-asymptotic $L^1$ rate]{}
\label{theo:olsmc-noisy-general-bound-false}
        When \ref{leverage} is satisfied, the estimator $\SWQ_p^p(\mu_m,$ $\nu_m; L_n,n,k)$ defined by Algorithm~\ref{algo_swq} satisfies
    \begin{equation}
        \E\left[\abs{\SWQ_p^p(\mu_m,\nu_m; L,n,k) - \alpha^\star}\right] \leq a_{n,L}\frac{\tau_L + \sigma_m}{\sqrt{n}}\frac{1}{1-b_{n,L}} + \frac{\tau_0 + \sigma_m}{\sqrt{n}}b_{n,L}^k + \gamma_m,
        \label{eq_upper_bound_general_sketch_proof}
    \end{equation}
    where
    \begin{equation*}
        a_{n,L} := 2 + 4 \sqrt{\frac{L B_L}{n}}, \quad b_{n,L} := (L+1)\left( \frac{2}{e}\right)^{\frac{n}{2(1+B_L)}}.
    \end{equation*}
\end{theorem}

The rest of this section is devoted to establish upper bounds on the different quantities that appear in the right-hand side of Theorem~\ref{theo:olsmc-noisy-general-bound-false}. In particuler, to enforce finiteness and domination of the energetic terms of the upper-bound provided by Theorem~\ref{theo:olsmc-noisy-general-bound-false}, we aim to satisfy two constraints:
\begin{align}
    \exists C>0, \forall n,L\in\N, &\; a_{n,L} < C, \label{eq_upper_bound_anl}\\
    \exists D<1, \forall n,L\in\N, &\; b_{n,L} < D. \label{eq_upper_bound_bnl}
\end{align}
These upper bounds, together with upper bounds on $\tau_L, \sigma_m, \gamma_m$ will allow us to conclude the proof by injecting them in the right-side of Theorem~\ref{theo:olsmc-noisy-general-bound-false}, and optimizing the resulting expression.

\paragraph*{Upper bound on $B_L$} We start by establishing an upper bound on $B_L$ defined in \ref{leverage}. Since the spherical harmonics, used as control variates, are ordered, there exists $\ell_L>0$ such that
\begin{equation*}
    1 + \sum_{\ell=1}^{\ell_L-1} N(d,2\ell) \leq L \leq \sum_{\ell=1}^{\ell_L} N(d,2\ell).
\end{equation*}
For all $\theta \in \S^{d-1}$, since $G_L = I_L$, we have by application of
the Addition Theorem (see Theorem 2.9 in \cite{atkinson2012spherical}),
\begin{equation*}
    \hL(\theta)^\top G_L^{-1} \hL(\theta) = \sum_{\ell=1}^{L} h_\ell(\theta)^2 \leq  \sum_{\ell=1}^{\ell_L} \sum_{m=1}^{N(d,2\ell)} Y_{2\ell,m}(\theta)^2 = \sum_{\ell=1}^{\ell_L} N(d,2\ell).
\end{equation*}
Since a direct computation gives
\begin{equation*}
    \frac{\sum_{\ell=1}^{\ell_L} N(d,2\ell)}{1+ \sum_{\ell=1}^{\ell_L - 1} N(d,2\ell) } \leq N(d,2),
\end{equation*}
we have the final bound
\begin{equation*}
    B_L \leq N(d,2)L.
\end{equation*}
    In order to satisfy  \eqref{eq_upper_bound_anl} and \eqref{eq_upper_bound_bnl}, it is sufficient to take $L^\star = \lfloor\sqrt{n^\star}/C\rfloor$ where $C>0$ is sufficiently large to enforce uniformly $b_{n^\star,L^\star} < 1/2 = D$ for all $n^\star\geq 1$.
    With this choice, the quantity $a_{n^\star,L^\star}$ verifies
\begin{equation*}
    a_{n^\star,L^\star} = 2+ 4\sqrt{\frac{L^\star B_{L^\star}}{n^\star}} \leq 2+ 4\sqrt{\frac{\sqrt{n^\star} N(d,2) \sqrt{n^\star}}{C^2n^\star}}= 2+4\frac{\sqrt{N(d,2)}}{C},
\end{equation*}
     hence, $a_{n^\star,L^\star}$ is bounded.
      Consequently, the two desired properties \eqref{eq_upper_bound_anl} and \eqref{eq_upper_bound_bnl} are enforced.

Now we examine the decay of $\tau_L = \tau_L(f^p)$ depending on $L$ and the cutoff frequency of spherical harmonics $\Lambda$.
\begin{proposition}[Number of parameters]\label{nombre_parametres_asymptotique}
    For $d\geq 2$, the number $L(\Lambda)$ of eigenfunctions of $-\Delta_{\S^{d-1}}$ having frequency less than $\Lambda$ verifies
    \begin{align}
        L(\Lambda) &\asymp \Lambda^{\frac{d-1}{2}} \quad \textrm{and} \quad          L(\Lambda) \geq \frac{\Lambda^{\frac{d-1}{2}}}{(d-1)!} -1. \label{minoration-l}
    \end{align}
\end{proposition}
The proof of Proposition~\ref{nombre_parametres_asymptotique} is provided in Section~\ref{annexe:laplacian} of the Supplementary Material.
We point out that Proposition~\ref{nombre_parametres_asymptotique} constitutes a more precise count than the one provided by Weyl’s law (as stated by \cite{levitan1952asymptotic}), in the particular case of even functions (since we do not need spherical harmonics of odd degree in our analysis). Proposition~\ref{nombre_parametres_asymptotique} shows that the number of control variates corresponding to frequencies lower than  the threshold $\Lambda >0$ is $L(\Lambda) \asymp \Lambda^{\frac{d-1}{2}}$. Thus, since
$L^\star = \lfloor\sqrt{n^\star}/C\rfloor$, we have
\begin{equation*}
    \Lambda^\star \asymp (n^\star)^{\frac{1}{d-1}}.
\end{equation*}

The rest of the proof is dedicated to computing the two terms $\tau_{L^\star}$ and $\sigma_m$, selecting the adapted number of samples $n^\star$ and  determining  the number of resamples $k^\star$ that appear in the upper bound of Theorem~\ref{theo:olsmc-noisy-general-bound-false}.

Proposition~\ref{reste_projection_true} below controls the norm $\tau_{L(\Lambda)}$  of the projection remainder of $f^p$ on the space spanned by the $L(\Lambda)$ first control variates that have, by definition, a frequency lower than $\Lambda$. To this aim, we first need to control the regularity of $f^p$ based on the original assumptions on the regularity of the two measures $\mu$ and $\nu$.

\begin{lemma}[Regularity of the integrand]\label{regularite_integrande}
    Under Assumptions~\ref{hyp:support}, \ref{hyp:regularity}, for all $p$ even,
    \begin{equation}
        f^p : \theta \mapsto \W_p^p(\Ra_\theta\mu, \Ra_\theta\nu) \in H^{s+\frac{d-1}{2}}(\S^{d-1}).
    \end{equation}
\end{lemma}
The proof of Lemma~\ref{regularite_integrande} is provided in Section~\ref{sec:regularity-transfer} of the Supplementary Material.
To the best of our knowledge, Lemma~\ref{regularite_integrande} is the first result to control the Sobolev regularity of the integrand for the Sliced Wasserstein distance. The proof involves the formalization of a  parametric version of the inverse function theorem tailored for Sobolev classes, which relies on the general formulation of the Inverse function theorem for Sobolev classes \citep{krantz2002implicit}.

\begin{proposition}[Spectral projection remainder]\label{reste_projection_true}
    Let $t \geq 0$. For $f^p \in H^t\left(\S^{d-1}\right) \cap L^2_e(\S^{d-1})$,
    \begin{equation}
        \tau_{L(\Lambda)}^2 = O\left(\Lambda^{-t}\right) = O\left(\norm{f^p}_{H^t(\S^{d-1})}^2 \Lambda^{-t}\right).
    \end{equation}
\end{proposition}
The proof of Proposition~\ref{reste_projection_true} is provided in Section~\ref{sec:spectral-proj-remainder} in the Supplementary Material.
Therefore, combining  Lemma~\ref{regularite_integrande} and Proposition~\ref{reste_projection_true}, and recalling that $L^\star$ corresponds to the choice of the threshold frequency $\Lambda \asymp (n^\star)^{1/{(d-1)}}$, we obtain
\begin{align}
    \tau_{L^\star} = O\left(\Lambda^{-(s + \frac{d-1}{2})/2}\right) = O\left((n^\star)^{\frac{1}{d-1}\frac{-s-\frac{d-1}{2}}{2}}\right) =  O\left((n^\star)^{-\frac{s}{2(d-1)} - \frac{1}{4}}\right).
    \label{eq_upper_bound_tau}
\end{align}

Lemma~\ref{bruit_residuel} below provides an upper bound on the noise term $\sigma_m$ in Theorem~\ref{theo:olsmc-noisy-general-bound-false}.

\begin{lemma}[$L^2$ Heteroscedastic control]\label{bruit_residuel}
    Under Assumption~\ref{hyp:support}, for all $m\in\N^\star$,
    \begin{equation}\label{eq:L2convofradonquant}
        \sigma_m \leq \frac{pR^p}{\sqrt{m}}.
    \end{equation}
\end{lemma}
The proof of Lemma~\ref{bruit_residuel} is provided in Section~\ref{sec:residual-noise} in the Supplementary Material.
Lemma~\ref{bruit_residuel} gives $\sigma_m = O(m^{-1/2})$. Since $\gamma_m\leq \sigma_m$, we obtain $\gamma_m = O(m^{-1/2})$.
Combining \eqref{eq_upper_bound_general_sketch_proof},  \eqref{eq_upper_bound_tau} and \eqref{eq:L2convofradonquant}, we have for $L^\star  = {\sqrt{n^\star}}/{C}$
\begin{align*}
    \E \left| \SW_p^p(\mu, \nu) - \SWQ_p^p(\mu_m,\nu_m; L^\star,n^\star,k)  \right|
    = O\left((n^\star)^{-\frac{s}{2(d-1)} - \frac{3}{4}} + \frac{1}{\sqrt{n^\star}}\frac1{2^k} + m^{-\frac{1}{2}}\right).
\end{align*}

According to Theorem~\ref{theo:minimax-rates}, the minimax lower bound rate for the left term is $m^{-1/2}$. Thus, for $d\geq 2$, an optimal choice for the number $n^\star$ of sampled points satisfies $(n^\star)^{-\frac{s}{2(d-1)} - \frac{3}{4} } = m^{-1/2}$,
that is $n^\star = m^{\delta(s,d)}$ with
\begin{align}
\delta(s,d)  = \left(\frac{s}{d-1} +\frac{3}{2}\right)^{-1}.
\end{align}
To pin the second part of the bound to the minimax rate, \textit{i.e.} $2^{k^\star} n^{1/2} \geq  m^{1/2}$, it is sufficient to choose
\begin{align}
    k^\star = \left(\frac{1 - \delta(s,d)}{2}\right) \log_2(m)
\end{align}
With the above choices of $L^\star, n^\star, k^\star$, we obtain the final upper bound
\begin{align*}
    \E \left| \SW_p^p(\mu, \nu) - \SWQ_p^p(\mu_m,\nu_m; L_n,n,k)  \right|
    \lesssim m^{-1/2}.
\end{align*}

\subsection{Time complexity}
The time complexity of Algorithm~\ref{algo_swq} as expressed in \ref{eq:complexity} is
\begin{equation*}
    O\left( k(dn+nL^2+L^3) + mn(d + \log(m))\right).
\end{equation*}
With the above hyperparameter choices, that is $n^\star=m^{\delta(s,d)}$, $L^\star \asymp \sqrt{n} = m^{\delta(s,d)/2}$ and $k \asymp \log(m)$,
since $0< \delta(s,d) < 2/3 < 1$, the dominant term is $mn(d + \log(m))$, which corresponds to the projection and sort steps. Thus, the time complexity of the algorithm is
\begin{equation}
    O(m^{1+\delta(s,d)}\log(m)) = \widetilde{O}(m^{1+\delta(s,d)}),
\end{equation}
which concludes the proof of Theorem~\ref{theo:main}.

\subsection{Discussion}
\label{sec:explicit-bound}
We propose here a refined upper bound compared to that of  Theorem~\ref{theo:minimax-rates}, highlighting the role of the Sobolev norm of the Sliced Wasserstein integrand.
This upper-bound clarifies the implication in magnitude of each parameter, notably the dimension $d$ and the Sobolev norm of the spherical integrand. By denoting $t:=s+\frac{d-1}{2}$ the Sobolev index of the integrand $g$, coming from Lemma~\ref{regularite_integrande}, along with the upper bound of noise terms from \ref{bruit_residuel}, we get
\begin{align}
        &\E\left[\left|\SW_p^p(\mu, \nu) - \SWQ_p^p(\mu_m, \nu_m ;L, n,k) \right|\right] \nonumber \\
        &\leq \frac{a_{n,L}}{1- b_{n,L}} \frac{\norm{g}_{H^t}}{\sqrt{n}}\Lambda^{-t/2} + \left(\frac{a_{n,L}}{1- b_{n,L}} + b_{n,L}^k \right)\frac{pR^p}{\sqrt{nm}} + \frac{R^p}{\sqrt{n}}b_{n,L}^k + \frac{pR^p}{\sqrt{m}}. \label{exactupperbound}
\end{align}
Applying the Robbins-Stirling bound on $(d-1)!$ leads to
\begin{equation*}
    \left((d-1)!\right)^{\frac{-t}{d-1}} < \sqrt{2\pi (d-1)}^{\frac{-t}{d-1}}\left(\frac{d-1}{e}\right)^{-t} e^{\frac{-t}{12(d-1)+1}},
\end{equation*}
since $\sqrt{2\pi (d-1)}^{\frac{-t}{d-1}} \leq 1$ and $e^{\frac{-t}{12(d-1)+1}}\leq 1$. By applying it to the factorial term in the lower bound \ref{minoration-l} of $L(\Lambda)$, we get $\Lambda^{-t/2} \leq (\frac{e}{d-1})^t L^{\frac{-t}{d-1}}$. By reinjecting this inequality into \ref{exactupperbound}, we obtain the final explicit bound
\begin{align}
        & \E\left[\left|\SW_p^p(\mu, \nu) - \SWQ_p^p(\mu_m, \nu_m ;L, n,k) \right|\right] \nonumber \\
        &\leq   \frac{pR^p}{\sqrt{m}}   + \left(\frac{a_{n,L}}{1- b_{n,L}} +b_{n,L}^k \right)\frac{pR^p}{\sqrt{n}\sqrt{m}} + \frac{R^p}{\sqrt{n}}b_{n,L}^k + \frac{a_{n,L}}{1- b_{n,L}} \frac{\norm{g}_{H^t}}{\sqrt{n}} \left(\frac{e}{d-1}\right)^t L^{-t/(d-1)}.
\label{nonasympuppbound}
\end{align}
This refined upper-bound brings some comments on the magnitude of each term. The first term in $m^{-1/2}$ is the bias, which is an incompressible error inherent to the problem. The second term is significantly smaller than the bias, with a behaviour in $(nm)^{-1/2}$. The third term corresponds to the error of the fallback estimator, which is used with a probability that decays exponentially with $k$.
The last term is dominant and is the limiting term of the statistical precision outside the bias.

The main advantage of the refined upper bound above is the multiplicative control of the Sobolev norm of the integrand on the last dominant term. This makes the overall estimate more precise as this norm becomes smaller. We point out that, to the best of our knowledge, this dependence on the Sobolev norm for the Sliced Wasserstein integrand in Lemma~\ref{regularite_integrande} is the first of its kind, as is the regularity transfer (see Section~\ref{sec:regularity-transfer}) on which it is based.

\section{Nonasymptotic noisy Monte-Carlo integration with a growing number of control variates}
\label{chapter:noisy-olsmc-extension}
\subsection{Introduction}
Numerical integration (i.e. quadrature) can be approached through deterministic
    rules (including Riemann methods) or randomized methods, where evaluation points are randomly chosen. We focus here on the second class and in particular on Monte-Carlo methods.  The standard rate of convergence, for integration using a Monte-Carlo method without regularity assumption on the integrand is $n^{-1/2}$. More refined methods based on control variates  exhibit rates of convergence of the order  $n^{-k/d}n^{-1/2}$ for functions $f \in \C^k(\R^d )$ \citep[see, e.g.][]{novak2016some}.
The performance of control variate methods depend both on the choice of the number of Monte-Carlo samples $n$ and the number of control variates $L$ \citep[Runge phenomenon, see also][]{portier2019monte}.

Following \cite{portier2019monte} which provides asymptotic guarantees for Monte-Carlo quadrature with growing number of control variates, \cite{leluc2021control} provides nonasymptotic high-probability concentration bounds, for several variants of control variates estimators, including regularized ones such as LASSO ou LSLASSO.
We refer to \cite{portier2019monte,novak2016some} for a broader overview on quadrature in deterministic and randomized (Monte-Carlo) settings.

Most of the theory on control variates assume that the targeted function can be evaluated exactly. However, in many statistical applications, we do not have access to the targeted function but rather to an estimation, thus introducing an additional noise term. For example, in the Sliced-Wasserstein computation studied above, we do not have access to the measure $\mu$ but rather to the empirical measure $\mu_m$ resulting from $m$ data points. This additional source of noise, controlled by a parameter $m$, introduce a new theoretical difficulty. In this setting, the central question is to understand the joint trade-off between $L$, $n$ and $m$.

Quadrature with control variates exploits prior structural information about the integrand. The control variate family should therefore be chosen according to the regularity of the integrand. For instance, in previous sections, we focused on Sobolev regularity and used accordingly Spherical harmonics (eigenfunctions of the Laplace operator). Interestingly,  the control variate family should also be chosen according to the noise regularity (for instance, Sobolev or Besov classes for deterministic signals, and for more insights on noisy ones, see Karhunen-Loève decomposition \cite{lse133913,amslaurea10169} or principle of Perlin noise \cite{PerlinImageSynth1985}).

This section provides a more generic result than Theorem~\ref{theo:olsmc-noisy-general-bound-false} stated in  Section~\ref{sec:proof-main}. Our main result, Theorem~\ref{theo:olsmc-noisy-general-bound}, provides a nonasymptotic upper bound on the expected absolute integration error for an extension of Algorithm~\ref{algo_swq} that considers more general families of control variates.
To the best of our knowledge, we are the first to establish a non-asymptotic upper bound on a control variate method in a noisy setting. The closest work is that of \cite{leluc2021control} who study the non-noisy setting and impose sub-Gaussian assumptions on the covariates, which we do not need in our analysis, notably due to the resampling step we have introduced in Algorithm~\ref{algo_swq}.

\subsection{Framework}
Let $L^2(\Z,\unif)$ be a Hilbert space, where $\unif$ is a probability measure. Let $g\in L^2(\Z,\unif)$ be the signal of interest. Our aim is to compute its integral
\begin{equation*}
    P(g) = \int_{\Z} g \; \d\unif < \infty.
\end{equation*}

Let $(h_l)_{l\in \N^\star}\in \left(L^2(\Z,\unif)\right)^{\N^\star}$ be a family of \textit{control variates} verifying $\overline{\operatorname{span}}\{1, h_1, h_2, \dots \}$ $= L^2(\Z, \unif)$ with known expectations, without loss of generality, we will suppose that it is a Hilbert basis, and that $\forall l\in\N \; P(h_l) = 0$. Moreover, we note $\h_L = (h_1, \hdots, h_L)^\top$. We will consider a growing number $L_n$ of control variates depending on $n$. Consequently, we have the Hermitian Gram matrix $G_L = P(\hL \hL^\top) \succ 0$. Since the OLS intercept is invariant under invertible (linear) transformations of the control variates, we choose to work with the orthonormalized control variates $\whL = G_L^{-1/2} \hL$, hence $P(\whL\whL^\top) = I_{L}$. We note an $n$-sampling $(z_1, ..., z_n) \sim \unif^{\otimes n}$. For $u\in L^2(\Z,\unif)$, we also denote the standard Monte-Carlo estimate by $P_n(u)= \frac{1}{n}\sum_{i=1}^n u(z_i)$.

However, the function \(g\) is not observed directly. For each \(m\), noting $\mathbb{Q}_m$ the probability measure on the random universe $\tilde{\Omega}$, the available observation is the random field (\textit{i.e.} the function-valued random variable) defined for $(\omega,z) \in \tilde{\Omega}\times\Z$ by the sum of the target signal and the stochastic noise:
\begin{equation*}
    g_m(\omega,z) = g(z) + \eta_m(\omega,z).
\end{equation*}
The functions $\eta_m$ hence $g_m$ are assumed to belong to the Hilbert space
\begin{equation*}
    \H = L^2(\tilde{\Omega} \times \Z , \mathbb{Q}_m \otimes \unif),
\end{equation*}
equipped with the standard inner product for $u,v\in\H, \;  \scal{u}{v}_\H = \E_{\mathbb{Q}_m}\left[ P(uv)\right]$.

The Hilbert space $\H$ can be interpreted as a space of random functions in $L^2(\Z, \unif)$. In particular, the noise we consider in our quadrature problem is a random variable or equivalently an element $\eta_m \in \H$. We also mention that the definitions of $P$ and $P_n$ extends directly to stochastic fields $u\in\H$.

\begin{remark}
    In our setting, by Fubini-Tonelli for Bochner spaces, we have $L^2(\tilde{\Omega} \times \Z ; \mathbb{Q}_m \otimes \unif) \simeq L^2(\tilde{\Omega}, \mathbb{Q}_m ; L^2(\Z,\unif))$, which closes the gap between the stochastic field and functional  point of view, and the space $\H$ we consider.
\end{remark}
\begin{remark}
    In the sequel, by independence (i.e. having taken the tensorized measure $\mathbb{Q}_m \otimes \unif$), the inner product $\scal{.}{.}_\H$ will often degenerate in that of $L^2(\Z, \unif)$.
    To ease notations, we will often denote $\Pr = \mathbb{Q}_m \otimes \unif$.
\end{remark}

\subsection{Estimator OLSMC with fallback}
In order to estimate $P(g)$, we use the \textit{ordinary least squares Monte-Carlo} (OLSMC) estimator, introduced initially for an unnoisy setting \citep[$\eta_m=0$, see][]{portier2019monte}.
We adapt it to our noisy setting, by using Algorithm~\ref{algo_swq} which works as follows: while a good-conditioning property is not satisfied, we draw a new resample. If the good-conditioning property is not satisfied after $k$ iterations,  we output as fallback a standard mean estimator. The key difference between both algorithms, is that Algorithm~\ref{algo_swq} uses Spherical harmonics as control variates, whereas the OLSMC estimator with fallback apply to any general family of control variates. We introduce below the notations that we need to analyze this procedure.

We consider at most $k\in\N^\star$ resamples of an $n$-batch  $z^i = ( z_1^i, \cdots, z_n^i) \overset{iid}{\sim} \unif^{\otimes n}$ for $1\leq i \leq k+1$ all mutually independent and independent of the stochastic noise $\eta_m$. For the $i$-th batch $z^i$, noting $P_n^i$ the empirical mean associated. Defining the N-OLSMC estimator by
\begin{align}
    (\alpha_{n, L}^i(g_m), \beta_{n, L}^i(g_m))
    &= \underset{\substack{\alpha \in \R \\ \beta \in \R^L }}{\arg\min}  \; P_n^i\left[(g_m-\alpha-\beta^\top\hL)^2\right].
    %\label{n-olsmc}
    \tag{N-OLSMC}
\end{align}
For the $i$-th batch, we note the empirical Gram matrix of the total feature vectors $\phi_L = (1, \whL^\top)^\top$ by $\widehat{\Sigma}_{n,L}^i = P_n^i(\phi_L\phi_L^\top)$.
We subsequently consider the good-conditioning event of this empirical matrix:
\begin{equation}
    \mathcal{E}_{n,L}^i = \left\{ \lambda_{\text{min}}(\widehat{\Sigma}_{n,L}^i) \geq \frac{1}{2}\right\}. \label{eq_def_good_conditioning_event}
\end{equation}

Let $A= \bigcup_{i=1}^k \mathcal{E}_{n,L}^i$ and define, on the event $A$, the index of first good-conditioning event $\kappa = \argmin{1\leq i\leq k} \mathcal{E}_{n,L}^i$.
We define the final estimator by
\begin{equation}
    \alpha_{m,n,L,k}(g_m) = \alpha_{n,L}^\kappa(g_m){\mathbf{1}}_A + P_n^{k+1}(g_m) {\mathbf{1}}_{A^c}.
    \label{nolsmc-estimator}
    \tag{Estimator}
\end{equation}

\subsection{Decomposition}
Let us define three subspaces corresponding to the projection over the space spanned by the intercept, the control variates, and the remainder, namely:
\begin{align*}
    \mathcal{C}_m &= L^2(\tilde{\Omega}, \mathbb{Q}_m)\otimes \operatorname{span}(\{1\}),\\
    \mathcal{K}_{m,L} &= L^2(\tilde{\Omega}, \mathbb{Q}_m)\otimes \operatorname{span}(\{h_1, \cdots ,h_{L_n}\}),\\
    \mathcal{R}_{m,L} &= \left( \mathcal{C}_m \oplus \mathcal{K}_{m,L}\right)^\bot ,
\end{align*}
giving the decomposition in supplementary subspaces $\H = \mathcal{C}_m \oplus \mathcal{K}_{m,L} \oplus \mathcal{R}_{m,L}$. By projecting orthogonally on these subspaces, we get the respective following decompositions, giving for $g$ deterministic coefficients, and for $\eta_m$, random ones (depending on $\mathbb{Q}_m$):
\begin{align}
    g &= \alpha^\star + (\beta^\star_L)^\top \h_{L} + \varepsilon^\star_{L_n}, \\
    \eta_m &= \tilde{\alpha}_m + (\tilde{\beta}_{m,L})^\top\h_{L} + \tilde{\varepsilon}_{m,{L}}.
\end{align}

The observed signal has the following orthogonal decomposition:
\begin{equation}
    g_m = (\alpha^\star + \tilde{\alpha}_m)1 + (\beta^\star_L + \tilde{\beta}_{m,L})^\top \h_{L} + (\varepsilon^\star_{L} + \tilde{\varepsilon}_{m,{L}}).
    \label{decomposition}
\end{equation}

For $u\in\H$, and $L$ control variates, we denote the magnitude of the part of $u$ not captured by the control variates nor the intercept by
\begin{equation}
    \tau_L(u) = \norm{u- \operatorname{proj}_{\operatorname{span}(1, \whL)}(u)}_{\H} = \sqrt{\E_{\mathbb{Q}_m} \left[P((u- \operatorname{proj}_{\operatorname{span}(1, \hL)}(u))^2)\right]}.
\end{equation}
In the following we let $\tau_L = \tau_L(g) = \sqrt{P\left[({\tilde{\varepsilon}}^\star_{L})^2\right]}$.

The noise $\eta_m\in\H$ is controlled by two quantities, respectively its norm in $\H$, and the norm in $\H$ of its orthogonal projection in the subspace $\mathcal{C}_m$ of random constant functions, denoted respectively by
\begin{align}
    \sigma_m &= \norm{\eta_m}_\H = \sqrt{\E_{\mathbb{Q}_m}\left[P(\eta_m^2)\right]}, \\
    \gamma_m &= \norm{\operatorname{proj}_{\mathcal{C}_m}\eta_m}_\H = \sqrt{\E_{\mathbb{Q}_m}\left[P(\eta_m)^2\right]}.
\end{align}
Note, that the latter is controlled by the first by triangle inequality, but we keep them separated to precisely localize the dependence in the final error bound.

\subsection{Lemmas}
We use a similar leverage to \cite{portier2019monte}, defined for all $z \in \Z$ defined by
\begin{equation}
    B_L = \norm{\hL(z)^\top G_L^{-1} \hL(z)}_{L^\infty(\unif)} = \norm{\norm{\whL(z)}_{\ell^2}^2}_{L^\infty(\unif)}.
\end{equation}
We impose a sufficient condition on the leverage to ensure finiteness and uniform bounding of the higher eigenvalue of each sample-Gram matrix [see second assumption of the Matrix Chernov bound, \cite{tropp2015introduction} Theorem 5.1.1].
\begin{assumption}[Leverage condition]\label{hyp:leverage}
     $B_L = \norm{\norm{\whL(z)}_{\ell^2}^2}_{L^\infty(\unif)} < \infty$.
\end{assumption}
This assumption is notably used in the following lemma, to ensure a control of the highest eigenvalue of the empirical gram matrices. This Lemma provides a control on the bad-conditioning event, thus controlling the probability of using the main OLSMC estimator or the fallback. To this aim we state here a direct application of the Matrix Chernoff inequality [\cite{tropp2015introduction} theorem 5.1.1]:
\begin{lemma}[Gram Lower bound \cite{tropp2015introduction}]\label{Gram-lower-bound}
    Under Assumption~\ref{hyp:leverage}, the bad-conditioning event on batch $z^i = (z_1^i, \cdots, z_n^i ) \overset{iid}{\sim} \unif^{\otimes n}$ has controlled probability:
    \begin{equation*}
        \Pr\left[\left(\mathcal{E}_{n,L}^i\right)^c\right] \leq \min(1, b_{n,L}),
    \end{equation*}
    where
    $b_{n,L} = (L+1)\left(2/e\right)^{\frac{n}{2(1+B_L)}}$.
\end{lemma}
The proof of Lemma \ref{Gram-lower-bound} is provided in Section~\ref{sec:gram-lower-bound-proof} in the Supplementary Material.
To state our next result, we  define the OLSMC estimator for a general $u\in\H$, and any batch $z = (z_1, ..., z_n) \sim \unif^{\otimes n}$ by
\begin{align}
    (\alpha_{n, L}^i(u), \beta_{n, L}^i(u))
    &= \underset{\substack{\alpha \in \R \\ \beta \in \R^L }}{\arg\min}  \; P_n\left[(u-\alpha-\beta^\top\hL)^2\right].
    \label{n-olsmc}
    \tag{OLSMC}
\end{align}
When needed, we precise by the superscript $i$ the index of the batch used to compute the empirical mean, and therefore the estimated quantities.

\begin{lemma}[Uniform deterministic $L^1$ bound]\label{uniform-bound}
    For all $u\in L^2(\Z, \unif)$, we have the uniform bound of the OLS intercept on the good-conditioning event:
    \begin{equation*}
        \E_{\unif^{\otimes n}}\left[{\mathbf{1}}_{\mathcal{E}_{n,L}}\abs{\alpha_{n,L}(u) - \alpha(u)}\right] \leq a_{n,L}\frac{\tau_L(u)}{\sqrt{n}},
    \end{equation*}
    where $a_{n,L} = 2 + 4 \sqrt{\frac{L B_L}{n}}$.
\end{lemma}
The proof of Lemma \ref{uniform-bound} is provided in Section~\ref{sec:unif-determninistic-l1-bound} in the Supplementary Material.

\subsection{Main result}
\begin{theorem}[Nonasymptotic $L^1$ bound]\label{theo:olsmc-noisy-general-bound}
    Grant Assumption~\ref{hyp:leverage} and assume that $b_{n,L}<1$. The $L_1$ risk of the resampled estimator defined in \eqref{nolsmc-estimator} satisfies
    \begin{align*}
        \E\left[\abs{\alpha_{m,n,L,k} - \alpha^\star}\right] &\leq a_{n,L}\frac{\tau_L(g) + \tau_{L}(\eta_m)}{\sqrt{n}}\frac{1}{1-b_{n,L}} + \frac{\tau_0(g) + \tau_0(\eta_m)}{\sqrt{n}}b_{n,L}^k + \gamma_m \\
        &\leq a_{n,L}\frac{\tau_L(g) + \sigma_m}{\sqrt{n}}\frac{1}{1-b_{n,L}} + \frac{\tau_0(g) + \sigma_m}{\sqrt{n}}b_{n,L}^k + \gamma_m.
    \end{align*}
\end{theorem}
The proof of Theorem \ref{theo:olsmc-noisy-general-bound} is provided in Supplementary Material, Section~\ref{sec:main-theo-nolsmc-proof}. To control the right-hand side of Theorem~\ref{theo:olsmc-noisy-general-bound}, it is sufficient to uniformly upper bound
\begin{align}
a_{n,L} = 2 + 4 \sqrt{\frac{L B_L}{n}} \quad \textrm{and} \quad  b_{n,L} = (L+1)\left( \frac{2}{e}\right)^{\frac{n}{2(1+B_L)}}.
\end{align}
We control the first term $a_{n,L}$ by imposing that $L B_L \asymp n$. This condition is slightly  weaker than the one in \cite{portier2019monte}, which imposes $B_L = o(n/L)$.
The second term $b_{n,L}$ is proved to be strictly lower than $1$ uniformly, when the condition $L B_L \asymp_C n$ is satisfied, for a sufficiently large constant $C>0$.

Compared to the results of \cite{portier2019monte} and \cite{leluc2021control}, our results apply to more generic settings.
In \cite{leluc2021control}, the integrand is deterministic, so that the only source of randomness comes from the Monte-Carlo sampling, and they impose sub-Gaussian assumptions on the covariates. In \cite{portier2019monte}, the integrand is also deterministic and the integration error is controlled asymptotically in probability. Moreover, they impose a specific leverage condition. In contrast, our result applies to random noisy integrands, is nonasymptotic, and controls the error in expectation, and hence by Markov's inequality, in probability. Besides, we require a weaker leverage condition than \cite{portier2019monte}. This finite-sample formulation is particularly useful for quantifying the dependence of the error on the parameters $n$, $m$, and $L$, and hence for selecting the number of control variates at finite sample size.

\paragraph*{Resampling mechanism}
With one resample ($k=1$), by the exponential decay of the term $b_{n,L}$, the main OLSMC estimator is used with a probability tending to 1. Hence, asymptotically, we only need one sampling batch for our estimation. However, this is only valid asymptotically, our resampling approach still benefits better guarantees at each time. Indeed, when the number of resamples increases, the second additive term of the upper-bond of Theorem~\ref{theo:olsmc-noisy-general-bound} decays at a geometric rate to zero.

\paragraph*{Prior on signal and noise}
The upper bound in Theorem~\ref{theo:olsmc-noisy-general-bound} involves both an information of magnitude associated to the signal $\tau_L(g)$ and the noise $\tau_L(\eta_m)$.
In Section~\ref{sec:proof-main}, we have controlled the term $\tau_L(g)$ by imposing a Sobolev regularity prior on $g$. Indeed, the Sobolev regularity is characterized by the decay of $\tau_L$, which is the norm of the remainder of projection in Fourier basis. Interestingly, we have controlled $\tau_L(\eta_m)$ without imposing regularity constraints on $\eta_m$.
If we had prior information on the regularity of the noise $\eta_m$, we could leverage this information to obtain a better control on the decay of $\tau_L(\eta_m)$. To make this comment more precise, let us consider the setting where both the signal and the noise have a Sobolev-like regularity.
For a fixed Hilbert basis $e = (e_1, e_2, \hdots )$, the regularity of a deterministic signal $g\in L^2(\Z,\unif)$ could be characterized in a Sobolev-manner via the decay rate of remainders of order $L$
\begin{equation*}
	\tau_L^{(e)}(g) = \sqrt{\sum_{\ell>L} P(g e_\ell)^2} = \sqrt{\sum_{\ell>L} \scal{g}{e_\ell}^2_\H}.
\end{equation*}
Similarly, for a stochastic field $\eta_m \in L^2(\tilde{\Omega}, \mathbb{Q}_m, L^2(\Z,\unif)) \simeq L^2(\tilde{\Omega}\times \Z , \mathbb{Q}_m\otimes \unif) = \H$, we could characterize its regularity by the decay rate,  as a function of remainders of order $L$, via their norm in $\H$
\begin{equation*}
	\tau_L^{(e)}(\eta_m) = \sqrt{\sum_{\ell>L} \E_{\mathbb{Q}_m}\left[ P(\eta_m e_\ell)^2 \right]} = \sqrt{\sum_{\ell>L} \scal{\eta_m}{e_\ell}^2_\H}.
\end{equation*}
The above analysis can be extended to other functional classes that share similar characterizations as Sobolev classes, for instance Besov classes and associated wavelets basis \citep[see][ Section 9.2.3]{mallat2009wavelet}. In the case where the signal and the noise do not have the same functional regularity (e.g. signal being Sobolev regular and noise being Besov regular), one could construct a generative family composed of elements of the two bases, specifically ordered depending on the prior information of both signal and noise.
Hence, one could use prior information on signal and noise they want to integrate to improve statistical guarantees.

\section{Conclusion}\label{sec:conclusion}
The paper provides an analysis of statistical and computational properties of a new algorithm that estimates the Sliced Wasserstein $\SW_p^p(\mu,\nu)$ distance at minimax rate in a  Sobolev-type hypothesis class. Our main results establish matching minimax upper and lower bounds and identify hyperparameter regimes under which the algorithm achieves subquadratic time complexity. We also state a general nonasymptotic $L^1$ error bound of Monte-Carlo quadrature with a growing number of control variates of heteroscedastically-controlled noisy functions. As an application of this result, we derive the minimax upper bound for our Sliced Wasserstein estimator.

Future work will be carried out to see which tradeoffs are more suitable depending on the context, and to develop different application cases than Sliced Wasserstein. Moreover we plan to make an adaptation of the central limit theorem of \cite{portier2019monte} in our noisy setting, allowing, depending on the regime of growing of number of control variates, along with a limit theorem for the noise, to get a limit theorem of our N-OLSMC estimator, exhibiting different regimes.
Finally, a Las-Vegas variant of our proposed estimator could be considered by resampling the $n$-batch while the good-conditioning property is not satisfied. This variant suppresses the need of a fallback estimator and could yield similar good asymptotic properties, and interesting randomized time complexities.

\section*{Acknowledgments}
Aymeric Dieuleveut and Abel Douzal's work received government funding administered by the National Research Agency under the France 2030 programme, reference number ANR-23-IACL-0005 (Hi!PARIS). Abel Douzal's PhD grant was provided by the French Ministry for research and education (MESR) - \textit{through a CDSN contract - ENS PSL concours 2026}.
The authors acknowledge support from OpenAI through the ChatGPT for Academic Researchers program, which provided access to research tools used during this work. AI was mostly used for bibliographic research and result verification.

\section*{Statement on AI use}
The authors used generative AI tools to assist with the verification of mathematical proofs, the generation of figures, and the editing of the text for clarity and readability. All AI-assisted content was carefully reviewed and validated by the authors, who take full responsibility for the accuracy and integrity of the manuscript.

\bibliographystyle{unsrtnat}
\bibliography{bibliography}

\clearpage
\appendix
\section*{Supplementary material}

\section{Laplacians and harmonic analysis}
\label{annexe:laplacian}
The bulk of our analysis follows \cite{canzani2013analysis}, in particular Chapter 4. We point out that the frequency-based analysis method presented here is readily generalizable to spaces other than the sphere $\S^{d-1}$, provided that one has access to families of eigenfunctions graded by frequency and that these can be evaluated at a reasonable computational cost. In the setting we present here, we only need to consider spherical harmonics.

\subsection{Proof of Proposition~\ref{nombre_parametres_asymptotique}}
Here we show a slightly more precise result:

For $d\geq2$, the number $L(\Lambda)$ of eigenfunctions of $-\Delta_{\S^{d-1}}$ having frequency less than $\Lambda$ verifies
\begin{align}
    L(\Lambda) &\asymp \Lambda^{\frac{d-1}{2}} \quad \textrm{and} \quad      L(\Lambda) \geq \frac{\Lambda^{\frac{d-1}{2}}}{(d-1)!} -1 \quad \textrm{and} \quad L(\Lambda) \sim \frac{\Lambda^{\frac{d-1}{2}}}{(d-1)!}.
\end{align}

Firstly, by definition of the quantity $L(\Lambda)$ on spherical harmonics of even degree, we have, by noting half of the highest even degree of spherical harmonics having frequency less than $\Lambda$ : $\ell_\Lambda = \max_\ell \{2\ell(2\ell+d-2)\leq \Lambda\}$:
\begin{align*}
    L(\Lambda) &= \sum_{\ell=1}^{\ell_\Lambda} N(d,2\ell) = \sum_{\ell=1}{\ell_\Lambda} \left[\binom{2\ell+d-1}{d-1} - \binom{2\ell+d-3}{d-1}\right]\quad \text{is telescopic}\\
    &= \binom{2\ell_\Lambda+d-1}{d-1} -1
\end{align*}
Hence,
\begin{equation*}
    \frac{(2\ell_\Lambda)^{d-1}}{(d-1)!} \leq L(\Lambda) + 1 \leq \frac{(2\ell_\Lambda+d-1)^{d-1}}{(d-1)!}.
\end{equation*}
The inequality  $2\ell_{\Lambda}(2\ell_{\Lambda}+d-2)\leq \Lambda$ gives
\begin{align}
\ell_\Lambda = \lfloor \frac{\sqrt{(d-2)^2+4\Lambda}-(d-2)}{4}\rfloor = \frac{\sqrt{\Lambda}}{2}+O(1).
\end{align}
Consequently, by replacing in the two-sided bound above, we obtain the desired result. %\textcolor{blue}{ES : Il manque la preuve de l'inégalité énoncée dans le corps du texte}\abel{ajouté}\erwan{Vrai uniquement pour $d\geq 2$ pour que $2\ell_{\Lambda}\leq \Lambda^{1/2}$. Modifier la borne pour que ce soit vrai pour $d=1$?}\abel{effectivement, mais le cas 1 est de toute mainère un cas particulier où on fait juste le tri habituel}\erwan{Certes, ça ne change pas l'impact du théorème général mais sans cette précision dans la Proposition du corps du texte, le résultat est faux. Et on n'aime pas les résultats faux.}\abel{j'ai réfléchi, la borne avec $d=1$ n'a pas de sens, puisque la sphère c'est juste 2 points. Donc il faut très raisonnablement dire pour $d\geq 2$}\abel{Mis à jour, mieux ?}\erwan{Yes, pour cette proposition. Est-ce que les théorèmes 3.3 et 3.4 sont vrais pour $d=1$? Est-ce que la preuve est triviale ? Même dans ce cas, il faudrait mettre une phrase au début des preuves pour dire : The case where $d=1$ can be tackled easily by ...}\abel{Le truc c'est que le cas dimension 1 pour les théorèmes n'a en quelque sorte pas lieu d'être, le slicing n'ayant pas lieu d'être, tout étant déjà unidimensionnel. Nonobstant, les résultats sont aussi justes dans iceux pour $d=1$. Est-ce que ça mérite une note au début : on regarde que le cas plus grand que 2 pour le sliçage, sachant que le cas unidmensionnel est trivial. La seule obstruction est que les harmoniques pshériques en dimension 1, c'est juste 2 fonctions très dégénérées, donc ça met à mal la formualtion de l'encadreent ici... }\erwan{Effectivement, on peut se limiter à $d=2$ partout : j'ai mis une phrase en début de Section 2.1 et il faut préciser $d\geq 2$ dans tous les théorèmes/propositions...}\abel{fait}

\subsection{Proof of Proposition \ref{reste_projection_true}}
\label{sec:spectral-proj-remainder}
\begin{proposition}[Spectral projection remainder]\label{reste_projection}
    For $f^p \in H^s\left(\S^{d-1}\right) \cap L^2_e(\S^{d-1})$, we have
    \begin{equation}
        \tau_{L(\Lambda)}^2 = O\left(\Lambda^{-s}\right) = O\left(\norm{f^p}_{H^s(\S^{d-1})}^2 \Lambda^{-s}\right).
    \end{equation}
\end{proposition}

    Let $g=f^p$. Since $g \in H^s\left(\S^{d-1}\right) \cap L^2_e(\S^{d-1})$, by the definition of Sobolev spaces $(Id -\Delta_{\S^{d-1}})^{s/2} g \in L^2(\S^{d-1})$, and by symmetry criterion, the coefficients corresponding to odd-degree spherical harmonics are zero. Hence, the nonzero eigenvalues of $\sqrt{-\Delta_{\S^{d-1}}}$ are
    \begin{equation*}
        \sqrt{\lambda_{2\ell}} = \sqrt{2\ell(2\ell+d-2)}
    \end{equation*}
    and by Parseval’s identity,
    \begin{equation}
        \norm{(-\Delta_{\S^{d-1}})^{s/2} g}_{L^2(\S^{d-1})}^2 = \sum_{\ell,m} \lambda_{2\ell}^s \scal{g}{Y_{2\ell,m}}_{L^2(\S^{d-1})}^2 < +\infty.
    \end{equation}
    Denoting the projection coefficient $a_{2\ell,m} = \scal{g}{ Y_{2\ell,m}}_{L^2(\S^{d-1})}$, the squared $L^2$‐norm of the truncated spectral remainder at $\Lambda>0$ is by Parseval's theorem:
    \begin{align*}
        \norm{R_\Lambda g}_{L^2(\S^{d-1})}^2
        &= \sum_{\substack{\ell,m \\ \lambda_{2\ell} > \Lambda}} \left|a_{2\ell,m}\right|^2 \\
        &= \sum_{\substack{\ell,m \\ \lambda_{2\ell} > \Lambda}} \underbrace{\lambda_{2\ell}^{-s}}_{\leq \Lambda^{-s}}\lambda_{2\ell}^{s}\left|a_{2\ell,m}\right|^2 \\
        &\leq \Lambda^{-s} \sum_{\substack{\ell,m \\ \lambda_{2\ell} > \Lambda}} \lambda_{2\ell}^{s}\left|a_{2\ell,m}\right|^2 \\
        &\leq \Lambda^{-s} \sum_{\substack{\ell,m \\ \lambda_{2\ell} > \Lambda}} (1+\lambda_{2\ell})^{s}\left|a_{2\ell,m}\right|^2 \\
        &\leq \Lambda^{-s} \norm{\sqrt{Id-\Delta_{\S^{d-1}}}^s g}_{L^2(\S^{d-1})}^2 \\
        &\leq \Lambda^{-s}\norm{g}_{H^s(\S^{d-1})}^2 \\
        &= O\left(\Lambda^{-s}\right).
    \end{align*}
    Hence by definition of the truncated remainder in the basis of Spherical harmonics, we have
    \begin{align*}
        \tau_{L(\Lambda)}^2 &= \norm{R_\Lambda g}_{L^2(\S^{d-1})}^2 \\
         & = O\left(\Lambda^{-s}\right) \\
         &= O\left(\norm{g}_{H^s(\S^{d-1})}^2 \Lambda^{-s}\right).
    \end{align*}

\section{Minimax lower bound}
\label{annexe:minimax-lower-bound}
The proof is based on a Le Cam's two-points argument (see \cite{tsybakov2009nonparametric} for a broader presentation). Our construction is divided in three main parts: we build our two particular hypotheses belonging to $\mathcal{P}_N^{s,d,p,R}$ as probability measures with radial densities, then show their metric separation and statistical proximity. Recall that we identify the densities with their associated probability measure.

\subsection{Construction of two hypotheses with radial probability measures}
Let
\begin{equation*}
    b(x) = \frac1Z \exp\left(\frac{-1}{(R/2)^2-\norm{x}^2}\right)\mathbbm{1}_{\left\{\norm{x}<R/2\right\}}
\end{equation*}
with $Z>0$, such that $b$ is a probability measure over $\Omega=B(0,R/2) \subset \R^d$. By definition, we have $b>0$ over $\Omega$ and $\operatorname{supp}(b)=\bar{\Omega}$ and $b\in\C^\infty_c(\R^d)$.
Now, choose a positive radial function $\eta\in\C^\infty_c(B(0,R/8))$ such that  $\int_{\R^d}\eta =1$. For a chosen $\lambda\in(0,1)$, we define the radial perturbation $h$ by, for all $x\in\R^d$,
\begin{equation*}
    h(x) = \eta(x) - \frac{\eta(x/\lambda)}{\lambda^d}.
\end{equation*}
Then $h\in\C^\infty_c(B(0,R/8))$ is radial, and $\int_{\R^d}h =0$. Let
\begin{equation*}
    A = \frac{\displaystyle \inf_{x \in \operatorname{supp}(h)} b(x)}{2\norm{h}_\infty}>0
\end{equation*}
For all $0\leq a \leq A$, let
\begin{equation*}
	\pi_a = b + ah.
\end{equation*}
We show below that $\pi_a\in \C^\infty_c(\R^d)$, is radial, verifies \ref{hyp:support} and equals $b$ on a neighborhood of $\partial \Omega$. Indeed, $\pi_a$ is radial since both $b$ and $h$ are radial. On $\Omega\setminus\operatorname{supp}(h)$, $\pi_a = b$, where $\operatorname{supp}(h) \subset B(0, R/8)$. Besides, $\pi_a$ is positive:
\begin{align*}
    \pi_a(x) = b(x) + ah(x) &\geq \inf_{\operatorname{supp}(h)}(b) - a\norm{h}_\infty \\
    &\geq \inf_{\operatorname{supp}(h)}(b) - A\norm{h}_\infty \\
    &> 0.
\end{align*}
Finally, since $\int h =0$, we have $\int \pi_a = \int b =1$.

Since $\pi_a$ is radial, its Radon transform in a direction $\theta\in\S^{d-1}$ does not depend on $\theta$. Thus, we let $\beta_a = \Ra_\theta \pi_a$. This will allow us to have a constant Sobolev norm on the sphere.  For all $0\leq a \leq A$, we let $D(a) = \W_p^p(\beta_0, \beta_a)$.
We can show that separability holds, that is for all $0 < a \leq A$, $D(a)>0$. Indeed, we now want to show that for all $0<a\leq A$, $D(a)>0$. To this aim, we compare the order two moments of the measures $\beta_0$ and $\beta_a$. Their difference is
\begin{align*}
    \int_{\R} u^2 \d \beta_a(u) - \int_{\R} u^2 \d \beta_0(u)
    &= \int_{\R} u^2 \d (\beta_a - \beta_0)(u) \\
    &= \int_{\R^d} x_1^2 \d (\pi_a - \pi_0)(x) \\
    &= a \int_{\R^d} x_1^2 h(x) \d x \\
    &\overset{\text{radial}}{=} \frac{a}{d} \sum_{i=1}^d \int_{\R^d} x_i^2 h(x) \d x \\
    &= \frac{a}{d}  \int_{\R^d} \norm{x}^2 h(x) \d x\\
    &= \frac{a}{d} (1-\lambda^2) \int_{\R^d} \norm{x}^2 \eta(x) \d x \\
    &> 0.
\end{align*}
We have shown that the second-order moments of the two measures $\beta_0$ and $\beta_a$ differ, thus the measures are not equal. Since $\W_p$ is a distance, its separability axiom gives $W_p^p(\beta_0,\beta_a)>0$.

Let us now consider a particular coupling between two marginal distributions $\beta_a$ and $\beta_{a'}$. Their joint measure $\rho(x,y)$ is composed of a continuous part $\rho_{\text{cont}}(x,y)$ and a singular part $\rho_{\text{sing}}(x,y)$ supported on the diagonal set $\{(x,x) \; | \; x\in\R^d \}$.  More specifically, we choose
\begin{align}
\rho_{\text{cont}}(x,y) & = \frac{\beta_a(x)\beta_{a'}(y)}{1 - \int \eta} \\
\rho_{\text{sing}}(x,y) & =  \min (\beta_a(x), \beta_{a'}(y))
\end{align}
This specific coupling makes the following upper bound involving the Total Variation norm straightforward. For all $0\leq a,a' \leq A $,
\begin{align*}
    \W_p^p(\beta_a, \beta_{a'}) &\leq \E\left[\abs{U-V}^p\right] \\
    &\leq \E\left[R^p\mathbbm{1}_{U\neq V}\right] \\
    &= R^p \operatorname{TV}(\beta_a, \beta_{a'}) \\
    &\overset{\text{projection}}{\leq} R^p \operatorname{TV}(\pi_a, \pi_{a'}) \\
    &= \frac12 R^p \int_{\R^d} \abs{\pi_a - \pi_{a'}} \d x \\
    &= R^p \frac{\abs{a-a'}}{2} \norm{h}_1.
\end{align*}
Thus,
\begin{align*}
    \abs{D(a)^{1/p} - D(a')^{1/p}} &= \abs{\W_p(\beta_0, \beta_a) - \W_p(\beta_0, \beta_{a'})} \\
    &\overset{\text{trig. ineq.}}{\leq} \abs{\W_p(\beta_a, \beta_{a'})} \\
    &\overset{\text{above}}{\leq} R \frac{\abs{a-a'}^{1/p}}{2^{1/p}} \norm{h}_1^{1/p}.
\end{align*}
Consequently, $D^{1/p}$ is Hölder, and thus continuous. By continuity of $t \mapsto t^p$, $D$ is thus continuous. We also have $D(0)=0$ and $D(A)=D_\star >0$. By noting $D_N = \min(D_\star, N)$, by application of the intermediate value theorem, we have the existence of $a_N\in(0,A]$, such that $D(a_N)=D_N$.

\subsection{Two hypotheses}
Set the following quantities:
\begin{equation*}
    I = \int_{\operatorname{supp}(h)} \frac{h^2}{b} <\infty, \qquad \kappa = \min\left(1, \frac{1}{\sqrt{8A^2I}}\right), \qquad \varepsilon_m = \frac{\kappa}{\sqrt{m}}.
\end{equation*}
The two hypotheses that we consider are:
\begin{equation*}
    (\pi_0, \pi_{a_N}) \qquad \textrm{and} \quad (\pi_{\varepsilon_ma_N}, \pi_{a_N}),
\end{equation*}
where $\varepsilon_m a_N \leq A$. Indeed,
\begin{equation*}
	\varepsilon_m a_N = \frac{\kappa}{\sqrt{m}} a_N \leq \min\left(1, \frac{1}{\sqrt{8A^2I}}\right) \frac{1}{\sqrt{m}} a_N \leq \frac{1}{\sqrt{m}} a_N \leq \frac{1}{\sqrt{m}} A \leq A.
\end{equation*}
We now prove that those belong to our hypothesis class $\mathcal{P}_N^{s,d,p,R}$. The support assumption, density and boundary conditions have already been verified for all $\pi_a$ for $0\leq a \leq A$. Now, we verify the Sobolev regularity constraint.

For the first hypothesis $(\pi_0, \pi_{a_N})$, we have using the definition of $a_N$, and the fact that the two measures $\pi_0$ and $\pi_{a_N}$ are radial, for all $\theta\in\S^{d-1}$:
\begin{equation*}
    \SW_p^p(\pi_0, \pi_{a_N}) = \W_p^p(\Ra_\theta \pi_0, \Ra_\theta \pi_{a_N}) = D(a_N) = D_N.
\end{equation*}
Since $\pi_0$ and $\pi_{a_N}$ are radial, there exist two functions $r_1, r_2 : \R \to \R$ such that
\begin{equation*}
	\forall \theta\in\S^{d-1}, \; \Ra_\theta\pi_0 = r_1 \; \text{and} \; \Ra_\theta\pi_{a_N} = r_2.
\end{equation*}
Consequently, there exists $C\in\R$ such that
\begin{equation*}
	\forall \theta\in\S^{d-1}, \W_p^p(\Ra_\theta\pi_0, \Ra_\theta\pi_{a_N} ) = \W_p^p(r_1, r_2) =C.
\end{equation*}
    Thus the spherical integrand function $f^p_{\pi_0, \pi_{a_N}}$ is constant. Considering its spherical Sobolev norm and the nullity of the image of a constant function by the Laplace-Beltrami operator, the Sobolev norm of $f_{\pi_0, \pi_{a_N}}^p$ satisfies
\begin{align*}
	\norm{f_{\pi_0, \pi_{a_N}}^p}_{H^{s+\frac{d-1}{2}}(\S^{d-1})} &= \norm{\left(1 - \Delta_{\S^{d-1}}\right)^{\frac{s+\frac{d-1}{2}}{2}}f_{\pi_0, \pi_{a_N}}^p}_{L^2(\S^{d-1})} \\
	&= \norm{f_{\pi_0, \pi_{a_N}}^p}_{L^2(\S^{d-1})} \\
	&= D_N \leq N.
\end{align*}
For the second hypothesis $(\pi_{\varepsilon_ma_N}, \pi_{a_N})$, we first observe that
$$\pi_{\varepsilon_ma_N} = (1-\varepsilon_m)\pi_0 + \varepsilon_m \pi_{a_N}.$$
Hence by linearity of the Radon transform, their unidimensional projections verify
$$\beta_{\varepsilon_m a_N} = (1-\varepsilon_m)\beta_{0} + \varepsilon_m \beta_{a_N}.$$
Consequently,
\begin{align*}
    \SW_p^p(\pi_{\varepsilon_m a_N}, \pi_{a_N}) &= \W_p^p(\Ra_\theta \pi_{\varepsilon_ma_N}, \Ra_\theta \pi_{a_N}) \\
    &= \W_p^p(\beta_{\varepsilon_ma_N}, \beta_{{a_N}}) \\
    &= \W_p^p((1-\varepsilon_m)\beta_{0} + \varepsilon_m \beta_{a_N}, \beta_{{a_N}}) \\
    &\overset{\W_p^p \text{cvx}}{\leq } (1-\varepsilon_m)\W_p^p(\beta_0, \beta_{a_N}) + \varepsilon_m \W_p^p(\beta_{a_N}, \beta_{a_N}) \\
    &\leq (1-\varepsilon_m)D_N.
\end{align*}
Then, by a similar line of argument to that above, wy leveraging the radiality of the involoved probability measures, the associated Sliced-Wasserstein integrand is constant on the sphere. The control over its Sobolev norm is the following:
\begin{equation*}
    \norm{f_{\pi_{\varepsilon_m a_N}, \pi_{a_N}}^p}_{H^{s+\frac{d-1}{2}}(\S^{d-1})} = \W_p^p(\Ra_\theta \pi_{\varepsilon_ma_N}, \Ra_\theta \pi_{a_N}) \leq D_N \leq N.
\end{equation*}
Consequently, the two constructed hypotheses belong to $\mathcal{P}_N^{s,d,p,R}$.

\subsection{Conclusion}

\paragraph*{Metric separation}
By using the above results, we get the metric separation of our two constructed hypotheses for the Sliced Wasserstein distance:
\begin{equation*}
    \abs{\SW_p^p(\pi_0, \pi_{a_N}) - \SW_p^p(\pi_{\varepsilon_m a_N}, \pi_{a_N})} \geq D_N - (1-\varepsilon_m)D_N \geq \boxed{\frac{\kappa D_N}{\sqrt{m}}}.
\end{equation*}

\paragraph*{Statistical proximity}
Using Kullback-Leibler divergence and $\chi^2$-divergences, we have
\begin{align*}
    \kl{(\pi_{\varepsilon_ma_N}\otimes \pi_{a_N})^{\otimes m}}{(\pi_0\otimes \pi_{a_N})^{\otimes m}} &= m \kl{\pi_{\varepsilon_ma_N}\otimes \pi_{a_N}}{\pi_0\otimes \pi_{a_N}} \\
    &= m \kl{\pi_{\varepsilon_ma_N}}{\pi_0} \\
    &\overset{\text{\cite{tsybakov2009nonparametric} lemma 2.7}}{\leq } m \chi^2\left( \pi_{\varepsilon_m a_N} \vert\vert \pi_0\right) \\
    &= m \int_{\Omega} \frac{(\pi_{\varepsilon_ma_N}(x) - b(x))^2}{b(x)} \d x \\
    &= m\varepsilon_m^2 a_N^2 I \\
    &\leq \kappa^2 A^2 I \\
    &\leq \boxed{\frac{1}{8}}.
\end{align*}

\paragraph*{Conclusion}
Hence, by application of Le Cam's method (see \cite{tsybakov2009nonparametric} Theorem 2.2 (iii)), the two hypotheses being separated by $2s = 2\frac{\kappa D_N}{\sqrt{m}}$, and statistically close, we have:
\begin{equation}
    \inf_{A\in \mathcal{A}} \sup_{ (\mu, \nu) \in \mathcal{P}_N^{s,d,p,R}} \E\left[ \abs{\SW_p^p(\mu,\nu) - A(\mathcal{D}_m(\mu, \nu))}\right] \geq \frac{3\kappa D_N}{16\sqrt{m}} = \frac{3\kappa}{16\sqrt{m}}\min(D_\star, N).
\end{equation}
The upper bound can be deduced from the one proved by \cite{Manole2022}. Indeed, the hypothesis set we consider is included in the one of \cite{Manole2022}. Thus, their upper bound can be directly extended to our setting, yielding
\begin{equation*}
    \inf_{A\in \mathcal{A}} \sup_{ (\mu, \nu) \in \mathcal{P}_N^{s,d,p,R}} \E\left[ \abs{\SW_p^p(\mu,\nu) - A(\mathcal{D}_m(\mu, \nu))}\right]\lesssim  \frac{1}{\sqrt{m}}.
\end{equation*}
This concludes the proof and provide the minimax rate over the class $\mathcal{P}_N^{s,d,p,R}$.

%\erwan{pas clair pour moi}\abel{on change juste le domaine d'intégration pour la norme Sobolev, on le précise souvent $H^s(A)$ pour un domaine A}
%\textcolor{blue}{Définitions à homogénéiser}\abel{oui je dois réorganiser, c'est un peu la pagaille en dessous}
%\erwan{on a toujours besoin de cylindre ?}\abel{oui il est indispensable dans cette partie, on fait le transfert espace entrée -> cylindre donc on a  cylindre voisinage Sobolev. Ensuite on fait inversion locale paramétrique qui donne cylindre voisinage Sobolev CDF -> cylindre voisinage Sobolev Quantile. Ensuite on utilise la compacité du clyindre borné, et la condition d'identité sur le voisinage du bord des mesures pour déduire le Sobolev Global sur le cylindre pour la différence des quantiles. ENfin on intègre 1 coup sur la longueur du cylindre pour obtenir Sobolev global sur la sphère, ce qu'on voulait.}

\section{Regularity transfer}\label{sec:regularity-transfer}
The aim of this section is to show a sufficient condition on densities of distributions $\mu, \nu$ to get Sobolev regularity of $q_{\Ra_\theta\mu} - q_{\Ra_\theta\nu}$ on $[0,1]\times \S^{d-1}$. To this aim, we first define the nàtions of regularity, then use the Radon regularity transfer from \cite{natterer2001mathematics}, then a parametric version of the local inverse theorem from \cite{krantz2002implicit}, to finally show how the boundary condition of \ref{hyp:regularity} allow to retrieve the global regularity of the integrand. For further details on Radon transform, we refer to \cite{rubin2015introduction,natterer2001mathematics}.

We would like to point out that a less restrictive condition on probability distributions than imposed by \ref{hyp:regularity} is possible; however, for the sake of simplicity, we restrict ourselves to the given assumptions, as the extension to wider cases could be made, by following a similar proof process. In this section, to keep the notation simple, we will write $\Omega = B(0,R)$.

\subsection{Sobolev norms}
We recall the definition of Sobolev space over $\R^d$ that we use for densities of measures in our setting, and the associated norm for a given function $g\in H^s(\Omega)$:
\begin{equation}
    H^s(\Omega) = \left\{ g\in L^2(\R^d) \; : \; \norm{\left(1-\Delta\right)^{s/2}g}_{L^2\left(\R^d\right)}<\infty \; \text{and} \; \operatorname{supp}(g) \subset \bar{\Omega}\right\},
\end{equation}
\begin{equation}
   \textrm{and} \quad  \norm{g}_{H^s(\Omega)} = \norm{g}_{H^s(\R^d)}.
\end{equation}
For any functional space $\mathcal{G}(U)=\{g : U \to \R\}$, we define its localized version $\mathcal{G}_{\mathrm{loc}}(U)$ as the set of functions $g$ such that $\chi g\in \mathcal{G}(U)$ globally for every cut function $\chi\in C_c^\infty(U)$, with $\chi g$ extended by zero outside the domain. Accordingly, we define $H^s_{\text{loc}}(\R^d)$.

We now provide on the cylinder $\Z = \R\times\S^{d-1}$ three definitions of Sobolev regularity using respectively Laplacian, angular derivatives and charts. Specifically, their local versions are equivalent.
%, namely, the one using the Laplacian operator, the one using charts, and the specific one defined by \cite{natterer2001mathematics}.
%\erwan{Homogénéiser entre $\Z^d$ et $\Z$ dans les paragraphes qui suivent}\abel{ok fait}\abel{recorrigé}

\begin{description}
	\item[\textbf{Laplace operator.}] Recall that the Laplace operator $\Delta_{\Z}$ over $\Z = \R\times\S^{d-1}$ is defined as the sum of the  Laplace-Beltrami operator on the sphere $\Delta_{\S^{d-1}}$ and of the double derivative operator $\partial_r^2$, that is $\Delta_{\Z} = \partial_r^2 + \Delta_{\S^{d-1}}$. Then, the Sobolev space $H^s_\Delta(\Z)$, and its associated norm for $g\in H^s_\Delta(\Z)$ are defined as
	\begin{align}
    &H^s_\Delta(\Z) = \left\{ g\in L^2(\Z) \; : \; \norm{g}_{H^s_\Delta\left(\Z\right) }< \infty \right\}, \\
		&\textrm{with} \quad \norm{g}_{H^s_\Delta\left(\Z\right)} = \norm{\left(1-\Delta_{\Z}\right)^{s/2}g}_{L^2\left(\Z\right)}.
	\end{align}
	This definition is also valid if we replace $\Z$ by $ A \subset \Z$ (\textit{e.g.} $[0,1]\times \S^{d-1}$), replacing the above norm by
    %we only need to integrate on this sub-domain to get the following norm:
    $$\norm{g}_{H^s_\Delta(A)} = \norm{\left(1-\Delta_{\Z}\right)^{s/2}g}_{L^2(A)}.$$
	\item[\textbf{Natterer's definition.}] \cite{natterer2001mathematics} introduces the Sobolev norm based on angular derivatives as
	\begin{equation}
		\norm{g}_{\bar{H}^s(\Z)}^2 = \int_{\S^{d-1}}\int_\R \sum_{\abs{k}+l\leq s}\abs{D_\theta^k \frac{\partial^l}{\partial r^l} g(\theta,r)}^2 \d r \d \theta,
	\end{equation}
    %\erwan{Pourquoi $\bar{H}$ ici?}\abel{c'est une norme différente définie et employée par natterer pour son résultat.}\erwan{Je ne suis pas fan de la notation $\bar{H}$, qui me fait penser à la fermeture de $H$. Comme c'est basé sur les angles, on pourrait mettre $H_{angle}^s(\Z)$? Pour que ce soit aussi similaire aux deux autres notations}\abel{je préfère garder la barre, c'est la notation de Natterer, ça facilite le chemin au lecteur si il va voir la référence.}\erwan{Cela porte à confusion pour tout lecteur qui ne va pas voir la référence. Mais ok.}
	for an integer index $s$. This definition can be extended to any $s\geq 0$, using the standard Hilbertian interpolation norm \citep[see][page 45]{natterer2001mathematics}.
	Note that this definition is also valid if we consider a sub-domain on the cylinder $\Z$.
	\item[\textbf{Definition via charts.}]  On $\Z = \R\times\S^{d-1}$, consider $\{(U_\alpha,C_\alpha)\}_{\alpha\in \N}$ %\erwan{dans quel espace vit $\alpha$ ?}\abel{c'est une famille quelconque, on peut dire indexée par $\N$ ici, mais c'est implicite quand on parle d'atlas.}
    a smooth atlas, where the open sets $U_\alpha$ forms a covering of $\Z$, and the charts $C_\alpha:U_\alpha\to V_\alpha\subset\mathbb R^d$
	are smooth diffeomorphisms onto open sets. For $s\geq0$, define
	\begin{equation}
    H^s_{\mathrm{charts},\mathrm{loc}}(\Z) = \left\{ g\in L^2_{\mathrm{loc}}(\Z): (\chi g)\circ C_\alpha^{-1}\in H^s(\mathbb R^d),\; \forall\alpha,\ \forall\chi\in C_c^\infty(U_\alpha) \right\},
	\end{equation}
	where $(\chi g)\circ C_\alpha^{-1}$, defined on $V_\alpha$, is extended by setting it to zero on $\mathbb R^d\setminus V_\alpha$.
\end{description}
%\abel{Pourquoi ces modifications ??? >>> }\erwan{C'est ce que tu avais écrit ci-dessous, je l'ai juste repris avec des notations génériques}\abel{c'est vraiment très standard les notations loc sur des espaces de Sobolev, je crais que en l'état ça rende le propos plus confus pour quiconque est familier avec le concept}\erwan{On peut en discuter. Mais tu n'écris pas uniquement pour les personnes qui sont familières avec les concepts que tu manipules. C'est important qu'une personne qui fait des stats et pas de géométrie différentielle/analyse réussisse à comprendre le raisonnement}
With the definition of localized spaces introduced above, we can define the localized spaces associated with the two previous definitions, namely $H^s_{\Delta, \text{loc}}(\Z), \bar{H}^s_{\text{loc}}(\Z)$, since  $H^s_{\mathrm{charts},\mathrm{loc}}(\Z)$ is already defined locally.

%\erwan{vérifier les notations ici, elles ne semblent pas correspondre à ce qui précède}\abel{je confirme qu'elles sont bonnes, ce sont les versions localisées des espaces précédemments définis.}\erwan{Ok, ce que je n'avais pas compris, c'est que $H_{chart}$ est défini en localisé seulement et ici tu étends les définitions des 2 autres espaces sur $\Z$ et de l'espace sur $\R^d$. Les 3 espaces n'ont pas le même statut.}\abel{oui, ça décrit un même type de régularité, et la caractérisation par cartes est l'objet le plus mobile pour travailler avec}.
%, or more generally $H^s_{\mathrm{loc}}(U)$ consists of functions $g$ such that $\chi g\in H^s$ globally for every cut function $\chi\in C_c^\infty(U)$, with $\chi g$ extended by zero outside the domain. For each, the localized version rely on the global definition given earlier.

The localizations of Natterer's Sobolev space coincide with the Sobolev space defined by the charts, as used in \cite[proof of Theorem IV.2.2, p.~95]{natterer2001mathematics}. On the cylinder $\Z$, these also coincide with the localized Laplacian Sobolev spaces, as stated in \cite[Remark 10]{grosse2013sobolev}. Hence, those three localized definitions on the cylinder coincide, and we will use in the sequel the notation $H^{s}_{\text{loc}}(\Z)$ interchangeably for any of these three spaces.
Note that the definition via charts is more flexible, and will allow us to transfer results from flat spaces onto manifolds.
%, which will be of particular importance later.

\subsection{Radon's regularity transfer}
\begin{proposition}[Regularity Transfer, Theorem 5.3 \cite{natterer2001mathematics}]\label{natterer-true}
    For all $s\geq0$, there exist positive constants $c(s,d)$ and $C(s,d)$ such that, for all $f\in \C^{\infty}_c(\Omega)$,
    \begin{equation}
        c(s,d)\norm{f}_{H^s(\Omega)} \leq \norm{\Ra f}_{\bar{H}^{s+\frac{d-1}{2}}}(\Z) \leq C(s,d)\norm{f}_{H^s(\Omega)}.
    \end{equation}
\end{proposition}
Since the global result of Proposition~\ref{natterer-true} implies the local one, we have for $f\in H^s(\Omega)$,
\begin{equation}
	\Ra f \in \bar{H}^{s+\frac{d-1}{2}}_{\text{loc}}(\Z).
\end{equation}

%By the equivalence of the local Sobolev regularity we mention earlier, noting $H^{s+\frac{d-1}{2}}_{\text{loc}}(\Z)$ the common space of functions associated,
%\erwan{La notation précédente corrosepond à l'espace Sobolev $H^s(\Z)$ mais $H^s$ n'est pas défini sur $\Z$ mais sur $\Omega$. Problème de notations ? Je choisirais une autre notation pour l'espace localisé commun, qui peut être introduite en fin de partie 10.1}\abel{l'extension lisse et l'équivalence entre les trois espaces locaux, fait que c'est bien défini pareil, on la note comme ça pour rendre plus léger, puisque on regarde des objets sur $\Z$}

\begin{corollary}\label{natterer}
    For all $R>0$, let $\Omega = B(0,R)$. Then, for all $s\geq0$, the Radon transform is a continuous operator:
    \begin{equation}
        \Ra \;:\; H^s\left(\Omega\right)\;\longrightarrow\; H^{s+\frac{d-1}{2}}_{loc}(\R \times \S^{d-1}).%(-R, R)
    \end{equation}
    Consequently, under Assumption~\ref{hyp:regularity}, since $\mu, \nu\in H^s$,
    \begin{equation}
	   \Ra\mu, \Ra\nu \in H^{s+\frac{d-1}{2}}_{loc}(\R \times \S^{d-1}).%(-R, R)
	\label{controle-radon}
\end{equation}
\end{corollary}

%Therefore, under Assumption~\ref{hyp:regularity} including $\mu, \nu\in H^s$, (Theorem 5.3 \cite{natterer2001mathematics}) \erwan{pourquoi est-ce que tu as besoin du Theorem 5.3 ici ?}\abel{c'est le seul outil qu'on a pour affirmer que les transformées de Radon de fonctions lisses sont lisses au sens de Sobolev. On peut dire Corollary~\ref{natterer} sinon}\erwan{Oui, effectivement, il vaut mieux faire référence à la proposition plutôt qu'au théorème. Si la proposition découle directement du thèorème, il faut ajouter la référence du théorème dans le titre de la proposition} gives
%\begin{equation}
%	\Ra\mu, \Ra\nu \in H^{s+\frac{d-1}{2}}_{loc}(\R \times \S^{d-1}).%(-R, R)
%	\label{controle-radon}
%\end{equation}
%\erwan{Ajouter cette équation en deuxième statement de la proposition 10.2 pour y faire référence plus facilement après}\abel{plutôt citer le théorème pour dir qu'on a ça non ?}\erwan{Comme tu vas y faire référence après, je mettrais directement dans le théorème. "In addition, under Assumption ..., we have" et l'équation 51}

\subsection{Parametric local inversion for Sobolev norms}

We aim to establish the Sobolev regularity of the inverse of a map between cylinders, namely $(-R,R)\times\S^{d-1}$ and $(0,1)\times\S^{d-1}$. To this end, we work localize the result with charts, which allow us to represent the map as a map between open subsets of the flat space $\R^d$. We can then apply a local Sobolev inverse function theorem, derived as a corollary of the global inversion theorem  of \cite{inci2013regularity}, to obtain the desired regularity of the local inverses. Finally, using the characterization of Sobolev regularity on manifolds through charts, we recover the global Sobolev regularity of the inverse on the cylinder.

%\erwan{Je mettrais le résultat suivant dans un environnement Corollaire pour y faire plus facilement référence dans la suite}
%\erwan{Remplacer $\Phi$ par $\Psi$ dans le paragraphe ci-dessous pour indiquer au lecteur qu'on va utilsier le corollaire pour $\Psi$.}

The key result we rely on for preservation of Sobolev regularity by inversion is Lemma B.6 in \cite{inci2013regularity}, which states a global SObolev inversion theorem. In our setting, e use a local corollary of it: for an open set $O\subset\R^d$, any $z_0 \in O$, and a real index $t>d/2+1$, if $\Psi\in H^t_{\mathrm{loc}}(O;\R^d)$
%\erwan{besoin de préciser $O$ et $\R^d$ ici ? Même question plus bas dans le même paragraphe.}
%\abel{Oui, puisque là on va avoir des espaces de départ et arrivée qui changent, et qu'on fait inversion locale, donc on veut des petits ouverts}

and $\det D\Psi(z_0)\ne0$, then $\Psi$ admits a local $C^1$-inverse near $\Psi(z_0)$ in $H^t_{\mathrm{loc}}$. Indeed, after affine normalization at $z_0$, a smooth cutoff on a sufficiently small neighborhood extends $\Psi$ near $z_0$ to a global diffeomorphism $G=\mathrm{id}+h$, with $h\in H^t(\R^d;\R^d)$ and $\|Dh\|_\infty<1$, to which Lemma B.6 applies.
%\erwan{C'est l'explication de la preuve du Lemme B.6 ?}
%\abel{c'est plutôt comment on va l'utiliser}

Other local inverse theorems suited for Sobolev regularity could have been employed, for instance: \cite{548452bd-7509-3b33-af13-677636f428b5,krantz2002implicit} in Theorem 6.3.6 and Example 6.3.7. We choose to focus on the result provided by \cite{inci2013regularity}, since it applies straightforwardly to our setting through the charts characterization.

We could now work on the specific instance that interest us. Recall that from Assumption~\ref{hyp:support}, $\supp{\mu}\subset \Omega$ and $\mu \in H^s(\Omega)$. Let us consider
\begin{equation*}
    \psi : \left\{
    \begin{matrix}
        (-R,R) \times \S^{d-1}  &\longrightarrow   (0,1) \times \S^{d-1} \\
        (r, \theta) &\longmapsto  (F_{\Ra_\theta \mu}(r), \theta)
    \end{matrix}\right.
\end{equation*}
where $F_{\Ra_\theta\mu}(x) = \Ra_\theta \mu \left((-R,x]\right) = \int_{-R}^x \Ra_\theta \mu (t) \d t$. %\erwan{à déplacer à la fin de la preuve pour généraliser : Here $\psi$ has been defined from $\mu$, the result nevertheless holds without loss of generality for $\nu$.}
According to \eqref{controle-radon}, by integration, we have $F_{\Ra_\theta \mu} \in H^{s+\frac{d-1}{2}}_{loc}\left((-R,R) \times \S^{d-1}\right)$. Hence, since the remaining coordinate is smooth, we have
\begin{equation*}
	\psi \in H^{s+\frac{d-1}{2}}_{loc}\left((-R,R) \times \S^{d-1}, (0,1)\times \S^{d-1}\right).
\end{equation*}

To apply the local inverse theorem preserving Sobolev regularity \citep[Lemma B.6 in][]{inci2013regularity}, we need to move the problem in a flat space. Let $(r_0, \theta_0)\in (-R,R) \times \S^{d-1}$. Around $\theta_0$, consider a smooth chart ($\C^\infty$-diffeomorphism, \textit{e.g.} stereographic projection) $\kappa : U \subset \S^{d-1} \to V \subset \R^{d-1}$, where $U,V$ are two open sets, with $\theta_0 \in U$.
%Consider around $(r_0, \theta_0)\in (-R,R) \times \S^{d-1}$, the smooth chart \erwan{smooth ici c'est un difféomorphisme $C^{\infty}$ ?}\abel{oui absolument !}\erwan{Je le mettrais explicitement la première fois, on utilise souvent smooth comme adjectif plus général de régularité. Si c'est classique, pas de soucis, mais juste le préciser la première fois pour qu'il n'y ait pas de confusion} (\textit{e.g.} stereographic projection) \erwan{qu'est-ce que $U$ et $V$ ? }\abel{two open sets} around $\theta_0\in U$,  $\kappa : U \to V \subset \R^{d-1}$,
Let us introduce the product chart
\begin{equation*}
    C : \left\{
    \begin{matrix}
        \R\times U  &\longrightarrow &   \R\times V \\
        (r,\theta) &\longmapsto &  (r, \kappa(\theta))
    \end{matrix}\right..
\end{equation*}
By definition, the representant by charts $\Psi$ of $\psi$ satisfies $\Psi = C \circ \psi \circ C^{-1}$. Thus, we have
\begin{equation*}
    \Psi : \left\{
    \begin{matrix}
        (-R,R) \times V  &\longrightarrow &   (0,1) \times V \\
        (r, y) &\longmapsto &  (F_{\Ra_{\kappa^{-1}(y)} \mu}(r), y)
    \end{matrix}\right..
\end{equation*}
Since the chart $\kappa$ is smooth, the first component of $\Psi$ is $H^{s+(d-1)/2}_{\mathrm{loc}}(\R^d)$. Thus,  %\erwan{j'y crois mais je ne saurais pas le justifier}\abel{les difféo $\C^\infty$ inverses l'un de l'autre composés avec la fonction identité c'est immédiat. pour la première composante, on compose des difféo $\C^\infty$ avec première composante de $\psi$ qui est lisse, on garde la même lisseur Sobolev.}.
we have
\begin{equation*}
	\Psi \in H^{s+\frac{d-1}{2}}_{\mathrm{loc}}((-R,R) \times V, \R^d).
\end{equation*}
%Furthermore by Assumption~\ref{hyp:regularity}, % $s>\frac{3}{2}$ \textit{i.e.}
%$s+\frac{d-1}{2} > \frac{d}{2} +1$.
%on the $d$-dimensional manifold $(-R,R) \times \S^{d-1}$,
Since $H^{1+\frac{d}{2}+\varepsilon}\left((-R,R) \times \S^{d-1}\right)  \subset \C^1\left((-R,R) \times \S^{d-1}\right)$ (by a standard Sobolev injection argument), and, by Assumption~\ref{hyp:regularity}, $s>3/2$, we obtain the Sobolev injection %\erwan{car $H^{1+\varepsilon} \subset C^1$?}\abel{non, $H^{1+\frac{d}{2}+\varepsilon} \subset C^1$ en dimension $d$}
\begin{align}
H^{s+\frac{d-1}{2}}_{loc}\left((-R,R) \times \S^{d-1}\right) \hookrightarrow \C^1_{loc}\left((-R,R) \times \S^{d-1}\right).
\end{align}
Consequently, $\psi \in \C^1_{loc}\left((-R,R) \times \S^{d-1}\right)$. Hence, by definition of $\Psi$, $\Psi \in \C^1_{loc}\left((-R,R) \times V\right)$  have a derivative everywhere on its domain, that is for all $(r,y) \in (-R,R) \times V$,
\begin{equation*}
    J_{(r, y)}\Psi = \left(\begin{array}{c|c}
        \Ra_{\kappa^{-1}(y)}\mu (r)   & \partial_y\left[ F_{\Ra_{\kappa^{-1}(y)}\mu}(r) \right] \\\hline
        0                                           & \operatorname{Id}_{d-1}
    \end{array}\right) \in \operatorname{GL}_d(\R),
\end{equation*}
since $\det \left(J_{(r, y)}\Psi\right) = \Ra_{\kappa^{-1}(y)}\mu (r) > 0$ by strict positivity of projected densities on $(-R,R)$ coming from Assumption~\ref{hyp:support}.% \erwan{Cela découle vraiment de l'hypothèse ? Car la droite de direction $\theta$ est de mesure nulle.}\abel{c'est la transformée de Radon dans la direction $\theta$, c'est une mesure "push-forward", donc une mesure de proba, je ne saisis pas bien...}\erwan{My bad}
%We could now apply the corollary we state of \cite[Lemma B.6]{inci2013regularity}.
For all $\theta\in\S^{d-1}$, strict positivity of the projected density implies that $F_{\Ra_\theta\mu}$ maps bijectively $(-R,R)$ into $(0,1)$. Thus $\psi$ is bijective and its local inverses corresponds and cover all the target subcylinder.

We have proved that $\Psi \in H^{s + \frac{d-1}{2}}_{\mathrm{loc}}((-R,R)\times V;\R^d)$, with $(r_0,\kappa(\theta_0)) \in (-R,R)\times V$ and
$\det \left(J_{(r_0, \kappa(\theta_0))}\Psi\right) > 0$. Thus, by an application of Lemma B.6 in \cite{inci2013regularity}, $\Psi$ admits a local $C^1$-inverse near $\Psi(r_0, \kappa(\theta_0))$ and $\Psi^{-1} \in H^{s+\frac{d-1}{2}}_{\mathrm{loc}}( (0,1) \times V, \R^d)$.

Thus, by definition of $\Psi$, we have $\Psi^{-1}(u,y) = (q_{\Ra_{\kappa^{-1}(y)}\mu}(u), y)$, and $\Psi^{-1} = C \circ \psi^{-1} \circ C^{-1}$.
Since the atlas (the set of charts) covers the whole space, we retrieve by charts characterization of Sobolev regularity the result in the whole space:
\begin{equation*}
	\psi^{-1} \in H^{s+\frac{d-1}{2}}_{\mathrm{loc}}((0,1)\times \S^{d-1}, (-R,R)\times\S^{d-1}).
\end{equation*}
Considering only the first coordinate gives
\begin{equation*}
	(r, \theta) \mapsto q_{\Ra_{\theta}\mu}(r) \in H^{s+\frac{d-1}{2}}_{\mathrm{loc}}((0,1)\times \S^{d-1}).
\end{equation*}
Applying the same reasoning to $\nu$ instead of $\mu$ concludes this part of the proof.

\subsection{Local to global regularity}
By Assumption~\ref{hyp:regularity}, both $\mu, \nu$ are identical on a neighborhood of the boundary of their domain $\Omega=B(0,R)$. Hence, there exists $c\in(0,R)$ such that $\forall \theta \in \S^{d-1}, \; \vert r\vert > R-c \Longrightarrow F_{\Ra_\theta\mu}(r) = F_{\Ra_\theta\nu}(r)$. Since $\mu, \nu$ are probability measures, and $\Ra$ is symmetric, there exists $c' = F_{\Ra_\theta\mu}(c) = F_{\Ra_\theta\nu}(c) \in (0,1)$ such that $\forall \theta\in\S^{d-1}, \forall r\in[0,c']\cup[1-c',1], \; q_{\Ra_\theta\mu}(r) = q_{\Ra_\theta\nu}(r)$.

In addition, since $[c',1-c']\times \S^{d-1}$ is compact, by a finite-covering bound, along with the nullity of the difference $q_{\Ra_\theta\mu} -q_{\Ra_\theta\nu}$ on the two sub-cylinders $[0,c']\times \S^{d-1}$ and $[1-c',1]\times \S^{d-1}$, we obtain the finiteness of the global Sobolev norm on $[0,1]\times \S^{d-1}$:
\begin{equation*}
    q_{\Ra_\theta\mu} -q_{\Ra_\theta\nu} \in H^{s+\frac{d-1}{2}}([0,1] \times \S^{d-1}).
\end{equation*}
Recall that
\begin{align}
\W_p^p(\Ra_\theta\mu, \Ra_\theta\nu) = \int_0^1 \abs{q_{\Ra_\theta \mu}(r) - q_{\Ra_\theta \nu}(r)}^p \d r.
\end{align}
For all $p\in \{2,4,\dots\}$, the absolute value disappears. By using the Banach algebra structure (since $s+\frac{d-1}{2} > \frac{d}{2}$), we get
\begin{equation*}
    \left(q_{\Ra_\theta\mu} -q_{\Ra_\theta\nu}\right)^p \in H^{s+\frac{d-1}{2}}([0,1] \times \S^{d-1}).
\end{equation*}
Hence by integration along $[0,1]$, we get
\begin{equation*}
    \boxed{\theta \mapsto \W_p^p\left(\Ra_\theta\mu, \Ra_\theta\nu\right) \in H^{s+\frac{d-1}{2}}(\S^{d-1}).}
\end{equation*}

\section{Proof of Lemma~\ref{bruit_residuel}}
\label{sec:residual-noise}
We show here the statistical control over the noise on the sphere, based on statistical upper bounds established in \cite{bobkov2019one}. First, for any unidimensional probability measure $\pi$, we let
\begin{equation}
    \operatorname{J}_1(\pi) = \int_{-\infty}^\infty \sqrt{F_\pi(x)(1-F_\pi(x))} \d x.
    \label{j1}
\end{equation}
We reformulate here the result stated in \cite{bobkov2019one}, as a consequence of their Theorem 3.2  \citep[see][p.25, after Theorem 3.2]{bobkov2019one}.
\begin{theorem}[Theorem 3.2 in  \cite{bobkov2019one}]\label{bobkov-ledoux}
    For all $m\in\N^\star$,
    $\E[\W_1^2(\pi,\pi_m)] \leq \operatorname{J}_1^2(\pi)/m.$
\end{theorem}
In our setting of sliced probability measures, in view of \ref{hyp:support} the support of the $\Ra_\theta\mu, \Ra_\theta\nu$ and their empirical counterparts is included in  $[-R/2,R/2]$, for all $\theta\in\S^{d-1}$. Besides, $F_\pi(1-F_\pi)\leq 1/4$. Thus,  for all $\theta\in\S^{d-1}$, by \eqref{j1},
$\operatorname{J}_1(\Ra_\theta\mu)\leq R/2$ and $ \operatorname{J}_1(\Ra_\theta\nu) \leq R/2$. We could now start to prove the \ref{bruit_residuel}. Let us define for $(r,\theta)\in [0,1]\times \S^{d-1}$,
\begin{align*}
    g^p(r,\theta) &= \abs{q_{\Ra_\theta \mu}(r) - q_{\Ra_\theta \nu}(r)}^p, \\
    g_m^p(r,\theta) &=  \abs{q_{\Ra_\theta \mu_m}(r) - q_{\Ra_\theta \nu_m}(r)}^p,
\end{align*}
using this notation, we recall that $f$ and $f_m$ are defined as in the main part of the article for $\theta\in\S^{d-1}$ as
\begin{align*}
	f^p(\theta) &= \int_0^1 \abs{g(r,\theta)} \d \lambda_1(r) \\
	f_m^p(\theta) &= \int_0^1 \abs{g_m(r,\theta)} \d \lambda_1(r),
\end{align*}
where $\lambda_1$ is the Lebesgue measure over $\R$. Recalling that $\unif$  denotes the uniform probability measure over $\S^{d-1}$, we have
\begin{align*}
    \sigma_m^2 &= \E\left[\int_{\S^{d-1}} \left(f_m^p - f^p\right)^2 \d\unif\right] \\
    &= \E\left[\int_{\S^{d-1}} \left(\int_0^1 \abs{g}^p - \abs{g_m}^p \d\lambda_1 \right)^2 \d\unif\right] \\
    &\leq \E\left[\int_{\S^{d-1}} \left(\int_0^1 \abs{\abs{g}^p - \abs{g_m}^p} \d\lambda_1 \right)^2 \d\unif\right] \\
    &\overset{\text{trig. and } \ref{hyp:support}}{\leq} \E\left[\int_{\S^{d-1}} \left(\int_0^1 pR^{p-1}\abs{g-g_m} \d\lambda_1 \right)^2 \d\unif\right] \\
    &= p^2R^{2(p-1)} \E\left[\int_{\S^{d-1}} \left(\int_0^1 \abs{q_{\Ra_\theta \mu} - q_{\Ra_\theta \nu} - q_{\Ra_\theta \mu_m} + q_{\Ra_\theta \nu_m}} \d\lambda_1 \right)^2 \d\unif(\theta)\right] \\
    & = p^2R^{2(p-1)} \E\left[\int_{\S^{d-1}} \left(\int_0^1 \abs{(q_{\Ra_\theta \mu} - q_{\Ra_\theta \mu_m}) - (q_{\Ra_\theta \nu} - q_{\Ra_\theta \nu_m})} \d\lambda_1\right)^2 \d\unif(\theta)\right] \\
    &\overset{\text{trig.}}{\leq} p^2R^{2(p-1)} \E\left[\int_{\S^{d-1}} \left( \W_1(\Ra_\theta\mu, \Ra_\theta\mu_m) + \W_1(\Ra_\theta\nu, \Ra_\theta\nu_m)\right)^2 \d\unif(\theta)\right] .
\end{align*}
This yields the following bound on $\sigma_m$:
\begin{align*}
    \sigma_m &\leq pR^{p-1} \sqrt{\E \int_{\S^{d-1}} \left[\W_1(\Ra_\theta\mu, \Ra_\theta\mu_m) + \W_1(\Ra_\theta\nu, \Ra_\theta\nu_m)\right]^2 \d\unif(\theta) } \\
    &\overset{\text{trig. Minkowski}}{\leq} pR^{p-1} \left[\sqrt{\E \int_{\S^{d-1}} \W_1^2(\Ra_\theta\mu, \Ra_\theta\mu_m)\d\unif(\theta)}  + \sqrt{\E \int_{\S^{d-1}} \W_1^2(\Ra_\theta\nu, \Ra_\theta\nu_m) \d\unif(\theta)} \right] \\
    &\overset{\text{\cite{bobkov2019one} bound}}{\leq} pR^{p-1} \left[ \sqrt{\int_{\S^{d-1}} \frac{\operatorname{J}_1^2(\Ra_\theta\mu)}{m} \d\unif(\theta) } + \sqrt{\int_{\S^{d-1}} \frac{\operatorname{J}_1^2(\Ra_\theta\nu)}{m} \d\unif(\theta)}   \right]\\
    &\overset{\text{\ref{hyp:support}}}{\leq} pR^{p-1} \left[ \frac{R/2}{\sqrt{m}} + \frac{R/2}{\sqrt{m}}   \right]\\
    &= \boxed{\frac{pR^p}{\sqrt{m}}},
\end{align*}
which concludes the proof.

\section{Non-asymptotic noisy Monte-Carlo integration with a growing number of control variates}
We provide more details to the decompositions mentionned in the main text.
\paragraph*{Signal} The signal $g$ can be written as $g = \alpha^\star + (\beta^\star)^\top \h_{L} + \varepsilon^\star_{L},$ where
\begin{align}
    \alpha^\star &= \scal{1}{g}_\H = \E_{\mathbb{Q}_m}\left[P(g1)\right] = P(g) \label{def-beta-star} \\
    \quad \beta^\star &= \underset{\beta\in\R^{L}}{\operatorname{arg min}}\min_{\alpha\in\R} \norm{g-\alpha-\beta^\top \h_{L}}_\H^2 = P(\h_{L}\h_{L}^\top)^{-1}P(\h_{L}g) \label{def-beta-star2}\\
    \varepsilon^\star_{L} &= g - \alpha^\star - (\beta^\star)^\top \h_{L}. \label{def-beta-star3}
\end{align}
Consequently by orthogonality $P(\varepsilon^\star_{L}) = 0$ and $P(\h_{L} \varepsilon^\star_{L}) = 0$.

\paragraph*{Noise} The noise field $\eta_m$ takes the form $ \eta_m = \tilde{\alpha}_m + (\tilde{\beta}_m)^\top\h_{L} + \tilde{\varepsilon}_{m,{L}}$,
    where for $\mathbb{Q}_m$-almost every $\omega$
    \begin{align*}
        \tilde{\alpha}_m(\omega) &= \scal{1}{\eta_m(\omega, \cdot)}_\H = P(\eta_m(\omega,.)), \\
        \tilde{\beta}_m(\omega) &= \underset{\beta \in \R^{L}}{\operatorname{arg min}}\min_{\alpha\in\R} \norm{\eta_m(\omega,\cdot) -\alpha-\beta^\top \h_{L}}_\H^2 = P(\h_{L}\h_{L}^\top)^{-1}P(\h_{L}\eta_m(\omega,.)) \\
        \tilde{\varepsilon}_{m,{L}}(\omega, \cdot) &= \eta_m(\omega, \cdot) - \tilde{\alpha}_m(\omega) - (\tilde{\beta}_m(\omega))^\top \h_{L}
    \end{align*}
Consequently, for $\mathbb{Q}_m$-almost every $\omega$, $P(\tilde{\varepsilon}_{m,{L}})=0 $ and $P(\h_{L}\tilde{\varepsilon}_{m,{L}})=0 $.

\paragraph*{Observed signal} The observed signal has the following orthogonal decomposition:
\begin{equation}
    g_m = (\alpha^\star + \tilde{\alpha}_m)1 + (\beta^\star + \tilde{\beta}_m)^\top \h_{L} + (\varepsilon^\star_{L} + \tilde{\varepsilon}_{m,{L}})
    \label{decomposition2}
\end{equation}

\subsection{Proof of Lemma~\ref{Gram-lower-bound}}
\label{sec:gram-lower-bound-proof}
    By assumption,  the matrices $X_i = \phi_L(z_i)\phi_L(z_i)^\top$ are \textit{i.i.d.} and Hermitian, and we have $\E[X_i] = I_{L+1}$. Recall that $\widehat{\Sigma}_{n,L} = P_n(\phi_L\phi_L^\top)$. Thus,
    \begin{align*}
 \E[n\widehat{\Sigma}_{n,L}] &= \E\left[\sum_{i=1}^n X_i\right] = n  I_{L+1},
    \end{align*}
    and consequently $\lambda_{\text{min}}(\E[n\widehat{\Sigma}_{n,L}]) = n.$
    Moreover, by \ref{hyp:leverage}, $\lambda_{\text{max}}(X_i) \leq 1+ B_L$.
    Applying the Matrix Chernoff bound \citep[Theorem 5.1.1 in][]{tropp2015introduction} with deviation parameter $\varepsilon=1/2$ gives
    \begin{align*}
        \Pr_{\unif^{\otimes n}}\left(\lambda_{\text{min}}(n\widehat{\Sigma}_{n,L}) \leq \frac{n}{2}\right) &\leq (L+1)\left(\sqrt{\frac{2}{e}}\right)^{\frac{n}{1+B_L}},
        \end{align*}
        yielding
        \begin{align*}   \Pr_{\unif^{\otimes n}}\left(\lambda_{\text{min}}(\widehat{\Sigma}_{n,L}) \leq \frac{1}{2}\right) &\leq \min(1, b_{n,L}),
    \end{align*}
    with
    \begin{align*}
     b_{n,L} = (L+1)\left(\sqrt{\frac{2}{e}}\right)^{\frac{n}{1+B_L}},
    \end{align*}
which concludes the proof.

\subsection{Proof of Lemma~\ref{uniform-bound}}
\label{sec:unif-determninistic-l1-bound}
    Letting $\alpha(u)$ the constant part of $u$, we apply the following analysis to $u-\alpha(u)$. Let the empirical matrix based on the orthogonalized basis be
    \begin{equation*}
        H_{n,L}=
        \begin{pmatrix}
            \bar{h}_1(z_1) & \cdots & \bar{h}_L(z_1) \\
            \vdots & \ddots & \vdots \\
            \bar{h}_1(z_n) & \cdots & \bar{h}_L(z_n)
        \end{pmatrix},
    \end{equation*}
    where  $\left(\bar{h}_1^\top, \hdots, \bar{h}_L^\top\right)^\top = \whL = G_L^{-1/2} \hL$ are the orthonormalized control variates (yielding $P(\whL\whL^\top) = I_{L}$). According to the model described in  \eqref{def-beta-star}, \eqref{def-beta-star2} and \eqref{def-beta-star3} for the control variate $h_L$, we have the following decomposition with the orthonormalized control variates
    \begin{align}
        g = \alpha^\star + (\bar{\beta}^\star)^\top \h_{L} + \varepsilon^\star_{L},
    \end{align}
    where $\bar{\beta}^{\star} = G_L^{1/2} \beta^{\star}$. On the event $\mathcal{E}_{n,L}$, the columns of $H_{n,L}$ are linearly independent, and thus $H_{n,L}^\top H_{n,L}$ is invertible.  Hence the hat matrix satisfies
    \begin{equation}
        \Pi_{n,L} = H_{n,L}\left(H_{n,L}^\top H_{n,L}\right)^{-1} H_{n,L}^\top = \frac{1}{n} H_{n,L} \left(P_n(\whL \whL^\top)\right)^{-1} H_{n,L}^\top.
        \label{eq:hat}
    \end{equation}
    Besides,
    \begin{equation*}
        \alpha_{n,L}(u-\alpha(u)) = \underset{\alpha\in\R}{\arg\min} \min_{\beta\in\R^L} \sum_{i=1}^n \left[(u-\alpha(u))(z_i) - \alpha - \beta^\top\whL(z_i)\right]^2.
    \end{equation*}
    Let us denote in the following the evaluation vector corresponding to the centered signal $u$:
    \begin{equation*}
        \mathbf{u}_n =
        \begin{pmatrix}
            u(z_1)-\alpha(u) \\
            \vdots \\
            u(z_n)-\alpha(u)
        \end{pmatrix}.
    \end{equation*}
    For a given $\alpha\in\R$, the minimum along $\beta$ is reached for $\beta$ satisfying
    \begin{equation*}
    H_{n,L}\beta = \Pi_{n,L} (\mathbf{u}_n- \alpha\mathbbm{1}_n),
    \end{equation*}
    yielding, since $(H_{n,L}\beta)_i = \beta^\top\whL(z_i)$
    \begin{equation}
        \alpha_{n,L}(u-\alpha(u)) = \underset{\alpha\in\R}{\arg\min}
        \norm{(I_n - \Pi_{n,L})(\mathbf{u}_n - \alpha\mathbbm{1}_n)}^2
            \label{probleme-optim-regllin}
    \end{equation}
By definition of the event $\mathcal{E}_{n,L}$ (see \eqref{eq_def_good_conditioning_event}), on $\mathcal{E}_{n,L}$, $\mathbbm{1}_n$ is not in  the column space of $H_{n,L}$. Since $\Pi_{n,L}$ is an orthogonal projector on the space spanned by the columns of $H_{n,L}$, we have
\begin{align*}
    \mathbbm{1}_n^\top(I_n - \Pi_{n,L})\mathbbm{1}_n = \norm{(I_n - \Pi_{n,L})\mathbbm{1}_n}^2>0.
\end{align*}
We can now precisely derive the expression of the minimizer of \eqref{probleme-optim-regllin} by searching the unique critical point of order one of a convex coercive function. The key observation we use is that the operator $(I_n - \Pi_{n,L})$ is self-adjoint and idempotent. We have for a solution $\alpha^\star$:
\begin{align*}
    &\nabla_\alpha \left( \norm{(I_n - \Pi_{n,L})(\mathbf{u}_n - \alpha\mathbbm{1}_n)}^2 \right)(\alpha^\star) = 0 \\
    &\Leftrightarrow (-(I_n - \Pi_{n,L})\mathbbm{1}_n)^\top (I_n - \Pi_{n,L}) (\mathbf{u}_n - \alpha^\star \mathbbm{1}_n) =0 \\
    &\Leftrightarrow \mathbbm{1}_n^\top (I_n - \Pi_{n,L})^\top (I_n - \Pi_{n,L})\mathbbm{1}_n \alpha^\star - \mathbbm{1}_n^\top (I_n - \Pi_{n,L})^\top (I_n - \Pi_{n,L}) \mathbf{u}_n = 0 \\
    &\Leftrightarrow \mathbbm{1}_n^\top (I_n - \Pi_{n,L})\mathbbm{1}_n \alpha^\star - \mathbbm{1}_n^\top (I_n - \Pi_{n,L}) \mathbf{u}_n = 0  \\
    &\Leftrightarrow \alpha^\star = \frac{\mathbf{u}_n^\top (I_n - \Pi_{n,L})\mathbbm{1}_n}{\mathbbm{1}_n^\top(I_n - \Pi_{n,L})\mathbbm{1}_n}.
\end{align*}
Hence, the minimizer of  minimizer is
    \begin{equation}
        \alpha_{n,L}(u-\alpha(u)) = \frac{\mathbf{u}_n^\top (I_n - \Pi_{n,L})\mathbbm{1}_n}{\mathbbm{1}_n^\top(I_n - \Pi_{n,L})\mathbbm{1}_n},
        \label{transitional-form}
    \end{equation}
    where, according to \eqref{eq:hat},
    \begin{align*}
        \Pi_{n,L} = \frac{1}{n} H_{n,L} \left(P_n(\whL \whL^\top)\right)^{-1} H_{n,L}^\top.
    \end{align*}
    Note that
    \begin{align*}
        \mathbf{u}_n^\top\mathbbm{1}_n    &= nP_n(u-\alpha(u)) \\
        \mathbf{u}_n^\top H_{n,L}         &= nP_n((u-\alpha(u))\whL^\top) \\
        \mathbbm{1}_n^\top H_{n,L}      &= nP_n(\whL^\top).
    \end{align*}
    Injecting these equations into \eqref{transitional-form} yields
    \begin{equation*}
        \alpha_{n,L}(u - \alpha(u)) = \frac{P_n(u-\alpha(u)) - P_n((u-\alpha(u))\whL^\top) P_n(\whL\whL^\top)^{-1}P_n(\whL)}{1 - P_n(\whL^\top)P_n(\whL\whL^\top)^{-1}P_n(\whL)}.
    \end{equation*}
Finally by substituting the decomposition, the terms involving $\beta^\star$ (see \ref{def-beta-star} for definition) cancel. More precisely, by using that $u-\alpha(u) = \bar{\beta}^\star(u)^\top\whL + \varepsilon^\star_{L}(u)$, we obtain
    \begin{align*}
        & \alpha_{n,L}(u - \alpha(u)) \\
        &= \frac{P_n(\bar{\beta}^\star(u)^\top\whL + \varepsilon^\star_{L}(u)) - P_n((\bar{\beta}^\star(u)^\top\whL + \varepsilon^\star_{L}(u))\whL^\top) P_n(\whL\whL^\top)^{-1}P_n(\whL)}{1 - P_n(\whL^\top)P_n(\whL\whL^\top)^{-1}P_n(\whL)} \\
        &= \frac{\bar{\beta}^\star(u)^\top P_n(\whL) + P_n(\varepsilon^\star_{L}(u)) - \left[\bar{\beta}^\star(u)^\top P_n(\whL\whL^\top) + P_n(\varepsilon^\star_{L}(u)\whL^\top)\right] P_n(\whL\whL^\top)^{-1}P_n(\whL)}{1 - P_n(\whL^\top)P_n(\whL\whL^\top)^{-1}P_n(\whL)} \\
        &= \frac{\bar{\beta}^\star(u)^\top P_n(\whL) + P_n(\varepsilon^\star_{L}(u)) -  P_n(\whL^\top)P_n(\whL\whL^\top)^{-1}\left[\bar{\beta}^\star(u)^\top P_n(\whL\whL^\top) + P_n(\varepsilon^\star_{L}(u)\whL^\top)\right]^\top}{1 - P_n(\whL^\top)P_n(\whL\whL^\top)^{-1}P_n(\whL)},
    \end{align*}
since the numerator terms are scalar, and $P_n(\whL\whL^\top)$ is auto-adjoint. By developing and simplifying, we have
    \begin{align*}
        & \alpha_{n,L}(u - \alpha(u)) \\
        &= \frac{\bar{\beta}^\star(u)^\top P_n(\whL) + P_n(\varepsilon^\star_{L}(u)) -  P_n(\whL^\top)\bar{\beta}^\star(u) -  P_n(\whL^\top)P_n(\whL\whL^\top)^{-1}P_n(\whL \varepsilon^\star_{L}(u)^\top)}{1 - P_n(\whL^\top)P_n(\whL\whL^\top)^{-1}P_n(\whL)} \\
        &= \frac{P_n(\varepsilon^\star_{L}(u)) - P_n(\whL)^\top P_n(\whL\whL^\top)^{-1}P_n(\whL \varepsilon^\star_{L}(u))}{1 - P_n(\whL)^\top P_n(\whL\whL^\top)^{-1}P_n(\whL)}.
    \end{align*}

    Using, for instance, \eqref{probleme-optim-regllin}, we see that $\alpha_{n,L}(u - \alpha(u)) = \alpha_{n,L}(u) - \alpha(u)$. Thus,
    \begin{equation}
        \alpha_{n,L}(u) - \alpha(u) = \frac{P_n(\varepsilon^\star_{L}(u)) - P_n(\whL)^\top P_n(\whL\whL^\top)^{-1}P_n(\whL \varepsilon^\star_{L}(u))}{1 - P_n(\whL)^\top P_n(\whL\whL^\top)^{-1}P_n(\whL)}.
        \label{eq:decomp0}
    \end{equation}
        On $\mathcal{E}_{n,L}$, we have $\widehat{\Sigma}_{n,L} \succ \frac12 I_{L+1}$. Since $P_n(\whL\whL^\top)$ is a principal sub-matrix of $\widehat{\Sigma}_{n,L}$, by considering Rayleigh quotient characterization of the lower eigenvalue, we have
    \begin{align*}
        \lambda_{\min} \left(P_n(\whL\whL^\top)\right) \geq \lambda_{\min}\left(\widehat{\Sigma}_{n,L}\right)\geq \frac12.
    \end{align*}
    Hence
\begin{align*}
    \norm{P_n(\whL\whL^\top)^{-1}}_{op} \leq 2.
\end{align*}
Evaluating the Rayleigh quotient of $\widehat{\Sigma}_{n,L}$ at $(1, -P_n(\whL\whL^\top)^{-1}P_n(\whL))^\top$ yields :

        \begin{align*}
            & 1 - P_n(\whL)^\top P_n(\whL\whL^\top)^{-1}P_n(\whL) \\
            &=
                \begin{pmatrix}
                    1   \\
                    -P_n(\whL\whL^\top)^{-1}P_n(\whL)
                \end{pmatrix}^{\!\top}
                \begin{pmatrix}
                1           & P_n(\whL)^\top    \\
                P_n(\whL)   & P_n(\whL\whL^\top)
                \end{pmatrix}
                \begin{pmatrix}
                    1   \\
                    -P_n(\whL\whL^\top)^{-1}P_n(\whL)
                \end{pmatrix}   \\
                &\geq \lambda_{\min}(\widehat{\Sigma}_{n,L}) \left(1 + \norm{P_n(\whL\whL^\top)^{-1} P_n(\whL)}_2^2\right)\\
                &\geq \frac12 \left(1 + \norm{P_n(\whL\whL^\top)^{-1} P_n(\whL)}_2^2\right) \geq \frac12.
        \end{align*}
    This gives
    \begin{equation}
        {\mathbf{1}}_{\mathcal{E}_{n,L}}\abs{\alpha_{n,L}(u) - \alpha(u)} \leq 2\abs{P_n(\varepsilon^\star_{L}(u))} + 4\norm{P_n(\whL)}_2\norm{P_n(\whL \varepsilon^\star_{L}(u))}_2.
        \label{eq:decomp}
    \end{equation}
    By orthogonality (see \cite{portier2019monte} for similar computations detailed in the deterministic case), we have
    \begin{align*}
        \E_{\unif^{\otimes n}}\left[P_n(\varepsilon^\star_{L}(u))^2\right] &= \frac{\tau_L(u)^2}{n} \\
        \E_{\unif^{\otimes n}}\left[\norm{P_n(\whL)}_2^2\right] &= \frac{L}{n} \\
        \E_{\unif^{\otimes n}}\left[\norm{P_n(\whL \varepsilon^\star_{L}(u))}_2^2\right] &= \frac{1}{n}P\left(\norm{\whL}_2^2 \varepsilon^\star_{L}(u)^2\right) \leq \frac{B_L\tau_L(u)^2}{n}
    \end{align*}
    Taking the expectation of both sides of Inequality \eqref{eq:decomp}, and applying Cauchy-Schwarz inequality yields the final conclusion.

\subsection{Proof of Theorem~\ref{theo:olsmc-noisy-general-bound}}
\label{sec:main-theo-nolsmc-proof}
First, we note that, since resampling batches are independent,
\begin{align}
    p_{n,L}=\Pr((\mathcal{E}_{n,L}^i)^c)=1-\Pr(\mathcal{E}_{n,L}^i)= 1-\Pr(\mathcal{E}_{n,L}).
\end{align}
Thus, recalling that $\displaystyle A= \bigcup_{i=1}^k \mathcal{E}_{n,L}^i$, we have
\begin{equation*}
    \Pr(A)= 1-p_{n,L}^k, \qquad  \textrm{and} \qquad \Pr(A^c) = p_{n,L}^k.
\end{equation*}
By Lemma~\ref{Gram-lower-bound}, we have $\Pr(A^c) \leq b_{n,L}^k $. We have
\begin{align}
        &\E_{\mathbb{Q}_m} \E_{\unif^{\otimes n(k+1)}}\left[\abs{\alpha_{m,n,L,k}(g_m) - Pg}\right] \nonumber \\
        &= \E_{\mathbb{Q}_m} \E_{\unif^{\otimes n(k+1)}}\left[\abs{\alpha_{n,L}^\kappa(g_m){\mathbf{1}}_A + P_ng_m {\mathbf{1}}_{A^c} - Pg}\right] \nonumber \\
        &\leq \E_{\mathbb{Q}_m}\E_{\unif^{\otimes n(k+1)}}\left[{\mathbf{1}}_A\abs{\alpha_{n,L}^\kappa(g_m) - Pg_m} + {\mathbf{1}}_A\abs{Pg_m - Pg} + {\mathbf{1}}_{A^c}\abs{P_ng_m -  Pg_m} + {\mathbf{1}}_{A^c}\abs{Pg_m - Pg}\right] \nonumber \\
        &= \E_{\mathbb{Q}_m}\E_{\unif^{\otimes n(k+1)}}\left[{\mathbf{1}}_A\abs{\alpha_{n,L}^\kappa(g_m) - Pg_m} + {\mathbf{1}}_{A^c}\abs{P_ng_m -  Pg_m} \right] \nonumber \\
        &+\E_{\mathbb{Q}_m}\E_{\unif^{\otimes n(k+1)}}\left[ {\mathbf{1}}_A\abs{Pg_m - Pg} + {\mathbf{1}}_{A^c}\abs{Pg_m - Pg}\right]. \label{eq_decomp_proof_final_th}
\end{align}
    Regarding the last term, we obtain
    \begin{align*}
        &  \E_{\mathbb{Q}_m}  \E_{\unif^{\otimes n(k+1)}}\left[ {\mathbf{1}}_A\abs{Pg_m - Pg} + {\mathbf{1}}_{A^c}\abs{Pg_m - Pg}\right] \\
        & = \E_{\mathbb{Q}_m}\E_{\unif^{\otimes n(k+1)}}\left[\abs{Pg_m - Pg}\right]  \\
        &= \E_{\mathbb{Q}_m}\left[\abs{Pg_m - Pg}\right]\\
        &= \E_{\mathbb{Q}_m}\left[\abs{P(g_m - g)}\right]\\
        &= \E_{\mathbb{Q}_m}\left[\abs{P(\eta_m)}\right]\\
        &\leq \gamma_m.
    \end{align*}
    For the second part of the first term, we have
    \begin{align*}
         \E_{\mathbb{Q}_m}\E_{\unif^{\otimes n(k+1)}}\left[{\mathbf{1}}_{A^c}\abs{P_ng_m -  Pg_m} \right]
         &{=} \E_{\mathbb{Q}_m}\E_{\unif^{\otimes nk}}\left[ {\mathbf{1}}_{A^c}\E_{\unif^{\otimes n}} \left[\abs{P_ng_m -  Pg_m} \right]\right]\\
         &\overset{\text{Bayes.}}{=} \E_{\mathbb{Q}_m} \left[ P(A^c)\E_{\unif^{\otimes nk}}\left[ \E_{\unif^{\otimes n}} \left[\abs{P_ng_m -  Pg_m} \right]\vert A^c\right]\right]\\
         &\overset{\text{indep. resample}}{=}  \Pr(A^c) \E_{\mathbb{Q}_m} \left[  \E_{\unif^{\otimes n}} \left[\abs{P_ng_m -  Pg_m} \right]\right],
         \end{align*}
since once conditioned by the event $A^c$, the inner expectation does not depend on $\unif^{\otimes n}$. Consequently,
\begin{align*}
         \E_{\mathbb{Q}_m}\E_{\unif^{\otimes n(k+1)}}\left[{\mathbf{1}}_{A^c}\abs{P_ng_m -  Pg_m} \right] &\overset{\text{Jensen.}}{\leq}  \Pr(A^c) \E_{\mathbb{Q}_m} \left[ \sqrt{ \E_{\unif^{\otimes n}} \left[\abs{P_ng_m -  Pg_m}^2 \right]}\right]\\
         &\overset{\text{iid}}{=}  \Pr(A^c)  \E_{\mathbb{Q}_m}\left[ \frac{\norm{g_m - Pg_m}_2}{\sqrt{n}}\right] \\
         &= \Pr(A^c) \frac{\E_{\mathbb{Q}_m}\norm{g_m - Pg_m}_2}{\sqrt{n}} \\
         &\overset{\text{Jensen}}{\leq} \Pr(A^c) \frac{\tau_0(g_m)}{\sqrt{n}} \\
         &\overset{{\ref{Gram-lower-bound}}}{\leq} b_{n,L}^k \frac{\tau_0(g_m)}{\sqrt{n}} \\
         &\overset{\text{trig.}}{\leq} b_{n,L}^k \frac{\tau_0(g) + \tau_0(\eta_m)}{\sqrt{n}},
    \end{align*}
    where for $u\in\H$, $\tau_0(u) = \norm{u}_\H$
    For the first part of the first term in \eqref{eq_decomp_proof_final_th}, we have
    \begin{align*}
        \E_{\mathbb{Q}_m}\E_{\unif^{\otimes nk}}\left[{\mathbf{1}}_A\abs{\alpha_{n,L}^\kappa(g_m) - Pg_m}\right]
        &\overset{\text{Bayes}}{=} \E_{\mathbb{Q}_m}\left[ \Pr(A) \E_{\unif^{\otimes nk}}\left[\abs{\alpha_{n,L}^\kappa(g_m) - Pg_m} \vert A\right]  \right]\\
        &\overset{\text{indep.}}{=} \E_{\mathbb{Q}_m}\left[ \Pr(A) \E_{\unif^{\otimes n}}\left[\abs{\alpha_{n,L}^\kappa(g_m) - Pg_m} \vert \mathcal{E}_{n,L}^\kappa\right]  \right]\\
        &\overset{\text{Bayes}}{=} \E_{\mathbb{Q}_m}\left[ \frac{\Pr(A)}{1-p_{n,L}} \E_{\unif^{\otimes n}}\left[{\mathbf{1}}_{\mathcal{E}_{n,L}^\kappa} \abs{\alpha_{n,L}^\kappa(g_m) - Pg_m} \right]  \right]\\
        &\overset{\ref{uniform-bound} + \text{Jensen}} \leq \frac{\Pr(A)}{1-p_{n,L}} a_{n,L} \frac{\tau_L(g_m)}{\sqrt{n}} \\
        &\overset{\text{Geom.}}{=} \frac{1-p_{n,L}^k}{1-p_{n,L}} a_{n,L} \frac{\tau_L(g_m)}{\sqrt{n}} \\
        &\overset{\ref{Gram-lower-bound}}{\leq} \frac{1}{1-b_{n,L}} a_{n,L}\frac{\tau_L(g_m)}{\sqrt{n}} \\
        &\overset{\text{trig.}}{\leq} \frac{1}{1-b_{n,L}} a_{n,L}\frac{\tau_L(g) + \tau_L(\eta_m)}{\sqrt{n}}.
    \end{align*}
    The final bound follows by combining the previous results:
    \begin{equation*}
        \E\left[\abs{\alpha_{m,n,L,k} - \alpha^\star}\right] \leq a_{n,L}\frac{\tau_L(g) + \tau_{L}(\eta_m)}{\sqrt{n}}\frac{1}{1-b_{n,L}} + \frac{\tau_0(g) + \tau_0(\eta_m)}{\sqrt{n}}b_{n,L}^k + \gamma_m.
    \end{equation*}

\section{Quadratic Sliced Wasserstein}\label{sec-wasserstein}
Let us start by describing the discrete transportation problem. We have two sets of $m$ \textit{i.i.d.} data-points  $x_1^\mu, \hdots, x_m^\mu$ and $x_1^\nu, \hdots, x_1^\nu$ sampled from two probability measures. We want to compute the Wasserstein distance between their associated discrete measures
\begin{equation*}
	\mu_m = \frac{1}{m} \sum_{i=1}^m x_i^\mu \quad \textrm{and} \quad  \nu_m = \frac{1}{m} \sum_{i=1}^m x_i^\nu.
\end{equation*}

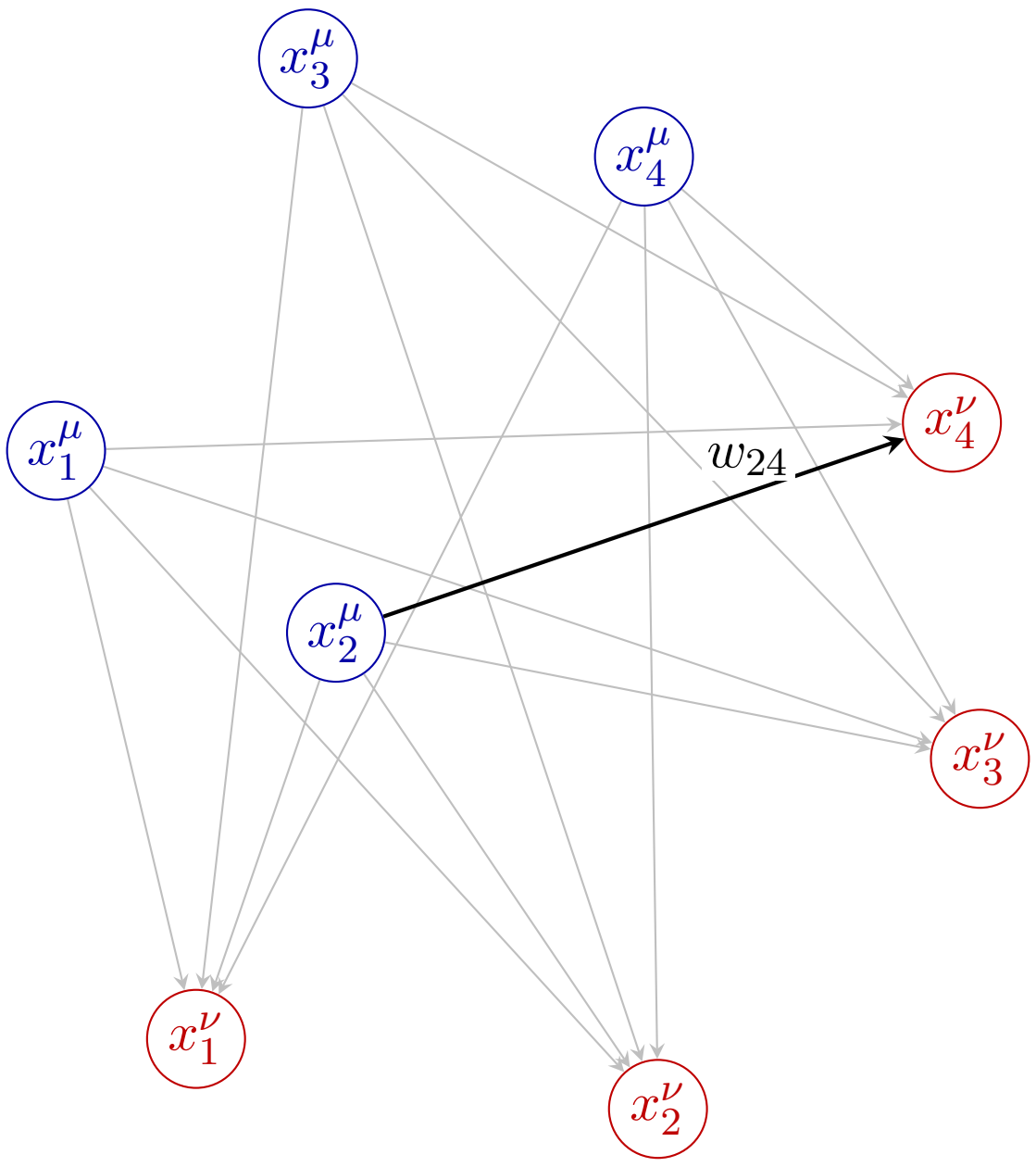
\begin{figure}[htbp]
\centering
\begin{tikzpicture}[>=stealth, sommet/.style={circle,draw,fill=white,minimum size=7mm,inner sep=1pt}]
  \foreach \k/\x/\y in {1/0/2.2,2/2/.9,3/1.8/5,4/4.2/4.3}
    \node[sommet,draw=blue!65!black,text=blue!65!black] (M\k) at (\x,\y) {$x_{\k}^{\mu}$};
  \foreach \k/\x/\y in {1/1/-2,2/4.3/-2.5,3/6.6/0,4/6.4/2.4}
    \node[sommet,draw=red!75!black,text=red!75!black] (N\k) at (\x,\y) {$x_{\k}^{\nu}$};
  \begin{scope}[on background layer]
    \foreach \i in {1,...,4}
      \foreach \j in {1,...,4}
        \draw[->,gray!50,thin] (M\i) -- (N\j);
        \draw[->,thick] (M2) -- node[pos=.7,above=2pt,fill=white,inner sep=1pt] {$w_{24}$} (N4);
  \end{scope}
\end{tikzpicture}
\caption{Representation of all possible transport paths for each data point}
\label{fig:transport-espace}
\end{figure}

We want to transport one distribution onto the other, that is to map the points $x_i^\mu$ into the $x_i^\nu$ at minimal cost (see Figure~\ref{fig:transport-espace})
\begin{equation*}
    w_{i,j} = \norm{x_i^{\mu} - x_j^{\nu}}^p.
\end{equation*}
We assume that the two probability measures $\mu, \nu$ have their support included in $B(0,R)$, hence for $p\in\N^\star$, and for all $1\leq i,j \leq m$,
\begin{equation*}
    w_{i,j} = \norm{x_i^{\mu} - x_j^{\nu}}^p \leq R^p.
\end{equation*}
This problem is combinatorial, as it corresponds to finding a specific permutation of $\mathfrak{S}_m$. Moreover, it is a specific case of combinatorial optimization problems, namely minimum-cost flow, which we detail in the sequel.

\subsection{Minimum-cost flow problems}
The minimum-cost flow problems are a family of problems where one aims at finding the lightest way of using a network to transport a quantity while satisfying demand constraints from the nodes, and capacity constraints between nodes.

Consider a directed graph $G(V,E)$ having a set $V$ of vertices and a set $E\subset V\times V$ of directed edges. We equip it with three functions:
\begin{itemize}
    \item A \textit{resource function} $r : V \to \R_+$, where the vertices where the resource is strictly positive are called the \textit{sources} and the ones where the resource is strictly negative are called the \textit{sinks}.  The resource is consequently null on the other vertices. It corresponds to the maximum output flow given by each source and the maximum flow accepted by each sink;
    \item A \textit{capacity function} $c : E \to \R_+$ corresponding to the maximum flow passing through each edge.
    \item And a \textit{weight (cost) function} $w : E \to \R$ measuring the cost (potentially negative) of making a unit of flow passing on each edge.
\end{itemize}
Define a \textit{flow} as any function $f : E \to \R$. The minimum-cost flow problem associated to $(r,c,w)$ corresponds to finding a flow solution to the following optimization problem:
\begin{align*}
	f^\star \in \; &\argmin{f : E\to \R} \sum_{e\in E} w(e)f(e) \\
	&\operatorname{such~that}
	    \left\{
			\begin{aligned}
			&\forall e\in E, \; 0 \leq f(e) \leq c(e), \quad \text{(capacity constraint)} \\
			&\forall v\in V, \; r(v) = \sum_{e=(v,s)\in E} f(e) - \sum_{e=(s,v)\in E}f(e), \quad \text{(flow conservation)} .
			\end{aligned}
			\right.
\end{align*}

There exists many variants of this problem, differing essentially by hypothesis on the set of values taken by the cost function $w$ (\textit{e.g.} $w>0$, $w\in\Z$, $w\in\N$, $w\in \{0, 1\}$, ...), and values taken by the resource function $r$ (\textit{e.g.} $r\in \{0, 1\}$, $r$ bounded, $r\in\N$, ...). The same type of  assumptions could also be imposed on the capacity function. We also mention that various formulations employ one source and one sink, but the underlying problem is equivalent.

A standard way of solving these problems is by using variants of the well known Ford-Fulkerson algorithm, which has cubic time complexity. More refined algorithms exists to solve specific instances, with often better computational properties. In the following, we focus on such a specific algorithm.

\subsection{Application to the transportation problem}
\begin{figure}[htbp]
\centering
\begin{tikzpicture}[
  sommet/.style={circle,draw,fill=white,minimum size=9mm,inner sep=1pt}
]
  \foreach \k/\a/\b in {1/1/1,2/i/j,3/m/m} {
    \node[sommet] (L\k) at (0,-2*\k) {$x_{\a}^{\mu}$};
    \node[sommet] (R\k) at (5,-2*\k) {$x_{\b}^{\nu}$};
  }
  \foreach \y in {-3,-5} {
    \node at (0,\y) {$\vdots$};
    \node at (5,\y) {$\vdots$};
  }
  \foreach \a in {1,2,3}
    \foreach \b in {1,2,3}
      \draw[gray!50,thin] (L\a) -- (R\b);

  \draw[thick] (L2) --
    node[pos=.3,above=2pt,fill=white,inner sep=1pt] {$w_{i,j}$} (R2);
\end{tikzpicture}
\caption{Complete directed bipartite graph}
\label{fig:graphe-biparti}
\end{figure}
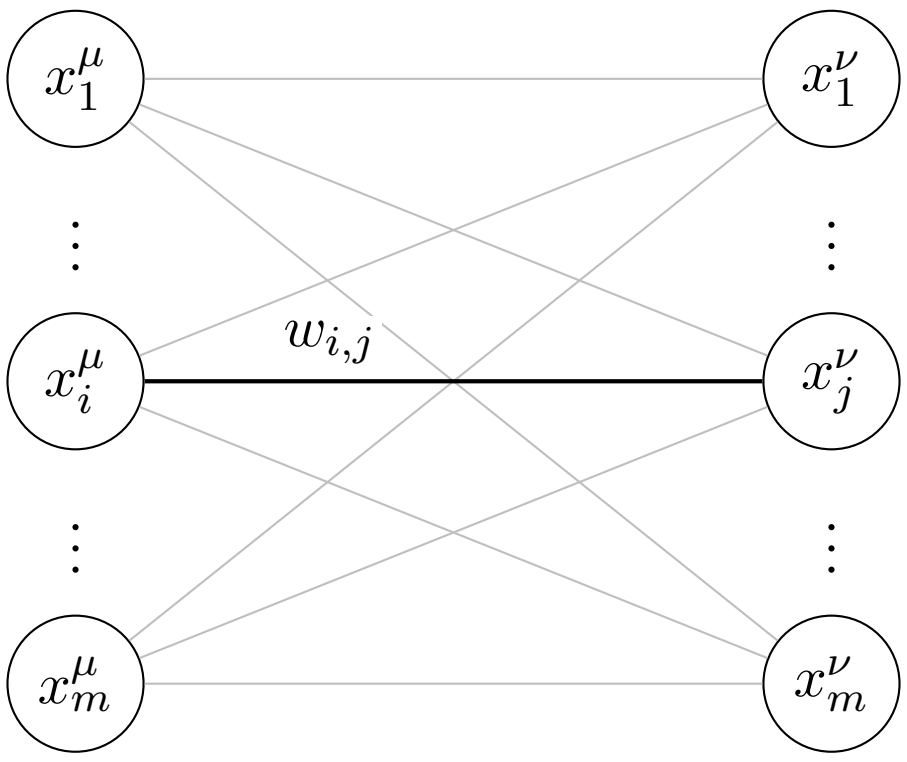

The minimum-cost flow setting directly includes the one of discrete optimal transport that we stated earlier. We detail this connection below. Consider the complete bipartite graph having $\abs{V}=2m$ vertices and $\abs{E}=m^2$ edges, represented in Figure~\ref{fig:graphe-biparti}.

This graphs represents all possible straight paths (since the shortest path in euclidean space is straight line) between the two sets we have.  Let us specify the structure and functions characterizing the minimum flow problem over this graph:
\begin{itemize}

    \item The sources are (without loss of generality) the vertices associated tu $\mu$ having binary resource $d(x_i^\mu) = \frac1m$. The sinks are the vertices associated tu $\nu$ having binary resource $r(x_i^\nu) = -\frac1m$.
    \item The capacity allowed to flow through the edges is bounded by $\frac1m$ (one mass moved along one edge).
    \item The cost function corresponds to the transportation cost of $x_i^\mu$ on $x_j^\nu$, of cost $w(x_i^\mu, x_j^\nu) = w_{i,j}$.
\end{itemize}
The conservation of mass property along with the structure of the graph imposes that all the resource demand is satisfied, which is equivalent to state that all points associated to $\mu$ are transported biunivocally on those of $\nu$.
As mentioned earlier in introduction, there is a bijective correspondence between an admissible flow (\textit{i.e.} a transport) and a permutation $\sigma\in\mathfrak{S}_m$. In this equivalence, the formulation of the associated cost is
\begin{align}
	W_\sigma = \frac{1}{m}\sum_{i=1}^m w_{i,\sigma(i)}.\label{eq_flow_permutation}
\end{align}
The Wasserstein distance $\W_p^p$ is the minimal transport cost
\begin{align}
	\W_p^p(\mu_m,\nu_m) = \min_{\sigma\in\mathfrak{S}_m} W_\sigma. \label{eq_wasserstein_permutation}
\end{align}

\subsection{Quantized transportation problem}
As enounced before, by specializing assumption on the minimum-cost flow problem, one can use more efficient algorithms to determine the solution of the associated optimization problem. Recall that we are interested in finding the cost of transport between true measures, that is  $\W_p^p(\mu, \nu)$. Besides, according to Theorem~\ref{theo:minimax-rates}, we pay the following minimax statistical error rate
\begin{equation*}
	r_m = \E\left| \W_p^p(\mu,\nu) - \W_p^p(\mu_m, \nu_m) \right| \lesssim m^{-1/2}.
\end{equation*}
We could allow our solution to the discrete transport problem to be close to $\W_p^p(\mu_m, \nu_m)$ up to the same rate $r_m$. One can choose to find an approximate solution to the exact discrete transportation problem. Instead, we propose to change the minimum-flow problem by quantizing its cost function. This will allow to benefit from more interesting assumptions on associated equipped cost function, then solving the obtained minimum-flow problem exactly with an algorithm particularly efficient in this setting.

\paragraph*{Specific minimum-flow setting}
The algorithm provided by \cite{10353212} solves exactly the minimum-flow problem in quasi-linear time (see \cite{10353212}, Theorem 1.1):
\begin{align}
\abs{E}^{1+o(1)} (1 + \log U) (1 + \log C),
\end{align}
assuming that the capacity function is integer-valued and upper-bounded by $U>0$, the cost function is integer-valued  and upper-bounded by $C>0$, and the resource function is integer-valued.

For our transportation problem under bounded support assumption, by a dilatation argument, we could satisfy without loss of generality the assumptions on the capacity function. By affecting resource-output $1$ on each source node and $-1$ on each sink, along with capacities on each edge at $1$, we satisfy the integer-valued assumption. We also have upper-boundedness of capacities by $U=1>0$. It remains to quantize the cost function of our initial problem to make it satisfy the two last assumptions on the cost.

For a quantization scale $s_m >0$, let us define the new cost function $\bar{w} : E \to \N$ having integer values: for an edge $(x_i^\mu, x_j^\nu)$
\begin{equation}
	\bar{w}_{i,j} = \left\lfloor \frac{w_{i,j}}{s_m}\right\rfloor,
    \label{justif}
\end{equation}
which satisfies
\begin{equation*}
	C = \max_{i,j} \abs{\bar{w}_{i,j}} \leq \frac{R^p}{s_m}.
\end{equation*}
All assumptions are now satisfied to apply the algorithm developed in \cite{10353212}. This algorithm returns in almost-linear time on the graph size, the exact minimal cost $Q_m$ of our quantized problem. We define the estimate $T_m$ of the minimal cost of the  initial discrete transportation problem as
\begin{equation*}
	\boxed{T_m = \frac{s_m}{m}Q_m}.
\end{equation*}
By the equivalence stated in \eqref{eq_wasserstein_permutation}, we have
\begin{align}
    Q_m =  \min_{\sigma\in\mathfrak{S}_m} Q_\sigma,
\end{align}
where, the associated flow is
\begin{equation*}
    Q_\sigma = \sum_{i=1}^m \bar{w}_{i,\sigma(i)},
\end{equation*}
since the resource function is integer-valued (with values in $\{-1,1\}$). We let, for all permutations $\sigma\in\mathfrak{S}_m$,
\begin{equation}
    T_\sigma = s_m Q_\sigma = \frac{s_m}{m}\sum_{i=1}^m \bar{w}_{i,\sigma(i)}.\label{tesigma}
\end{equation}
Hence
\begin{align}
T_m = \min_{\sigma\in\mathfrak{S}_m} T_\sigma & = \frac{s_m}{m} \min_{\sigma\in\mathfrak{S}_m} Q_\sigma = \frac{s_m}{m} Q_m.
\end{align}
We retrieve immediately the expression of the associated minimal cost:
\begin{equation*}
    T_m = \min_{\sigma\in\mathfrak{S}_m} T_\sigma.
\end{equation*}

\paragraph*{Error control}
By definition of $W_{\sigma}$ in \eqref{eq_flow_permutation},
we have
\begin{align}
 W_\sigma - T_\sigma & = \frac{1}{m}\sum_{i=1}^m w_{i,\sigma(i)} -  \frac{s_m}{m}\sum_{i=1}^m \bar{w}_{i,\sigma(i)} \\
 & = \frac{1}{m} \sum_{i=1}^m \left( w_{i,\sigma(i)} - s_m \bar{w}_{i,\sigma(i)}\right).
\end{align}
Since for all $1 \leq i,j \leq m$,  $0\leq w_{i,j} - \bar{w}_{i,j}s_m \leq s_m$, we obtain for all permutation $\sigma\in\mathfrak{S}_m$,
\begin{align}
\label{eq_ineg_wasserstein_cost} 0 \leq W_\sigma - T_\sigma \leq s_m. \end{align}
Thus,
\begin{align}
\min_{\sigma\in\mathfrak{S}_m} T_\sigma \leq \min_{\sigma\in\mathfrak{S}_m} W_\sigma.
\end{align}
Hence
\begin{align}
 0 \leq \min_{\sigma\in\mathfrak{S}_m} W_\sigma - \min_{\sigma\in\mathfrak{S}_m} T_\sigma.
\end{align}
Considering the right inequality in \eqref{eq_ineg_wasserstein_cost} yields
\begin{align*}
\min_{\sigma\in\mathfrak{S}_m} W_\sigma \leq \min_{\sigma\in\mathfrak{S}_m} T_\sigma + s_m,
\end{align*}
that is
\begin{align*}
\min_{\sigma\in\mathfrak{S}_m} W_\sigma - \min_{\sigma\in\mathfrak{S}_m} T_\sigma \leq s_m.
\end{align*}
Consequently,
\begin{align}
 0 \leq \min_{\sigma\in\mathfrak{S}_m} W_\sigma - \min_{\sigma\in\mathfrak{S}_m} T_\sigma \leq s_m,
\end{align}
which is identical to
\begin{align*}
0 \leq \W_p^p(\mu_m,\nu_m) -  T_m \leq s_m.
\end{align*} Applying the triangle inequality and previous bounds on each term gives
\begin{align*}
    \E\left[\abs{T_m - \W_p^p(\mu,\nu)}\right] &\leq \E\abs{T_m - \W_p^p(\mu_m,\nu_m)} + \E\abs{\W_p^p(\mu_m,\nu_m) - \W_p^p(\mu,\nu)} \\
    &\lesssim s_m + r_m \\
    &\lesssim r_m,
\end{align*}
where we choose the quantization scale $s_m$ of the order of the statistical minimax error-rate $r_m$. Therefore, $T_m$ is a minimax estimator of $\W_p^p(\mu,\nu)$ with a deterministic time complexity of
\begin{align*}
    \abs{E}^{1+o(1)}\log_+(U)\log_+(C) &= (m^2)^{1+o(1)}\log_+(1)\log_+\left(\frac{R^p}{s_m}\right)\\
    &= m^{2+o(1)}\log(\sqrt{m}R^p) \\
    &= \boxed{m^{2+o(1)}}.
\end{align*}

\end{document}